\documentclass[11pt]{article}
\usepackage[T1]{fontenc}
\usepackage{lmodern,microtype,amsmath,amssymb,amsthm,mathtools}
\usepackage[margin=1in]{geometry}
\usepackage[hidelinks]{hyperref}
\newtheorem{theorem}{Theorem}[section]
\newtheorem{lemma}[theorem]{Lemma}
\newtheorem{corollary}[theorem]{Corollary}
\newtheorem{proposition}[theorem]{Proposition}
\theoremstyle{remark}
\newtheorem{remark}[theorem]{Remark}
\numberwithin{equation}{section}
\newcommand{\E}{\mathbb E}
\newcommand{\R}{\mathbb R}
\newcommand{\DR}{d_{\rm R}}
\newcommand{\arx}[1]{\href{https://arxiv.org/abs/#1}{arXiv:#1}}
\allowdisplaybreaks[2]
\title{Gaussian approximation for maxima under\\ physical dependence}
\author{Moritz Jirak \and Daniel Peer \and Wei Biao Wu}
\hypersetup{
  pdftitle={Gaussian approximation for maxima under physical dependence},
  pdfauthor={Moritz Jirak and Daniel Peer and Wei Biao Wu}
}
\date{16 December 2026}
\begin{document}
\maketitle
\begin{abstract}
We study Gaussian approximation over rectangles for the normalized sum
$S_n$ of a stationary causal process in $\R^d$, within the framework of
Wu's physical dependence measure. Suppose that, in each standardized
coordinate, the tail sums of the physical dependence coefficients of
order $p\asymp\log(e\,nd)$ are bounded by $K(1+k)^{-\alpha}$ for some
$\alpha>1/2$. We show that the rectangle distance between $S_n$ and a
centered Gaussian vector with covariance $\Sigma$ is at most
$C_\alpha K g_\Sigma\log(ed)/\sqrt n$, where $g_\Sigma$ is the expected
maximum of the absolute standardized Gaussian coordinates. This is the
rate that is known to be optimal for bounded independent vectors. The
target covariance may be the finite-sample or the long-run covariance,
and it may be singular. The exponent $1/2$ cannot be lowered: at
$\alpha=1/2$ we construct a fixed bounded scalar process whose
approximation error at zero is at least $c(\log n)/\sqrt n$. A second
theorem covers general summable dependence profiles. The proof rests on
three ingredients. A decomposition on the product space of the
innovations keeps the covariance in a sum of squares. An orthogonality
estimate at the earliest innovation of each component then controls
the changes at all the other sites. These are combined with the
entropy correction of He and Cheng and with a signed integration of a
heat derivative.
\end{abstract}

\tableofcontents

\section{Introduction and results}\label{sec:intro}

\subsection{Background}

Many problems of simultaneous inference reduce to the distribution of
a maximum, $\max_{j\le d}S_{nj}$ or $\max_{j\le d}|S_{nj}|$, of a
normalized sum $S_n$ of random vectors whose dimension $d$ may be much
larger than the sample size $n$. Simultaneous confidence intervals for
a high-dimensional mean, tests based on maximal deviations and the
bootstrap procedures that calibrate them are typical examples. All of
them are covered by a bound on
\[
 \sup_{A}|\Pr(S_n\in A)-\Pr(Z\in A)|,
\]
the supremum being taken over axis-aligned rectangles $A$, where $Z$ is
a centered Gaussian vector with the covariance of $S_n$.

\paragraph{Independent summands.}
Chernozhukov, Chetverikov and Kato proved the first such bounds for
maxima \cite{CCK13} and then for rectangles and sparsely convex sets
\cite{CCK17}, with a dependence on the dimension that is only
logarithmic. This is in contrast with general convex sets, where
powers of $d$ are unavoidable \cite{Bentkus}. Their arguments rely on
anti-concentration of Gaussian maxima \cite{CCK15} and on Nazarov's
inequality \cite{Nazarov,CCKN}. The dependence on $n$ has been improved
in many steps since then; see
\cite{DZ,KMB,Koike,DL,CCKK22} and the survey \cite{Review}. Under
nondegeneracy conditions on the covariance matrix, rates of order
$n^{-1/2}$ up to logarithmic factors were reached by Stein's method
\cite{FK}, by the method of compositions \cite{KR}, by implicit
smoothing \cite{Lopes} and in \cite{CCKo}; the paper \cite{FKLZ}
allows certain singular covariances. For bounded observations, Aronow
and Lopatto \cite{AL} obtained the optimal dependence on $n$ and on the
dimension when the smallest eigenvalue of the covariance is bounded
from below. Without any restriction on the covariance, Gao and Zhang
\cite{GZ} proved a rate of order $n^{-1/3}$ up to logarithms, and
Lopes and Masini \cite{LM} a rate of order $n^{-1/2}$ up to logarithms
for i.i.d.\ sub-Gaussian vectors. Finally, for independent vectors
with coordinates bounded by $B$ after standardization, the bound
\begin{equation}\label{eq:indeprate}
 C\,\frac{B\,\log(ed)}{\sqrt n}\;\E\|Z\|_\infty
\end{equation}
holds for every covariance matrix. This was shown by Chernozhukov,
Chetverikov, Kato and Koike \cite{CCKK}, who also proved matching lower
bounds over the whole range of Gaussian widths $\E\|Z\|_\infty$, and by
He and Cheng \cite{HC}, whose proof introduces an entropy correction
of the smooth test function. Further recent developments concern
martingales \cite{SS}, moderate deviations \cite{CCmd}, necessary and
sufficient moment conditions \cite{DLmom} and asymptotic expansions
\cite{K26}.

\paragraph{Dependent summands.}
For time series much less is known. Gaussian approximations for maxima
of high-dimensional stationary processes were established by Zhang
and Wu \cite{ZW} under physical dependence, by Zhang and Cheng
\cite{ZC} for $m$-dependent sequences and under a geometric moment
contraction, and by Chernozhukov, Chetverikov and Kato \cite{CCK19}
under $\beta$-mixing. Chang, Chen and Wu \cite{CCW} treat rectangles
and simple convex sets under $\alpha$-mixing, $m$-dependence and
physical dependence. Sequential and Wasserstein-type approximations
for nonstationary series are given in \cite{MS,LYZ}, spatial data are
considered in \cite{KKS}, and applications to simultaneous inference
can be found, for instance, in \cite{ZW,CYZ,CXW}. The rates in $n$ in
these works do not reach $n^{-1/2}$. For $m$-dependent vectors with
nondegenerate covariances, Bong, Kuchibhotla and Rinaldo
\cite{BKR1,BKR2} proved bounds of order $(n/m)^{-1/2}$ up to
logarithmic factors. Martingale sums are studied in
\cite{BO,KS,CMU,SS}. In fixed dimension, optimal strong approximations
under physical dependence are available \cite{BLW,KW}.

In dimension one the question of when a stationary sequence satisfies
the Berry--Esseen bound of order $n^{-1/2}$ has a long history; see
\cite{Tikhomirov,GH,Bolthausen,Rio96,Hormann,DMR} among many others.
In the framework of physical dependence \cite{Wu,WS,Wu07,Wu11} it was
answered by Jirak \cite{Jirak16,Jirak23}. For coefficients
$\vartheta_l$ of a sufficiently high moment order, the rate $n^{-1/2}$
holds if $\sum_k k^{b}\sup_{l\ge k}\vartheta_l<\infty$ for some
$b>1/2$, and it can fail for $b<1/2$. Related results concern
Edgeworth expansions \cite{JWZ}, self-normalized sums
\cite{Jirak25,JW26} and nonuniform bounds \cite{Jirak26}, where the
decay rate $1/2$ is again shown to be sharp.

\paragraph{This paper.}
We show that the optimal rate \eqref{eq:indeprate} for independent
vectors persists for stationary causal processes whose physical
dependence coefficients decay polynomially, as soon as the tail sums
of the coefficients decay faster than $k^{-1/2}$. For regularly
decaying coefficients this is the same boundary as in the scalar
results just mentioned. No assumption is made on the covariance
matrix. We also show that the boundary cannot be crossed: at the
exponent $1/2$ the rate $n^{-1/2}$ fails by a logarithmic factor, even
for a bounded scalar process.

\subsection{Setting}

Let $X_i=F(\ldots,\varepsilon_{i-1},\varepsilon_i)\in\R^d$,
$i\in\mathbb Z$, be a centered stationary causal process driven by
independent identically distributed innovations $\varepsilon_i$. The
innovation space and the measurable map $F$ are arbitrary, and all the
quantities below may vary with the sample size. We write
\[
 S_n=n^{-1/2}\sum_{i=1}^n X_i,\qquad
 \DR(V,V')=\sup_{A\text{ axis-aligned rectangle}}
       |\Pr(V\in A)-\Pr(V'\in A)|.
\]
Rectangles may have unbounded sides. In particular, the rectangle
distance $\DR$ dominates the Kolmogorov distance for
$\max_{j\le d} S_{nj}$ and for $\max_{j\le d}|S_{nj}|$. For the
Gaussian target we allow either of the two covariance matrices
\[
 \Sigma=\operatorname{Cov}(S_n)
 \quad\text{or}\quad
 \Sigma=\lim_{a\to\infty}\operatorname{Cov}(S_a),
\]
where the process is held fixed in the limit defining the second,
long-run, covariance. We assume $\sigma_j^2=\Sigma_{jj}>0$ for every
$j$ and set
\[
 Z^\Sigma\sim N(0,\Sigma),\qquad
 g_\Sigma=\E\max_{j\le d}\frac{|Z^\Sigma_j|}{\sigma_j},\qquad
 L=\log(2e\,d).
\]
The quantity $g_\Sigma$ is the Gaussian width of the standardized
coordinates. It satisfies $\sqrt{2/\pi}\le g_\Sigma\le C\sqrt L$, and
it is of constant order when the coordinates are strongly correlated.

Dependence is measured by replacing one innovation. Let $X_i^{(q)}$
denote the variable $X_i$ computed after the innovation at time $q$
has been replaced by an independent copy. We fix an integer
\[
 p\ge16\max\{4,\lceil\log(e\,n d)\rceil\}
\]
and assume $X_{0j}\in L^p$. Following Wu \cite{Wu}, the physical
dependence coefficients and their tail sums are
\begin{equation}\label{eq:theta}
 \theta_j(\ell)=\|X_{\ell j}-X_{\ell j}^{(0)}\|_p/\sigma_j,\qquad
 \Theta_p(k)=\max_{j\le d}\sum_{\ell\ge k}\theta_j(\ell).
\end{equation}
Note that the maximum over coordinates is taken outside the sum over
lags. We assume throughout that $\Theta_p(0)<\infty$. This also
ensures that the long-run covariance exists.

\subsection{Main results}

\begin{theorem}[Polynomial physical dependence]\label{th:product}
Fix $\alpha>1/2$. Suppose $K\ge1$ and
\[
 \Theta_p(k)\le K(1+k)^{-\alpha},\qquad 0\le k\le n .
\]
For either covariance target, with a constant depending only on
$\alpha$,
\begin{equation}\label{eq:productresult}
 \boxed{\displaystyle
 \DR(S_n,Z^\Sigma)\le
 C_\alpha\,\frac{K g_\Sigma L}{\sqrt n}.}
\end{equation}
\end{theorem}

Several features of this bound deserve a comment.

\begin{remark}[The assumption]
The condition at $k=n$ involves the whole tail of the coefficients
beyond the sample. The rows $X_i$ may be skewed, and their coordinates
may be arbitrarily dependent. In particular, no inverse eigenvalue of
$\Sigma$ appears in \eqref{eq:productresult}. For independent rows
bounded by $B$ in the standardized coordinates one may take $K=2B$,
and \eqref{eq:productresult} reduces to \eqref{eq:indeprate}.
\end{remark}

\begin{remark}[Dimension and moments]
The bound \eqref{eq:productresult} is at most
$C_\alpha K L^{3/2}/\sqrt n$ in the worst case, since
$\sqrt{2/\pi}\le g_\Sigma\le C\sqrt L$. The moment order $p$
enters only through $K$. For example, if $K=K_0p^\nu$ with $p$ of the
minimal order stated above, then a sufficient condition for
convergence is
\[
 K_0\{\log(e\,nd)\}^{\nu} \{\log(2e\,d)\}^{3/2}=o(\sqrt n).
\]
When $K$ is uniformly bounded, this allows $\log d=o(n^{1/3})$. In a
fixed dimension the theorem gives the Berry--Esseen rate $n^{-1/2}$,
but under a moment assumption that is stronger than necessary there
\cite{Jirak23}; the point of the theorem is the dependence on $d$.
\end{remark}

\begin{remark}[The constant]
Proposition~\ref{prop:productlower} below shows that $C_\alpha$ must
grow at least like $(\alpha-1/2)^{-1}$ as $\alpha\downarrow1/2$.
\end{remark}

\paragraph{General dependence profiles.}
Our second bound does not assume a polynomial profile. Put
$p_0=\min(p,n)$, let
$\mathcal D_n=\{1,2,4,8,\ldots\}\cap[1,n]$ be the set of dyadic
scales up to $n$, and let $c_R=\min\{R,\sqrt{pR}\}$.
Define the weighted tail on these scales by
\[
 T_n(R)=\sum_{\substack{S\in\mathcal D_n\\S\ge R}}c_S\Theta_p(S),
 \qquad \mathcal B_n=1+\Theta_p(0)+T_n(1).
\]
\begin{theorem}[Ordered scales for a general profile]\label{th:main}
For an integer $\kappa\ge1$ put
\[
 B_{n,\kappa}=\mathcal B_n+
 \left(\sum_{R\in\mathcal D_n} R\,\Theta_p(R)
                   T_n(R)^{\kappa-1}\right)^{1/\kappa},
\]
with a zeroth power interpreted as one. For either covariance target,
with a numerical constant $C$,
\begin{equation}\label{eq:result}
 \boxed{\displaystyle
 \DR(S_n,Z^\Sigma)\le
 C\,\frac{g_\Sigma L}{\sqrt n}
       \inf_{\kappa\ge1,\,\kappa\in\mathbb Z}\kappa B_{n,\kappa}.}
\end{equation}
\end{theorem}
The integer $\kappa$ interpolates between two ways of summing the
dependence. With $\kappa=1$ the coefficients are summed directly with
the weights $R$. For a general profile one can use
$R/c_R\le\sqrt{n/p_0}$ to obtain
\[
 \sum_R R\Theta_p(R)T_n(R)^{\kappa-1}
 \le \sqrt{n/p_0}\,T_n(1)^\kappa .
\]
The choice $\kappa=\lceil 1+\log(n/p_0)\rceil$ then gives the bound
$C\mathcal B_n[1+\log(n/p_0)]g_\Sigma L/\sqrt n$. As an application we
obtain rates at and below the boundary $\alpha=1/2$.

\begin{corollary}[At and below the half-power boundary]\label{th:critical}
Suppose $\Theta_p(k)\le K(1+k)^{-\alpha}$ for $0\le k\le n$
with $K\ge1$ and $0<\alpha\le1/2$. Write
$J_n=\log(e+n/(pL^2))$. For either target,
\[
 \DR(S_n,Z^\Sigma)\le
 C_\alpha K g_\Sigma\sqrt p
 \begin{cases}
  (LJ_n)^{2\alpha}n^{-\alpha},&0<\alpha<1/2,\\
  LJ_n^2/\sqrt n,&\alpha=1/2.
 \end{cases}
\]
\end{corollary}
The corollary is proved in Section~\ref{sec:corproof} by truncating
the memory of the process and applying Theorem~\ref{th:main} to the
truncated process.

\subsection{Sharpness}

\paragraph{Dependence on the dimension.}
For bounded independent vectors the factor $g_\Sigma L$ is sharp over
the whole range of Gaussian widths by \cite{CCKK}, and bounded
i.i.d.\ rows are a special case of Theorem~\ref{th:product} when the
bounds are taken in the standardized coordinates. We verify that the
rate is also attained by a process with a genuinely polynomial
dependence tail.

Fix $\alpha>1/2$, let $d\to\infty$ with $\log d=o(n^{1/3})$,
and take mutually independent variables $U_{ij}$ equal to $2$
with probability $1/5$ and to $-1/2$ otherwise. Independently, let
$(\xi_i)$ be independent symmetric signs, and write
\[
 V_i=\xi_i\sum_{\ell\ge1}\ell^{-1-\alpha}\xi_{i-\ell},\qquad
 X_{ij}=U_{ij}+V_i-V_{i-1}.
\]
This process is bounded and centered. For $\ell\ge2$ the change
in $X_{\ell j}$ caused by replacing $\xi_0$ with a copy $\xi_0'$ equals
\[
 (\xi_0-\xi_0')\{\ell^{-1-\alpha}\xi_\ell
                    -(\ell-1)^{-1-\alpha}\xi_{\ell-1}\}.
\]
Its $L^p$ norm is comparable to $\ell^{-1-\alpha}$ uniformly in
$p\ge2$: the upper bound is immediate, and the lower bound follows
from the event that the two signs in each of the two pairs are
opposite. Thus $\Theta_p(k)\asymp_\alpha (1+k)^{-\alpha}$
for $k\ge2$, with bounded coefficients at the first two lags.
Since the temporal component telescopes, the normalized sum differs
from the normalized sum of the $U_{ij}$ only by
$(V_n-V_0)\mathbf1/\sqrt n$. The long-run covariance is the
identity, and the finite-sample target adds an independent Gaussian
shift in the direction $\mathbf1$ with standard deviation
$O_\alpha(n^{-1/2})$ per coordinate. Both targets have marginal
standard deviations comparable to one and $g_\Sigma\asymp\sqrt L$.

For the maximum of the independent part,
\cite[Theorem~3 and Appendix~F.2]{CCKK} give a Kolmogorov lower bound
$cL^{3/2}/\sqrt n$ for precisely this two-point law. Moving the
threshold in the appropriate direction by $2\|V_0\|_\infty/\sqrt n$
carries this discrepancy over to the dependent sum, with a loss of at
most $C_\alpha\sqrt{L/n}$ by Gaussian anti-concentration. For the
finite-sample target one conditions in addition on its independent
Gaussian shift and uses the expected absolute value of the shift in
the same bound. Thus the lower bound remains of order
$L^{3/2}/\sqrt n$ for either target.

\paragraph{Dependence on the decay exponent.}
In the preceding example the temporal component telescopes and hence
does not test the role of $\alpha$. The next construction quantifies
the effect of the dependence itself.

\begin{proposition}[Accumulation over dyadic windows]\label{prop:productlower}
For each $\alpha>0$ there is a fixed bounded centered stationary
causal scalar process with
$\Theta_p(k)\le K_\alpha(1+k)^{-\alpha}$ for all $k\ge0$ and all
$1\le p\le\infty$. For either covariance target and all $n$
sufficiently large,
\begin{equation}\label{eq:lowresult}
 \Pr\{S_n\le0\}-\Pr\{Z^\Sigma\le0\}
 \ge \frac{c_\alpha}{\sqrt n}
     \sum_{\substack{R\in\mathcal D_n\\R\ge2}}R^{1/2-\alpha}.
\end{equation}
The constants $K_\alpha,c_\alpha^{-1}$ and the minimum sample
size can be bounded uniformly for $1/4\le\alpha\le1$.
\end{proposition}

The right-hand side of \eqref{eq:lowresult} has order $n^{-\alpha}$
for $0<\alpha<1/2$, order $(\log n)/\sqrt n$ at $\alpha=1/2$, and
order $1/\sqrt n$ above it. Hence a uniform bound of order $n^{-1/2}$
with bounded $K$ in a fixed dimension requires $\alpha>1/2$ in this
family of classes, in agreement with the scalar results of
\cite{Jirak23,Jirak26}. Letting $n\to\infty$ in the dyadic sum shows
that the constant in Theorem~\ref{th:product} must grow at least like
$(\alpha-1/2)^{-1}$ as $\alpha\downarrow1/2$. Repeating the scalar
coordinate gives the same lower bound for a maximum in any fixed
dimension. At the boundary, for fixed $d$ and bounded $K$, the lower
bound is $c(\log n)/\sqrt n$, while Corollary~\ref{th:critical} with
$p\asymp\log n$ gives $C(\log n)^{5/2}/\sqrt n$. The sharp power of
the logarithm at $\alpha=1/2$ remains open.
Proposition~\ref{prop:productlower} is proved in
Section~\ref{sec:low}.

\subsection{Outline of the proof}

The proof has an analytic part, which follows He and Cheng \cite{HC},
and a probabilistic part, which is new and deals with the dependence.

\paragraph{Reduction (Sections~\ref{sec:reduce}--\ref{sec:length}).}
We first replace the process by a sequence of stationary martingale
differences with finite memory. The errors of this replacement are
boundary terms, and they are small in $L^p$. To turn such a bound into
a bound for rectangle probabilities one needs to know that the sum
itself rarely falls into a thin strip around the boundary of a
rectangle. This is not known in advance. We obtain it from the
Gaussian comparison at shorter lengths: after conditioning on the
inputs that determine a boundary error, an independent piece of the
sum is still available, and its strip probabilities are controlled by
the comparison for that piece. This allows us to use the expected size
of a boundary error instead of a high quantile, at the price of
proving the comparison simultaneously for all lengths.

\paragraph{The analytic part
(Sections~\ref{sec:word}--\ref{sec:entropy}).}
The indicator of a rectangle is smoothed by the logistic test function
of \cite{CCKK}, and the sum is compared with the Gaussian along a
heat-flow interpolation. From \cite{HC} we take the variational
identity for logarithmic Hessians, the estimate of radial derivatives
by disjoint normal sectors and the entropy correction. In each
derivative of the test function, two directions will be evaluated in
a positive quadratic form, and all the remaining directions are
expanded in coordinates. Sections~\ref{sec:word}--\ref{sec:entropy}
provide the bounds needed for these operations.

\paragraph{Summing the dependence
(Sections~\ref{sec:tree} and~\ref{sec:product}).}
A single innovation affects all later rows, and there are two ways to
sum the resulting derivatives. The \emph{ordered expansion} in
Section~\ref{sec:tree} proves the comparison estimates for
Theorem~\ref{th:main}. It groups long lags into one signed
displacement and orders the shorter scales. The \emph{product
expansion} in Section~\ref{sec:product} proves them for
Theorem~\ref{th:product}. It assigns each component of the sum, in
the sense of the Hoeffding decomposition
\cite{Hoeffding,EfronStein}, to its innovation sites. For a component
involving $k$ sites, each ordered pair of its sites gets the weight
$1/k$. The $k^2$ squared weights then add up to one, so the covariance
is preserved even in directions of small variance. A change at the
earliest site of a tuple of diameter $R$ costs $O(R^{-\alpha})$ for
fixed $K$. Bessel's inequality keeps this order when squares are
summed over the second site, and the passage to an operator bound
costs $\sqrt R$. The resulting dyadic series converges for every
$\alpha>1/2$, even with the logarithms that arise from higher
projections.

\paragraph{Intermediate times
(Sections~\ref{sec:twoface}--\ref{sec:gap}).}
A direct absolute estimate of the normal second derivative of the
test function would cost $1/t$ in the Gaussian variance parameter $t$.
The entropy correction absorbs this term near the two ends of the
time interval. In between, the heat equation turns it into a time
derivative, and Section~\ref{sec:gap} integrates this derivative with
its sign. Section~\ref{sec:finish} closes the comparison
simultaneously over all lengths.

\paragraph{Reading the proof for $\alpha>1/2$.}
A reader interested only in Theorem~\ref{th:product} may use $H_0=1$,
$B=C_0 K$ and $h=A B/\sqrt n$ throughout. Section~\ref{sec:swap}
defines the discrepancy $\mathcal S$ and the interval normalization.
The product expansion in Section~\ref{sec:product} gives its own proof
of the estimates \eqref{eq:papp}--\eqref{eq:pcf} stated in
Section~\ref{sec:tree}. The two expansions share the differentiation
following \eqref{eq:papp}, the two-face estimate of
Lemma~\ref{lem:boxes} and the algebraic identities
\eqref{eq:gapfaces}--\eqref{eq:gapheat}. For the intermediate
interval one uses Lemma~\ref{lem:productgap}. In particular, the proof
of Theorem~\ref{th:product} uses neither the ordered scale budget
\eqref{eq:budget} nor the outgoing square function
\eqref{eq:square}.

\subsection{Notation and conventions}\label{sec:notation}

Constants $C,c$ may change at each occurrence. They are numerical in
the proof of Theorem~\ref{th:main} and may depend on $\alpha$ in the
proof of Theorem~\ref{th:product}. For a random vector $V$ we write
$\|V\|_{u,\infty}=\|\|V\|_\infty\|_u$. For matrices, $A:B$ is the
entrywise inner product, and for a quadratic form $Q$ we write
$Q[v]=v^\top Qv$ and $Q[u,v]=u^\top Qv$. The dyadic scales are
$\mathcal D_n=\{1,2,4,\ldots\}\cap[1,n]$, and $\mathcal N=e\,nd$ is
used in estimates of exceptional events. The filtration generated by
the innovations up to time $i$ is $\mathcal F_i$, with
$E_i=\E[\,\cdot\mid\mathcal F_i]$ and $\mathcal P_i=E_i-E_{i-1}$. A
superscript $(q)$ indicates that the innovation at site $q$ has been
replaced by an independent copy, and $\Delta_q$ is the difference
between the original and the replaced version.

The proof is long, and several letters are reused. From
Section~\ref{sec:reduce} on, $X_i$ is the process rescaled by the
$\sigma_j$, and the constant $K$ of the theorems appears only through
$B$; the letters $I,K,J$ are then used for the quadratic forms of
Section~\ref{sec:smooth}. The letter $b$ denotes a vector of thresholds
in $x=Y-b+s\mathbf1$, while $b_\ell$ are the dependence weights of
Section~\ref{sec:reduce} and $b_i$ are group sizes in
Sections~\ref{sec:tree} and~\ref{sec:product}. The letter $r$ is the
interpolation scale $\sqrt{1-t}$, except in the proof of
Lemma~\ref{lem:word}, where it is the length of a word, and in
Section~\ref{sec:low}, where it is a dyadic window length. The letter
$w$ is the smoothing width $hL$, a word in Section~\ref{sec:word},
and, with an index, the logistic weight $w_j=\partial_jf_0$. Other
local meanings are stated where they are used.

\section{Reduction to a martingale with finite memory}
\label{sec:reduce}

In this section we replace the normalized sum $S_n$ by a normalized
sum of stationary martingale differences which depend on only
finitely many innovations, and we record the moment bounds that will
be used throughout. From now on we rescale $X_{ij}$ by $\sigma_j$ and
write $X_i$ for the rescaled process; the rectangle distance is
invariant under this operation. We shall repeatedly use the following
consequence of the assumption $p\ge16\log(e\,nd)$: a componentwise
$L^p$ bound that is uniform over a number of indices polynomial in
$nd$ extends to the maximum over these indices, at the cost of a
constant depending only on the degree of the polynomial.

\subsection{Two choices of parameters}

Fix the requested length $n_{\max}$. The comparison will be proved
simultaneously for all lengths $n$ from one to $n_{\max}$, and we keep
the original standardization, the moment order $p$ and the parameters
$B,H_0,b_\ell$ introduced below fixed as $n$ varies. Set $b_0=1$ and
let $C_0$ be a sufficiently large constant. The two theorems
correspond to two choices of parameters.

For the \emph{ordered expansion} of Theorem~\ref{th:main}, fix an
integer $\kappa\ge1$ and put
\[
 \mathcal B=B_{n_{\max},\kappa},\qquad
 B=C_0\mathcal B,\qquad H_0=\kappa,\qquad
 b_\ell=\Theta_p(\ell)/\mathcal B\quad(\ell\ge1).
\]
In this case the nonincreasing weights $b_\ell$ satisfy
\begin{equation}\label{eq:budget}
 \sum_{R\in\mathcal D_n} c_R b_R\le1,\qquad
 \sum_{R\in\mathcal D_n} R b_R
       \bigg(\sum_{\substack{S\in\mathcal D_n\\S\ge R}} c_S b_S\bigg)^{\kappa-1}
 \le1 .
\end{equation}
Both inequalities follow from the definition of $B_{n_{\max},\kappa}$,
because the sums over $\mathcal D_n$ only decrease when $n_{\max}$ is
replaced by a smaller length $n$.

For the \emph{product expansion} of Theorem~\ref{th:product}, put
\begin{equation}\label{eq:hchoose}
 B=C_0 K,\qquad H_0=1,\qquad b_\ell=(1+\ell)^{-\alpha}\quad(\ell\ge1).
\end{equation}
We use the polynomial bound on $\Theta_p(\ell)$ only for
$0\le\ell\le n_{\max}$. Recall that each such tail still contains all
the coefficients $\theta_j(v)$ with $v\ge\ell$.

In both cases we set $\delta=B/\sqrt n$ and $\bar\delta=H_0\delta$,
and we have
\begin{equation}\label{eq:weakbudget}
\Theta_p(\ell)\le CB b_\ell\quad(0\le\ell\le n_{\max}),\qquad
 \sum_{R\in\mathcal D_n}\sqrt R\,b_R\le C .
\end{equation}
For the ordered expansion the second bound follows from
$c_R\ge\sqrt R$ and \eqref{eq:budget}. For the product expansion it is
a geometric series, which converges because $\alpha>1/2$.

\subsection{Projection and truncation}

Let $\mathcal F_i$ be the $\sigma$-field generated by the innovations
up to time $i$, and write $E_i=\E[\,\cdot\mid\mathcal F_i]$ and
$\mathcal P_i=E_i-E_{i-1}$. The martingale approximation of the
process is
\[
 \widetilde D_i=\sum_{\ell\ge0}\mathcal P_i X_{i+\ell}.
\]
The series converges in $L^p$ componentwise, since
$\|(\mathcal P_i X_{i+\ell})_j\|_p\le\theta_j(\ell)$: the projection
is the conditional expectation of the difference between
$X_{i+\ell}$ and its version with a resampled innovation at $i$. The
rows $\widetilde D_i$ are stationary martingale differences. Sums of
martingale differences will always be estimated by the following
standard inequality; see Rio \cite{Rio09}.

\begin{lemma}[Moments of martingale sums]\label{lem:mart}
Let $(d_i)$ be a finite scalar martingale difference sequence, in
forward or in reversed time. Then
\begin{equation}\label{eq:mart}
 \Big\|\sum_i d_i\Big\|_u\le
 \min\left\{\sum_i\|d_i\|_u,\sqrt{(u-1)\sum_i\|d_i\|_u^2}\right\},
 \qquad 2\le u\le p .
\end{equation}
\end{lemma}
\begin{proof}
The first bound is the triangle inequality. For the second we use
that $L^u$ is $2$-uniformly smooth for $u\ge2$
\cite{BCL,Pinelis}: the second derivative of
$t\mapsto\|f+tv\|_u^2$ is at most $2(u-1)\|v\|_u^2$. This follows by
differentiation and H\"older's inequality, the case of zero norm being
obtained by continuity or directly. We add one increment at a time,
with $f$ the sum of the preceding increments and $v$ the next one. The
linear term of the expansion vanishes by conditioning, which leaves
$\|f+v\|_u^2\le\|f\|_u^2+(u-1)\|v\|_u^2$. The argument is the same
with time reversed.
\end{proof}

Write $c_R(u)=\min(R,\sqrt{uR})$, so that $c_R(p)=c_R$.

\begin{lemma}[Boundary terms of the martingale approximation]
\label{lem:boundary}
For $1\le a\le n$, every coordinate $j$ and $2\le u\le p$,
\begin{equation}\label{eq:boundary}
 \begin{aligned}
 \left\|\sum_{i=1}^a (X_{ij}-\widetilde D_{ij})\right\|_u
 &\le 2\sum_{\ell\ge1} c_{\min(a,\ell)}(u)\theta_j(\ell)\\
 &\le C\sum_{R\in\mathcal D_n}c_R(u)\Theta_p(R)
 \le CB\sqrt u .
 \end{aligned}
\end{equation}
In particular, the long-run covariance of the rescaled process is
$\E\widetilde D_0\widetilde D_0^\top$.
\end{lemma}
\begin{proof}
Since the remote past is trivial, we can expand
$X_i=\sum_{\ell\ge0}\mathcal P_{i-\ell}X_i$. Fix a lag $\ell$. The
terms of lag $\ell$ in $\sum_{i\le a}X_i$ and in
$\sum_{i\le a}\widetilde D_i$ are projections $\mathcal P_kX_{k+\ell}$
whose projection times $k$ range over two intervals of length $a$,
shifted by $\ell$ against each other. Hence the two sums differ by the
contributions of two intervals of length $\min(a,\ell)$. Each of these
is a sum of martingale differences with norms at most
$\theta_j(\ell)$, and \eqref{eq:mart} gives the first inequality. For
the second, group the lags dyadically, including all the remaining
lags in the last group. The third inequality is
\eqref{eq:weakbudget}.

At order $u=2$, divide the first bound by $\sqrt a$. Each term of the
resulting series tends to zero as $a\to\infty$ with the law of the
process held fixed, and the series is dominated by a multiple of
$\sum_\ell\theta_j(\ell)<\infty$. By dominated convergence and the
orthogonality of martingale differences, $\operatorname{Cov}(S_a)$
converges to $\E\widetilde D_0\widetilde D_0^\top$.
\end{proof}

Next we truncate the memory. At a length $n$ let
$m_0=\lfloor n/100\rfloor$ and define
\[
 \widehat X_i=\E[X_i\mid\varepsilon_{i-m_0},\ldots,\varepsilon_i],
 \qquad
 \widehat D_i=\sum_{\ell=0}^{m_0}\mathcal P_i\widehat X_{i+\ell}.
\]
Thus $\widehat D_i$ is the martingale approximation of the truncated
process, and the row at time $i$ uses only the innovations in
$[i-m_0,i]$. By the conditional Jensen inequality, the dependence
coefficients of $\widehat X$ are bounded by those of $X$.

\begin{lemma}[Truncation]\label{lem:trunc}
For $1\le a\le n$, every coordinate $j$ and $2\le u\le p$,
\begin{equation}\label{eq:coupled}
 \begin{aligned}
 &\left\|\sum_{i=1}^a(X_{ij}-\widehat D_{ij})\right\|_u
 +\left\|\sum_{i=1}^a(\widetilde D_{ij}-\widehat D_{ij})\right\|_u\\
 &\qquad\le C\sum_{R\in\mathcal D_n}c_R(u)\Theta_p(R)
 \le CB\sqrt u .
 \end{aligned}
\end{equation}
The same holds on any interval of that length. For the ordered
expansion the left-hand side is also at most $CB$ at $u=p$.
\end{lemma}
\begin{proof}
Write $X_i-\widehat X_i$ as the sum over $\ell>m_0$ of the increments
obtained by conditioning on the last $\ell+1$ innovations instead of
the last $\ell$ innovations. For fixed $\ell$ these increments form a
reverse martingale difference sequence in $i-\ell$, relative to the
future starting there, and their component norms are at most
$\theta_j(\ell)$ by resampling. Thus, by \eqref{eq:mart}, for
$a\le n$,
\[
 \left\|\sum_{i=1}^a(X_{ij}-\widehat X_{ij})\right\|_u
 \le c_n(u)\Theta_p(m_0+1)
 \le C\sum_{R\in\mathcal D_n}c_R(u)\Theta_p(R).
\]
For the last inequality take the largest dyadic $R\le m_0+1$ and use
$c_n(u)\le200c_R(u)$. Combining this estimate with
\eqref{eq:boundary}, applied to both processes $X$ and $\widehat X$,
gives \eqref{eq:coupled}. The bound $CB$ at $u=p$ for the ordered
expansion follows from the first inequality in \eqref{eq:budget}.
\end{proof}

\subsection{Comparing the Gaussian targets}

We record two elementary rules for Gaussian vectors. The first is an
anti-concentration bound. Let $Z$ be a Gaussian vector with unit
marginal variances and $g=\E\|Z\|_\infty$. Then the probability that a
maximum $\max_j(Z_j-c_j)$ with arbitrary deterministic offsets falls
into an interval is at most $g$ times the length of the interval; this
is \eqref{eq:rad-gstrip}, which is proved in
Section~\ref{sec:radial}. Using both signs of each coordinate gives
the same bound for a neighborhood of the boundary of a rectangle. If
the marginal standard deviations are only bounded below by $c>0$, the
bound holds with an additional factor $1/c$ and with the width
computed after standardization. We refer to these facts as the
Gaussian strip bound.

The second rule compares two Gaussian vectors that are close
coordinatewise.

\begin{lemma}[Gaussian comparison]\label{lem:gausscompare}
Let $Z_1,Z_2$ be centered jointly Gaussian vectors in $\R^d$ with
marginal standard deviations in $[1/2,2]$ and
$\max_j\|(Z_1-Z_2)_j\|_2\le u$. Then their widths
$\E\|Z_i\|_\infty$ differ by at most $C u\sqrt L$, and the same holds
for the widths $g_1,g_2$ after standardization. Moreover
\begin{equation}\label{eq:gausscompare}
 \DR(Z_1,Z_2)\le C(g_1+g_2)u\sqrt L .
\end{equation}
\end{lemma}
\begin{proof}
The statement on the widths before standardization is the usual bound
for the expected maximum of $d$ centered Gaussian variables with
standard deviations at most $u$. After standardization it follows by
the triangle inequality, since the marginal standard deviations also
differ by at most $u$. For \eqref{eq:gausscompare} take two
independent copies of the pair $(Z_1,Z_2)$, scaled by $1/\sqrt2$, so
that each $Z_i$ is the sum of two independent halves. Change one half
at a time from the first law to the second, conditioning on the pair
that is being changed. The other half supplies the Gaussian strip
bound, which is linear in the width of the strip, and the expected
maximum displacement is at most $Cu\sqrt L$.
\end{proof}

Any coupling of two centered vectors with componentwise $L^2$ errors
at most $u$ gives a Gaussian coupling of the corresponding Gaussian
vectors with the same property, by taking the joint covariance matrix.

\paragraph{The standardized martingale rows.}
At a length $n$ put $s_j=\|\widehat D_{0j}\|_2$. We only consider
lengths for which $A\bar\delta L\le1/2$, where $A$ is a sufficiently
large constant; for the other lengths the trivial bound will suffice.
By \eqref{eq:coupled} and martingale orthogonality, the $s_j$ differ
from the long-run marginal standard deviations by at most
$CB/\sqrt n$. The latter differ from one by at most
$CB/\sqrt{n_{\max}}$ by \eqref{eq:boundary} at order two.
In particular $1/2\le s_j\le2$. We now let the vector $D_i$ consist of
$\widehat D_{ij}/s_j$ and its negative for each $j$, and put
\[
 m=2d,\qquad \Gamma=\E D_iD_i^\top,\qquad
 W=n^{-1/2}\sum_{i=1}^n D_i,\qquad
 Z=UG,\quad UU^\top=\Gamma,\qquad g=\E\|Z\|_\infty ,
\]
where $U$ has full column rank and $G$ is a standard Gaussian vector,
independent of all innovations. Thus $\Gamma$ has unit diagonal and
may be singular. Lemma~\ref{lem:gausscompare} gives
$|g-g_\Sigma|\le CB\sqrt{L/n}$, and hence $g\asymp g_\Sigma$.
Write $\Delta$ for the lower-orthant distance between $W$ and $Z$,
that is, the supremum of $|\Pr(W\le b)-\Pr(Z\le b)|$ over
$b\in\R^m$. For the signed vectors $\DR(W,Z)=\Delta$, since lower and
upper constraints on a signed pair of coordinates reduce to two upper
constraints; open endpoints follow by monotone limits.
Section~\ref{sec:length} transfers the bounds for $\Delta$ to the
original sum and the original target.

\subsection{What a single innovation changes}

Recall that $\Delta_q$ denotes the difference between the original
version of a variable and the version with the innovation at site $q$
replaced.

\begin{lemma}[Single-site changes]\label{lem:work}
With either choice of parameters,
\begin{equation}\label{eq:work}
 \max_j\|D_{ij}\|_p\le B,\qquad
 \max_j\|\Delta_qD_{q+\ell,j}\|_p\le B b_\ell
                    \quad(\ell\ge0).
\end{equation}
Moreover, for a whole interval of rows,
\begin{equation}\label{eq:block}
 \left\|\sum_{i=a}^b\Delta_qD_i\right\|_{p,\infty}
 \le C B b_{a-q}\qquad(q\le a\le b).
\end{equation}
\end{lemma}
\begin{proof}
Let $a>q$, and include the replacement at $q$ in the filtration.
Before scaling and adjoining the signs, the sum on the left of
\eqref{eq:block} is
\[
 \sum_{v\ge a} (E_b-E_{a-1})\,\Delta_q\widehat X_v .
\]
Indeed, the projections of a past variable vanish, so the inner sum of
projections telescopes, and the replacement commutes with the two
conditional expectations when these are taken on the enlarged space.
Apply the contraction property of conditional expectations and sum the
differences at a fixed coordinate. By \eqref{eq:weakbudget} this gives
the bound $CBb_{a-q}$ for each coordinate, and the maximum over the
$m$ coordinates costs a constant. For $a=q$ separate the first row and
use the defining series of $\widehat D_q$. This proves
\eqref{eq:block}. The second bound in \eqref{eq:work} follows by
taking a single row, and the first from the defining series; the
constants are absorbed by enlarging $C_0$. The argument includes the
case $b_\ell=0$.
\end{proof}

The next estimate bounds the effect of replacing the whole past of a
block of rows.

\begin{lemma}[Replacing the past at a cut]\label{lem:cut}
Let $D'_i$ be computed from a fresh independent stream of innovations
before time $a$ and from the original innovations from $a$ onward.
Then, for $a\le b$ and $2\le q\le p$,
\begin{equation}\label{eq:cut}
 \left\|\sum_{i=a}^b(D_i-D'_i)\right\|_{q,\infty}
 \le CB\sqrt{q+L}.
\end{equation}
\end{lemma}
\begin{proof}
Fix a coordinate of the sum of the original rows. Start with the
innovations from $a$ onward and then reveal the innovations at
$a-1,a-2,\ldots,a-m_0$, in this order. The change in the conditional
expectation of the sum when the site $s=a-k$ is revealed is the
conditional expectation of the single-site difference at $s$, given
all the inputs revealed up to that step. Its $L^u$ norm for
$u=\max(q,\lceil L\rceil)\le p$ is therefore at most $CB b_k$, by
\eqref{eq:block}. These changes are martingale differences. Over
$R\le k<2R$ the inequality \eqref{eq:mart} bounds their sum by
$CB\sqrt{uR}\,b_R$ in $L^u$, and summing over the scales with
\eqref{eq:weakbudget} gives $CB\sqrt u$. The sum formed with the fresh
past has the same initial conditional expectation. Apply the same
estimate to this second sum and take the difference. The maximum over
the coordinates costs at most $m^{1/u}\le e$, which proves the claim.
\end{proof}

\section{The smoothed rectangle and its comparison}\label{sec:smooth}

This section introduces the smooth test function, the interpolation
between the sum and the Gaussian vector, and the form of the
concentration estimate that will be propagated through the proof. The
construction is that of \cite{HC}, with the logistic smoothing of
\cite{CCKK}.

\subsection{Test functions and quadratic forms}

Take $A$ sufficiently large and put
\[
 h=A\bar\delta=A H_0\delta,\qquad w=hL.
\]
We work at lengths for which $w\le1/2$; for the other lengths the
trivial bound one suffices. Here $h$ is the smoothing scale and $w$ is
the width over which thresholds will be averaged. For $0\le t\le1$ let
$r=\sqrt{1-t}$ and put
\[
 \pi_0(x)=\left(1+\sum_{j=1}^m e^{x_j/h}\right)^{-1},
 \quad \pi_j(x)=e^{x_j/h}\pi_0(x),\quad
 f_0(x)=1-\pi_0(x),\quad f_t(x)=\E f_0(x+\sqrt t Z).
\]
Thus $f_0$ is a smooth version of the indicator of
$\{\max_jx_j>0\}$, and $f_t$ is its evolution under the heat flow
with covariance $\Gamma$. We use the following notation at any
spatial argument, suppressing $t$:
\begin{gather*}
 p_j=\partial_j f_t,\qquad P=\sum_jp_j,\qquad H=D^2 f_t,\\
 I=\sum_j\frac{\nabla p_j\otimes\nabla p_j}{p_j},
 \qquad K=-\sum_j p_jD^2\log p_j,\\
 J=I+K=2I-D^2P,\qquad
 \mathcal I=\Gamma:I,\qquad \mathcal J=\Gamma:J .
\end{gather*}
The positive function $p_j$ is the weight of the $j$th face of the
smoothed orthant. For positive semidefinite forms we write
$J_x[v]=v^\top J(x)v$. The form $J$ is the quantity against which all
second-order errors are measured; it will be used to control two
directions of a derivative at once.

For a threshold vector $b\in\R^m$ write
\[
 Y=rW,\qquad x=Y-b+s\mathbf1,\qquad
 \langle u\rangle=\frac1{2w}\int_{-w}^w u(s)\,ds,
 \qquad F(t,b)=\langle \E f_t(x)\rangle .
\]
Since $\E f_t(x)=\E f_0(rW+\sqrt tZ-b+s\mathbf1)$ for independent $W$
and $Z$, the function $F(\cdot,b)$ interpolates between the sum at $t=0$
and the Gaussian vector at $t=1$. Gaussian integration by parts gives
the heat equation $\partial_t f_t=\Gamma:D^2 f_t/2$. All derivatives
at fixed $h>0$ used in this identity are bounded.

\subsection{Removing the smoothing}

For independent unit exponential variables $E_0,\ldots,E_m$, let
$\tau_j=h\log(E_j/E_0)$. Conditioning on $E_0$ shows that
$f_0(x)=\Pr\{\max_j(x_j-\tau_j)>0\}$. Thus $f_0$ is the probability
of leaving an orthant with random logistic thresholds.

\begin{lemma}[Removing the smoothing]\label{lem:unsmooth}
With $\Delta$ the lower-orthant distance between $W$ and $Z$,
\begin{equation}\label{eq:unsmooth}
 \Delta\le C\big\{\sup_b|F(0,b)-F(1,b)|+gw\big\}.
\end{equation}
\end{lemma}
\begin{proof}
Let $s$ be uniform on $[-w,w]$ and independent of the exponential
variables, and put $\xi=s\mathbf1-\tau$. For $v=Cw$, the exponential
tails of each logistic variable and a union bound give
$\beta=\Pr(\|\xi\|_\infty>v)\le1/4$. For
$D(b)=\Pr(W\le b)-\Pr(Z\le b)$ we have
$F(1,b)-F(0,b)=\E D(b-\xi)$. On the event $\{\|\xi\|_\infty\le v\}$,
$D(b+v\mathbf1-\xi)\ge D(b)-2gv$ by monotonicity and the Gaussian
strip bound. On the complementary event it is at least $-\Delta$. The
shift by $-v\mathbf1$ gives the reverse inequality. Taking suprema
over $b$ and using $1-2\beta\ge1/2$ proves the claim.
\end{proof}

\subsection{The strip estimate and row estimates}

For an interval $\Lambda$ of row times write
$W_\Lambda=n^{-1/2}\sum_{i\in\Lambda}D_i$. The concentration estimate
used in the proof has the form
\begin{equation}\label{eq:strip}
 \Pr\{\max_{j\in J_0}((W_\Lambda)_j-b_j)\in I_0\}
 \le C G_*(|I_0|+w)
\end{equation}
for every nonempty subset $J_0$ of coordinates, every finite interval
$I_0$ and all thresholds. We call \eqref{eq:strip} the strip estimate
with constant $G_*$. For the full sum it holds with $G_*=g+\Delta/w$,
by comparing the two distribution functions and using the Gaussian
strip bound. The version for intervals of length at least $n/20$ is
proved in Section~\ref{sec:length}.

We shall work with inputs in which some innovations have been
replaced by independent copies. A \emph{product input} uses at each
site either the original innovation or one of its independent copies,
the choice being fixed in advance; it has the same law as the original
stream. A row computed from such an input is called a \emph{hybrid
row}. Every hybrid row $V$, with $\ell=0$, and every single-site
difference $V$ of lag $\ell$ on a product input satisfy
\begin{equation}\label{eq:plag}
 \|V\|_{p,\infty}\le CB b_\ell,\qquad
 \|v^\top V\|_2\le2(v^\top\Gamma v)^{1/2}
 \quad(v\in\R^m).
\end{equation}
The first bound is \eqref{eq:work}. The second holds because each
version of a row has the same marginal law as $D_i$.

\section{Comparison over shorter intervals}\label{sec:length}

Estimates are transferred between different lengths by means of
independent pieces of the sum. The difficulty is that a boundary error
is random. If we condition on the inputs that determine it, at least
one independent piece of the sum is left, and this piece can be used
to estimate a strip probability. In this way the expected width of a
boundary error can be used in place of a high quantile.

\subsection{The family of comparisons}

Fix the requested length $n_{\max}$ and the standardization by the
requested target, and keep $B,H_0,p$ fixed as the length varies. Write
$m_0(a)=\lfloor a/100\rfloor$, and use a superscript $[a]$ on
$\widehat X_i,\widehat D_i$ to indicate memory $m_0(a)$. At a length
$a$ set $\Delta_a=1$ if $A H_0 B L/\sqrt a>1/2$. Otherwise let
$\Delta_a$ be the rectangle distance between
$a^{-1/2}\sum_{i=1}^a\widehat D_i^{[a]}$ and the centered Gaussian
vector with the same covariance; this equals the lower-orthant
distance for the standardized signed coordinates. Define
\[
 D_*=\max_{1\le a\le n_{\max}}\sqrt a\,\Delta_a .
\]
The goal of the whole proof is a bound for $D_*$. The following
proposition shows that such a bound gives both the strip estimate on
long intervals and the comparison for the original sum.

\begin{proposition}[Transfer between lengths]\label{prop:transfer}
Consider a length $n\le n_{\max}$ with $w=A H_0 B L/\sqrt n\le1/2$.
\begin{enumerate}
\item The strip estimate \eqref{eq:strip} holds at length $n$ for
every interval $\Lambda\subset\{1,\ldots,n\}$ of length at least
$n/20$, with
\begin{equation}\label{eq:undo}
 G_* = g+g_\Sigma+D_* /(A H_0 B L).
\end{equation}
\item At the requested length $n=n_{\max}$,
\begin{equation}\label{eq:fulltransfer}
 \DR(S_n,Z^\Sigma)
 \le C\big\{g_\Sigma B\sqrt L+D_*\big\}/\sqrt n .
\end{equation}
\end{enumerate}
\end{proposition}

When $w>1/2$ at $n=n_{\max}$, the bound \eqref{eq:fulltransfer} is
trivial by the definition of $D_*$. We shall use
\eqref{eq:fulltransfer} only after the bound for $D_*$ has been
closed. The rest of this section proves the proposition.

\subsection{Eight independent pieces}

All the piece lengths $b$ below satisfy $n/200\le b\le n$ for large
enough $A$. At those lengths the marginal standard deviations
of $\widehat D_i^{[b]}$ lie in $[1/2,2]$, and the corresponding
standardized Gaussian widths are comparable to $g_\Sigma$.
To see this, compare each normalized sum with the normalized sum of
$\widetilde D_i$ of the same length by the coordinatewise
$L^2$ estimate in \eqref{eq:coupled}. The resulting Gaussian coupling
has coordinate errors at most $CB/\sqrt b$, and the long-run target
is within $CB/\sqrt{n_{\max}}$ of the requested target in the same
sense by \eqref{eq:boundary}. By Lemma~\ref{lem:gausscompare} the
error in the width is at most $CB\sqrt{L/n}$. This reasoning also
applies if a piece length has been assigned the trivial distance one.

Let $\Lambda$ have length at least $n/20$ in $\{1,\ldots,n\}$, and
split it into eight consecutive intervals $I$ as evenly as possible.
For $b=|I|$ take the original innovations on $I$ and a separate
independent stream before $I$, fresh for each piece. Quantities formed
on this input are denoted by a prime, and we put
\[
 Y_I=n^{-1/2}\sum_{i\in I}\widehat D_i^{[b]\prime},
 \qquad Y_\Lambda=\sum_I Y_I .
\]
These vectors are independent across the pieces. By stationarity and
the definition of $D_*$, every $Y_I$ has rectangle distance at most
$D_*/\sqrt b$ from its Gaussian counterpart. Comparing both endpoints
of an interval with the Gaussian vector, and using that the factor
$\sqrt{b/n}$ is bounded below, we find that the strip probabilities of
$Y_I$, allowing either sign and any marginal rescalings in $[1/2,2]$,
are bounded by
\begin{equation}\label{eq:pieceprob}
 C g_\Sigma u+C D_*/\sqrt n
\end{equation}
for every interval of width $u$ and every subset of coordinates
and thresholds as in \eqref{eq:strip}. The same estimate holds for
$Y_\Lambda$, by conditioning on seven of the pieces. More generally,
let $R$ be a nonnegative random radius that is determined by the
inputs outside one of the eight independent piece streams. Condition
on all those outside inputs. After integration, the probability of a
strip of width $u+cR$ about a fixed interval is then at most
$C_c g_\Sigma(u+\E R)+C D_*/\sqrt n$.

\subsection{Locating the boundary terms}

We compare $Y_\Lambda$ with
$V_\Lambda=n^{-1/2}\sum_{i\in\Lambda}\widehat D_i^{[n]}$,
and also with $S_n$ when $\Lambda$ is the full interval. This is done
in four steps, and in each step we record which inputs determine the
error. All errors below are described before division by $\sqrt n$.

\paragraph{Step 1: from martingale rows to observations.}
First replace $\widehat D_i^{[n]}$ on $\Lambda$ by
$\widehat X_i^{[n]}$. In the comparison that starts from $S_n$ we
begin directly with $X_i$ and omit this step. For any finite memory
$M$ and any interval $[u,v]$, the difference between the two sums
consists of one term supported on $[u-M,u-1]$ and another supported on
$[v-M+1,v]$. Indeed, at a lag $\ell\le M$ the projection times in the
first boundary term are before $u$, with observation times at least
$u$. The projections in the other term have times at most $v$ and
observation times greater than $v$. Each projection uses the inputs
from the observation time minus $M$ through its projection time.
The argument of \eqref{eq:boundary} at order
$q=\max(4,\lceil L\rceil)$ bounds the expected maximum norm of
each boundary term by
\[
 C\sqrt q\sum_{R\in\mathcal D_n}\sqrt R\,\Theta_p(R)
 \le CB\sqrt L .
\]
Here the maximum over the coordinates costs $d^{1/q}\le e$, and the
lags are grouped within each coordinate before maximizing.

\paragraph{Step 2: shortening the memory.}
Next, on each piece $I$ replace $\widehat X_i^{[n]}$, or $X_i$ in
the full-data comparison, by $\widehat X_i^{[b]}$ on the original
inputs. The reverse martingale truncation estimate of
Lemma~\ref{lem:trunc} at order
$q'= \lceil 16\log(e\,n d)\rceil\le p$ bounds the maximum norm of
this sum of differences in $L^{q'}$ by
\[
 C c_b(q')\Theta_p(m_0(b)+1)\le CB\sqrt L.
\]
For the ordered expansion the left-hand side is at most $CB$ by
\eqref{eq:budget}, applied at the largest dyadic scale below or equal
to $m_0(b)+1$. For the product expansion it is bounded by
$CB\sqrt{\log(e\,n d)}\, n^{1/2-\alpha}\le CB\sqrt L$, using the same
dyadic scale, $b\ge n/200$ and $\alpha>1/2$. Markov's inequality at
a sufficiently large multiple of this bound gives a deterministic
radius $CB\sqrt L$ outside a set of probability at most
$(e\,nd)^{-10}$, for all eight pieces together.

\paragraph{Step 3: a fresh past.}
Replace $\widehat X_i^{[b]}$ on $I$ by its version with a fresh past.
For a site $s<\min I$, the coordinatewise $L^q$ change of the sum
caused by replacing that site is at most $\Theta_p(\min I-s)$, by
summing the individual coefficients. Reveal the past backwards as in
the proof of \eqref{eq:cut}. Applying \eqref{eq:mart} at order $q$
yields an expected maximum change bounded by
$C\sqrt q\sum_R\sqrt R\,\Theta_p(R)\le CB\sqrt L$.
This change depends only on the inputs of the piece, its own fresh
past and the preceding $m_0(b)$ original sites.

\paragraph{Step 4: back to martingale rows.}
Finally replace the fresh-past observations by
$\widehat D_i^{[b]\prime}$ on that piece. The two boundary estimates
of Step~1 apply again, now within the stream of the piece.

\paragraph{Independence of the radii.}
Each of the random radii obtained in Steps~1, 3 and~4 uses at most
three piece streams. Indeed, the two boundary intervals of length
$m_0(n)$ are treated separately, and each can intersect at most three
pieces since $b\ge n/200$. The original innovations outside $\Lambda$
are independent of all the piece streams. Thus \eqref{eq:pieceprob}
applies to each radius separately. To see the transfer explicitly,
suppose that the maximum for $V_\Lambda$ lies in an interval. Then the
maximum for $Y_\Lambda$ lies in its enlargement by the sum of the
radii divided by $\sqrt n$, apart from the exceptional probability of
Step~2. This enlargement is contained in the union of the enlargements
by each single radius multiplied by the number of radii, which is an
absolute constant. The same reasoning applies to a crossing of the
boundary of a rectangle in the comparison with $S_n$.

\subsection{Proof of Proposition~\ref{prop:transfer}}

For $V_\Lambda$ the preceding steps give the bound
$C g_\Sigma(|I_0|+B\sqrt{L/n})+C D_*/\sqrt n$
on the strip probability; the negligible exceptional term is included
by enlarging the constant. Rescale by the marginal standard
deviations at length $n$ and adjoin the signs, with the corresponding
bounded rescalings throughout. Since $B\sqrt{L/n}\le w$ and
$D_*/\sqrt n=wD_*/(AH_0BL)$, this proves \eqref{eq:strip} with
$G_*$ as in \eqref{eq:undo}.

For $S_n$ at the requested length $n=n_{\max}$, the same argument
bounds the rectangle distance to $Y_\Lambda$ by the stated cost with
$|I_0|=0$. Replace each independent piece by its Gaussian counterpart,
one at a time, at a total cost $C D_*/\sqrt n$. The resulting Gaussian
vector for $Y_\Lambda$ has a coupling to the requested target with
coordinatewise $L^2$ errors at most $CB/\sqrt n$. To see this, repeat
the preceding comparisons of sums at order two for each fixed
coordinate, before taking maxima or applying Markov's inequality.
Each comparison costs $CB$ before normalization. The long-run option
also uses \eqref{eq:boundary} at order two. Applying
\eqref{eq:gausscompare} gives \eqref{eq:fulltransfer}.

\section{A coordinatewise derivative estimate}
\label{sec:word}

The expansions of Sections~\ref{sec:tree} and~\ref{sec:product}
produce derivatives of the test function of high order, evaluated on
row differences at many different lags. A bound on each multilinear
derivative in the maximum norm of its arguments would lose
information when different coordinates are large at different lags.
Instead we expand all but two of the arguments in coordinates, and for
each choice of coordinate labels we bound the derivative by a positive
quadratic form in the two remaining arguments. The sum of these forms
over all labels is controlled by $J$.

\begin{lemma}[Two directions and a summable envelope]\label{lem:word}
Fix $t\ge0$, $h>0$ and $x\in\R^m$. At a point $y$ let
\[
 p_j=\partial_j f_t,\quad P=\sum_j p_j,\quad
 I=\sum_j\frac{Dp_j\otimes Dp_j}{p_j},\quad
 J=2I-D^2P.
\]
We have
\begin{equation}\label{eq:wordstable}
 0\preceq J_{x+z}\preceq C J_x\quad(\|z\|_\infty\le h),
 \quad J_x[v]\le C h^{-2}\sum_j p_j(x)v_j^2
                 \le C h^{-3}\|v\|_\infty^2 .
\end{equation}
For $k\ge2$ take either of the $(k+1)$-linear forms
\[
 T=D^{k+1} f_t\quad\text{or}\quad T=hD^{k-1}J.
\]
In the latter form the last two arguments evaluate $J$. Select
any two slots for $u,v$ and fill the remaining slots in order with
$e_{a_1},\ldots,e_{a_{k-1}}$. Denote this evaluation by
$T[u,v\,;\mathbf a]$, where $\mathbf a\in\{1,\ldots,m\}^{k-1}$.
There are positive semidefinite forms $Q_{\mathbf a}$, depending on
the selected slots, on $T$ and on the base point $x$, such that
\begin{equation}\label{eq:wordbound}
 \begin{aligned}
 |T_{x+z}[u,v\,;\mathbf a]|
   &\le h^{2-k}\sqrt{Q_{\mathbf a}[u]\,Q_{\mathbf a}[v]}
       &&(\|z\|_\infty\le h),\\
 \sum_{\mathbf a}Q_{\mathbf a}&\preceq C_k J_x,
       & C_k&\le C^k k!.
 \end{aligned}
\end{equation}
In particular, the forms are independent of $z,u,v$. All constants are
uniform in the ambient dimension, the Gaussian covariance and its rank.
\end{lemma}

The essential point is that the same forms $Q_{\mathbf a}$ serve for
all displacements $z$ with $\|z\|_\infty\le h$. The proof expresses
every coordinate derivative of $p_j$ through positive weights indexed
by words, and controls the logarithmic derivatives of these weights by
the variational identity of \cite{HC}.

\begin{proof}
\textit{Step 1: positive weights.}
A word $w$ is a nonempty ordered list of coordinate indices, with
repetitions allowed. Let $r=|w|$ be its length and let $n_a(w)$ count
the occurrences of $a$ in the list. With $U_t=\sqrt{t}\,U$ define
\[
 W_w(y)=h^{-1}\pi_0(y)\prod_{a\in w}\pi_a(y),\quad
 p_w(y)=\E W_w(y+U_tG),\quad s_w=D\log p_w,\quad
 K_w=-D^2\log p_w.
\]
For a single letter $j$ this is $p_j=\partial_j f_t$.
Write $wa$ for the word with $a$ appended. Since
$h\partial_a\pi_0=-\pi_0\pi_a$ and
$h\partial_a\pi_b=\pi_b(\mathbf1_{\{a=b\}}-\pi_a)$, direct
differentiation gives
\begin{equation}\label{eq:wordstep}
 h\partial_a p_w=n_a(w)p_w-(r+1)p_{wa},\quad
 \sum_{a=1}^m p_{wa}\le p_w .
\end{equation}
We will use the forms $E_w=s_w\otimes s_w+K_w$. For single letters,
$\sum_j p_j E_j=J$ by the identity
$p_jD^2\log p_j=D^2p_j-Dp_j\otimes Dp_j/p_j$.

\medskip\noindent
\textit{Step 2: curvature.}
For each $w$ tilt the standard Gaussian law by the density
$W_w(y+U_t g)/p_w(y)$, and denote the resulting law by $\nu_w$.
At $y+U_tg$ put $\pi=(\pi_1,\ldots,\pi_m)^\top$ and
\[
 A_w=-D^2\log W_w
 =\frac{r+1}{h^2}(\operatorname{diag}\pi-\pi\pi^\top).
\]
The variational identity of He and Cheng
\cite[Appendix~A, (A.6)]{HC}, which is in the spirit of the
Brascamp--Lieb inequality \cite{BL,HS}, takes the following form for
these weights. The infimum is over smooth compactly supported scalar
functions on the Gaussian space:
\begin{equation}\label{eq:wordvariational}
 K_w[v]=\inf_\psi\int
 \left\{ A_w[v-U_t\nabla\psi]
       +|\nabla\psi|^2+\|D^2\psi\|_{\rm F}^2\right\}\,d\nu_w .
\end{equation}
Since \cite{HC} states the identity for single letters, we verify the
extension to words. Set $V=-\log W_w$ and
$\psi_v=D_vV(y+U_tg)$. Differentiation gives
$K_w[v]=\int A_w[v]\,d\nu_w-\operatorname{Var}_{\nu_w}\psi_v$.
Consider the operator
$\mathcal L=-\Delta_g+(g+U_t^\top\nabla V)\cdot\nabla_g$.
Its range on smooth compactly supported functions is dense in the
mean-zero subspace of $L^2(\nu_w)$, by the argument of
\cite[(A.7)--(A.10)]{HC}. The hypotheses of that argument hold because
the density is smooth and positive with locally bounded inverse, and
$\nu_w$ is a probability law. In detail, suppose that $u$ is
orthogonal to the range and that the density is proportional to
$e^{-Q}$. Then
$\operatorname{div}(e^{-Q}\nabla u)=0$ in the sense of distributions.
For every smooth compactly supported $\chi$,
$\Delta(\chi u)=\operatorname{div}((\chi\nabla Q+2\nabla\chi)u)
+(\Delta\chi-\operatorname{div}(\chi\nabla Q+2\nabla\chi))u$.
All the quantities on the right, before the divergence is taken, are
in $L^2$ for Lebesgue measure. Taking Fourier transforms on
frequencies of length at least one therefore gives $\chi u\in H^1$.
Testing the divergence equation with $\chi^2 u$, by approximation,
gives
$\int\chi^2|\nabla u|^2\,d\nu_w\le4\int u^2|\nabla\chi|^2\,d\nu_w$.
With expanding cutoffs the right-hand side tends to zero.
Hence $u$ is constant. The density of the range gives
\[
 \operatorname{Var}_{\nu_w}\psi_v
 =\sup_\psi \int\{2\psi_v\mathcal L\psi-(\mathcal L\psi)^2\}\,d\nu_w .
\]
Integration by parts gives
$\int\psi_v\mathcal L\psi\,d\nu_w
 =\int A_w[v,U_t\nabla\psi]\,d\nu_w$.
A second integration by parts gives
$\int(\mathcal L\psi)^2\,d\nu_w
 =\int(\|D^2\psi\|_{\rm F}^2+|\nabla\psi|^2+A_w[U_t\nabla\psi])\,d\nu_w$.
Completing the square proves \eqref{eq:wordvariational}.

Write $t_a=p_{wa}/p_w=\int\pi_a\,d\nu_w$.
Taking $\psi=0$ in \eqref{eq:wordvariational} gives
\begin{equation}\label{eq:worddiag}
 0\preceq K_w\preceq (r+1)h^{-2}\operatorname{diag}(t_1,\ldots,t_m).
\end{equation}
Also $h s_w v=\sum_{a\in w}v_a-(r+1)\sum_a t_a v_a$, by
\eqref{eq:wordstep}. For $w=(j)$, summing these estimates with the
weights $p_j$ uses $\sum_j p_{ja}\le p_a$, which holds by the symmetry
of the two-letter weights. Hence $J[v]\le C h^{-2}\sum_j p_j v_j^2$.
The bound $\sum_j p_j\le1/h$ follows from the definition, and this
proves the last two inequalities in \eqref{eq:wordstable}.

\medskip\noindent
\textit{Step 3: moving the argument.}
For $\|z\|_\infty\le h$ each ratio $\pi_a(y+z)/\pi_a(y)$, including
the baseline $a=0$, is between $e^{-2}$ and $e^2$. The ratios for
$p_w$ and for the tilted densities are therefore between $C^{-r}$ and
$C^r$. With $v_0=0$ the identity
\[
 A_w[v]=\frac{r+1}{2h^2}
   \sum_{a,b=0}^m\pi_a\pi_b(v_a-v_b)^2
\]
gives the corresponding comparison of the integrands in
\eqref{eq:wordvariational}. It follows that
$K_w(x+z)\preceq C^r K_w(x)$.
Integrating $Ds_w=-K_w$ along the segment from $x$ to $x+z$, and using
\eqref{eq:worddiag} on $z$, gives
\[
 |s_w(x+z)v|\le |s_w(x)v|+C^r\sqrt{K_w(x)[v]}.
\]
Consequently $E_w(x+z)\preceq C^r E_w(x)$. For single letters this
proves the first part of \eqref{eq:wordstable}. At the displaced point
$y=x+z$ it also gives
\begin{equation}\label{eq:wordtwo}
 |D^b p_w(y)[v_1,\ldots,v_b]|
 \le C^r p_w(x)\prod_{i=1}^{b}\sqrt{E_w(x)[v_i]},
 \quad b=0,1,2 .
\end{equation}
For $b=2$ use $D^2p_w=p_w(s_w\otimes s_w-K_w)$ and the
Cauchy--Schwarz inequality.

\medskip\noindent
\textit{Step 4: summing over the next letter.}
At the fixed point $x$, the forms satisfy
\begin{equation}\label{eq:wordchildren}
 \sum_{a=1}^m p_{wa} E_{wa}\preceq C p_w E_w .
\end{equation}
Indeed, $d\nu_{wa}=(\pi_a/t_a)d\nu_w$ and
$A_{wa}=(r+2)A_w/(r+1)$. Use the same $\psi$ for every child $wa$
in \eqref{eq:wordvariational} and take the infimum after the
summation. This bounds the sum of the curvatures by
$(r+2)p_w K_w/(r+1)$. For the scores, differentiate
$h\partial_a\log p_w=n_a(w)-(r+1)t_a$ to obtain
\[
 s_{wa}v=s_wv+\frac{h K_w[e_a,v]}{(r+1)t_a}.
\]
By \eqref{eq:worddiag},
$\sum_a K_w[e_a,v]^2/t_a\le (r+1)h^{-2}K_w[v]$.
This follows by conjugating the matrix bound with the inverse square
root of $\operatorname{diag}(t_a)$ and squaring the resulting positive
matrix. Squaring the score identity, weighting by $p_{wa}$ and summing
now proves \eqref{eq:wordchildren}.

\medskip\noindent
\textit{Step 5: coordinate differentiation.}
Start with the single letter $j$. For any ordered list $\mathbf a$
of $l$ coordinate derivatives, expand
$h^l\partial_{\mathbf a}p_j$ by repeated use of \eqref{eq:wordstep}.
Each step either keeps the word or appends the specified letter.
For each branch of this expansion let $w$ be the resulting word and
$\lambda$ the absolute product of the multipliers in
\eqref{eq:wordstep}. Then
\begin{equation}\label{eq:wordmass}
 \sum_{\mathbf a,\,\mathrm{branches}}\lambda\, p_w(x)\, B_w
 \preceq C^l(l+1)!\,p_j(x)\, B_{(j)},
 \quad B_w=1\ \text{or}\ E_w(x).
\end{equation}
For $B_w=1$ this is an inequality between scalars. To prove it, note
that at a word of length $r$ the total multiplier of the terms that
keep the word is $r$, and the new words cost at most $C(r+1)$ by
\eqref{eq:wordstep} and \eqref{eq:wordchildren}. The length before
step $b$ is at most $b$, and \eqref{eq:wordmass} follows by iteration.

For $T=D^{k+1}f_t$, use one coordinate slot $j$ to write the tensor as
$D^kp_j$, and expand the other $k-2$ coordinate slots first. For fixed
coordinates, \eqref{eq:wordtwo} bounds the terms by
\[
 C^k h^{2-k}\lambda p_w(x)\sqrt{E_w(x)[u]E_w(x)[v]} .
\]
The Cauchy--Schwarz inequality over the branches gives
\eqref{eq:wordbound} with
$Q_{\mathbf a}=C^k\sum_{\mathrm{branches}}\lambda p_w(x) E_w(x)$.
The sum over $\mathbf a$ is controlled by \eqref{eq:wordmass} and
$\sum_j p_j E_j=J$.

\medskip\noindent
\textit{Step 6: the derivatives of $J$.}
The term $hD^{k+1}P$ of $hD^{k-1}J$ is treated by the same argument,
with all $k-1$ coordinate slots differentiated on $p_j$ and an
additional sum over $j$. It remains to treat
$hD^{k-1}(Dp_j\otimes Dp_j/p_j)$, summed over $j$.
Label the $k-1$ differentiation slots and distribute them among the
two numerator factors and an ordered list of $b-2$ factors coming from
the reciprocal. Let $l_1,l_2\ge0$ count the slots of the two numerator
factors, and $l_i\ge1$ those in each subsequent factor, so that
$\sum_i l_i=k-1$. There are $(k-1)!/\prod_i l_i!$ distributions
with these counts, each with sign $(-1)^{b-2}$. To see this, expand
$1/(p_j+\Delta p_j)$ as a geometric series in $\Delta p_j/p_j$
up to degree $k-1$, where $\Delta p_j$ is the increment under
translation; each factor of the increment receives at least one
differentiation slot. Adding the two arguments of $J$ to their
respective numerator factors gives, apart from the sign and $h$,
\[
 p_j(y)^{1-b}\prod_{i=1}^{b}D^{s_i}p_j(y)[\text{slots in }I_i],
 \quad s_i=l_i+\mathbf1_{\{i\le2\}},\quad |I_i|=s_i,
 \quad \sum_i s_i=k+1 .
\]

For each factor first expand its coordinate slots, and then apply
\eqref{eq:wordtwo} to the designated slots that it contains. Let
$w_i$ be the resulting word in factor $i$ and $\lambda_i$ its
multiplier. Write $i_u,i_v$ for the factors that receive $u$ and $v$,
respectively; they may coincide. The sum of the word lengths is at
most $b+k-1\le 2k$, so the comparison with the fixed base point and
the prefactor $h$ give the bound
\[
 C^k h^{2-k}\,M\sqrt{E_{w_{i_u}}(x)[u]\, E_{w_{i_v}}(x)[v]},
 \quad M=p_j(x)^{1-b}\prod_i \lambda_i p_{w_i}(x).
\]
For each branch use $M(E_{w_{i_u}}(x)+E_{w_{i_v}}(x))$ as a common
quadratic form. Its sum over all coordinates and branches is at most
$C^k p_j(x) E_j(x)\prod_i(s_i+1)!$. This follows by applying
\eqref{eq:wordmass} independently to the factors, with a form in
one factor and scalars in all the others; the factors $p_j(x)$ cancel
all but one power in $M$. Multiplying by the number of distributions
costs at most $C^k k!$ in total for each size pattern, since
\[
 \frac{(k-1)!}{\prod_i l_i!}\prod_i(s_i+1)!
 \le (k-1)!\prod_i 4^{s_i}=(k-1)!\,4^{k+1}.
\]
The possible $(s_1,\ldots,s_b)$ are compositions of $k+1$, so there
are at most $2^k$ size patterns. Include the positive constants in
these forms, and sum them over branches, terms and $j$ at each
$\mathbf a$. By the Cauchy--Schwarz inequality, the sum of the
geometric means is bounded by the geometric mean of the sums. The
resulting forms $Q_{\mathbf a}$ satisfy both assertions of
\eqref{eq:wordbound}.
\end{proof}

\section{A resampling identity for the Gaussian comparison}\label{sec:swap}

The derivative of $F(t,b)$ in $t$ is a Stein-type discrepancy between
the sum and a Gaussian vector. In this section we define this
discrepancy and express it, by resampling single innovations, through
terms with one more derivative. This operation is the basic step of
both expansions.

Let $\Lambda$ be a contiguous subinterval of $\{1,\ldots,n\}$. In
this section the sum and the argument of the test function are
\[
 W=\frac1{\sqrt n}\sum_{i\in\Lambda}D_i,\qquad
 Y=rW,\qquad x=Y-b+s\mathbf1,\qquad 0\le r\le1 .
\]
Thus $W$ has covariance $c_\Lambda\Gamma$, where
$c_\Lambda=|\Lambda|/n$. We take the full interval unless otherwise
indicated. For a smooth vector field $F:\R^m\to\R^m$ for which the
displayed products are integrable, define
\[
 \mathcal S(F)=\E[W^\top F(x)]-r c_\Lambda\E[\Gamma:DF(x)] .
\]
Here $DF(x)v$ is the derivative in the direction $v$. By Gaussian
integration by parts \cite{Stein}, this expression vanishes for a
Gaussian $W$ with the same covariance. For the data we shall express
the discrepancy through one additional derivative and then repeat the
operation selectively.

\paragraph{Copies and displacements.}
Recall from Section~\ref{sec:smooth} that a product (or hybrid) input
uses at each site either the original innovation or one of its
independent copies, the choice being fixed in advance. Write $x^{(q)}$
for the result of replacing the original innovation at $q$ by a fresh
copy. Within one identity, the same replacement is used in all
variables marked by $(q)$. Put $\Delta_q D_j=D_j-D_j^{(q)}$.
By causality,
\begin{equation}\label{eq:pshift}
 \Delta_q x=x-x^{(q)}
   =\frac r{\sqrt n}\sum_{\substack{j\in\Lambda\\j\ge q}}\Delta_q D_j .
\end{equation}
The \emph{lag} of the row difference $\Delta_qD_j$ is $j-q$. The same
identity holds on a hybrid input, when its innovation at $q$ is
replaced by a fresh one. When only the original innovation is
replaced, a version that already uses another copy at that site has
zero displacement.

\begin{lemma}[A covariance identity]\label{lem:pswap}
Let $A$ be a scalar or matrix function of finitely many original
innovations and of independent auxiliary randomness. Let $A_{\le q}$
be obtained from $A$ by keeping the original innovations through $q$
and replacing all later ones by a common independent stream, with any
auxiliary randomness kept fixed. For a test function $G_1(x)$ of
matching shape, and assuming that the displayed products are
integrable,
\begin{equation}\label{eq:pswap}
 \E[(A-\E A):G_1(x)]
 =\frac12\sum_q\E\big[(A_{\le q}-A_{\le q-1}):
                         (G_1(x)-G_1(x^{(q)}))\big].
\end{equation}
Here the copy in $x^{(q)}$ is taken from that stream, which is
independent also of the auxiliary randomness.
\end{lemma}
\begin{proof}
Telescope from the fully independent version of $A$ to $A$ itself.
Exchanging the two innovations at $q$ negates the increment
$A_{\le q}-A_{\le q-1}$ and changes $x$ to $x^{(q)}$. Averaging the
two resulting expressions gives the identity.
\end{proof}

\begin{lemma}[Three initial terms]\label{lem:initial}
Write $x_{q,\theta}=x-\theta\Delta_q x$, and let $i,j,k$ range over
$\Lambda$. For $F$ with bounded first and second derivatives,
\begin{equation}\label{eq:initial}
\begin{aligned}
 \mathcal S(F)
 &=-\frac{r^2}{n^{3/2}}\sum_i\sum_{j,k\ge i}\int_0^1(1-\theta)
     \E\big\{D_i^\top D^2F(x_{i,\theta})
              [\Delta_iD_j,\Delta_iD_k]\big\}\,d\theta\\
 &\quad+\frac{r^2}{n^{3/2}}\sum_{i<j\le k}\int_0^1
     \E\big\{D_i^\top D^2F(x_{j,\theta})
              [\Delta_iD_j,\Delta_jD_k]\big\}\,d\theta\\
 &\quad+\frac r n\sum_i\E\big[(D_iD_i^\top-\Gamma):DF(x)\big].
\end{aligned}
\end{equation}
\end{lemma}
\begin{proof}
Integrating out the innovation at $i$ gives
$\E D_i^\top F(x^{(i)})=0$, because $D_i$ is a martingale difference
and $x^{(i)}$ does not depend on the original innovation at $i$.
A Taylor expansion of $F(x)-F(x^{(i)})$ about $x$ gives the first term
of \eqref{eq:initial} and the linear part $DF(x)\Delta_i x$. In the
linear part use \eqref{eq:pshift}. For $j=i$, the contribution of
$D_i^{(i)}$ is zero by centering in the fresh innovation at $i$, and
what remains is the diagonal term, after subtraction of the Gaussian
comparison term. For $j>i$, each of $D_j$ and $D_j^{(i)}$ is centered
in the original innovation at $j$ when the entire remaining input is
held fixed. We can therefore subtract $DF(x^{(j)})$ from $DF(x)$, and
integration along the segment from $x^{(j)}$ to $x$ gives the second
term.
\end{proof}

The third, diagonal, term of \eqref{eq:initial} is treated with
\eqref{eq:pswap} for $A=D_iD_i^\top$. At a site $q\le i$ let $u,u'$ be
the two versions of $D_i$ in that identity, and write
\[
 uu^\top-u'(u')^\top=u(u-u')^\top+(u-u')(u')^\top .
\]
Expanding $DF(x)-DF(x^{(q)})$ along $x_{q,\theta}$ gives a second
difference $\Delta_qD_j$ with $j\ge q$ and coefficient $r/\sqrt n$.
The two lags are $i-q$ and $j-q$. For a hybrid row $D_i$ we proceed
in exactly the same way, treating any independent copies that are
already present as auxiliary randomness.

\section{Weighted strip probabilities and radial derivatives}
\label{sec:radial}

A radial derivative of the test function, that is, a derivative in
the direction of the sum itself, can be large where two nearly
opposite faces meet. The small variance of $D_{ij}+D_{ik}$ compensates
for that angle. In this section we retain this variance in a scalar
martingale bound, and we separate the resulting random weight from a
strip event by cutting the sum at a fixed number of times. The outcome
is Lemma~\ref{lem:rad}, which contains all the bounds on first and
radial derivatives needed later. The unshifted trace estimate in that
lemma also applies under weaker hypotheses: it uses only the strip
estimate for the full sum and the Gaussian part of the argument.

\subsection{Conditional energies and a scalar deviation bound}

Let $\xi_i$ be a coordinate of $D_i$, or the sum of two coordinates,
computed on a common product stream. For an interval $\Lambda$ of at
most $n$ observations write
\[
 v=\sum_{i\in\Lambda}\E\xi_i^2,\qquad
 Q^a=\sum_{i\in\Lambda}E_{i-a}\xi_i^2\qquad(a=0,1,\ldots).
\]
We call $a$ the \emph{age} of the conditioning. In both expansions we
use \eqref{eq:work}, \eqref{eq:block} and
$\sum_{R\in\mathcal D_n}\sqrt R\,b_R\le C$. The constants in this
subsection depend only on the constants in these bounds and in
\eqref{eq:cut}. In particular they are uniform in $H_0\ge1$.

\begin{lemma}[Conditional energies]\label{lem:delay}
There is an event $\mathcal E$ of probability at least $1-e^{-p}$
such that, for $2\le u\le p/4$,
\begin{align}
 \sup_{a\ge0}\|\mathbf1_{\mathcal E}Q^a\|_u
     &\le C(v+uB^2),\label{eq:rad-delay}\\
 \Pr\left\{\left|\sum_{i\in\Lambda}\xi_i\right|>
 C\left(\sqrt{uv}+uB\right)\right\}&\le C e^{-u}.
 \label{eq:rad-bern}
\end{align}
\end{lemma}

The second bound is a Bernstein-type inequality in which the variance
proxy is the true variance $v$. The idea of the proof is to condition
on the past before estimating a sum of squared changes; orthogonality
then produces the square of a block sum inside the conditional
expectation. We begin with a martingale inequality of Freedman type
\cite{Freedman}.

\begin{lemma}[A martingale inequality]\label{lem:freed}
Let $M$ be a sum of martingale differences bounded in absolute value
by $\varsigma$, and let $V$ be the sum of their conditional second
moments given their respective pasts. For $z,l>0$,
\begin{equation}\label{eq:rad-freed}
 \Pr\{|M|>C(\sqrt{zl}+\varsigma l),\ V\le z\}\le 2e^{-l}.
\end{equation}
Moreover, for any event $\mathcal E$, which may depend on all the
innovations, and any $u\ge2$,
\begin{equation}\label{eq:rad-local}
 \|\mathbf1_{\mathcal E}M\|_u
 \le C\big(\sqrt{u\|\mathbf1_{\mathcal E}V\|_u}+\varsigma u\big).
\end{equation}
\end{lemma}
\begin{proof}
For $0\le\lambda\le1/\varsigma$, the inequality $e^x\le1+x+x^2$ on
$[-1,1]$ gives $\E e^{\pm\lambda M-\lambda^2 V}\le1$ by successive
conditioning. Choosing $\lambda=\min\{1/\varsigma,\sqrt{l/z}\}$ proves
\eqref{eq:rad-freed}. For \eqref{eq:rad-local}, set
$z_0=\|\mathbf1_{\mathcal E}V\|_u$. For $t\ge1$ use $z=t^2z_0$ and
$l=tu$ in \eqref{eq:rad-freed}, allowing an additional probability
$t^{-2u}$ by Markov's inequality on $\mathcal E$. The threshold is at
most $Ct^{3/2}(\sqrt{uz_0}+\varsigma u)$, and integrating this tail
gives \eqref{eq:rad-local}. For the integration note that
$e^{-tu}\le t^{-2u}$ for $t\ge1$. After division by the bound at
$t=1$, the part of the $u$th moment above one is bounded by
$(9u/2)\int_1^\infty t^{-u/2-1}\,dt=9$.
Thus the constant in \eqref{eq:rad-local} is uniform in $u$.
Zero bounds follow by limits.
\end{proof}

\begin{proof}[Proof of Lemma~\ref{lem:delay}]
\textit{Step 1: a change at one site.}
Fix the age $a$. At a site $s$ the martingale difference of $Q^a$ is
$\sum_{i\in\Lambda,\,i\ge s+a}\mathcal P_s\xi_i^2$.
Terms with $i-s>m_0$ vanish. Use the lag groups
$\mathcal H_R=[R,2R)\cap\mathbb Z$ for $R\in\mathcal D_n$ and
$\mathcal H_0=\{0\}$, and let $n_R=R$ for $R>0$ and $n_0=1$.
For each group take
\[
 \begin{gathered}
 I=\{i\in\Lambda:i-s\in\mathcal H_R,\quad a\le i-s\le m_0\},
 \qquad U=\sum_{i\in I}\xi_i,\\
 A_{s,R}=(E_s U^2)^{1/2},\qquad B_{s,R}=(E_{s-1} U^2)^{1/2}.
 \end{gathered}
\]
The cross terms in $U^2$ vanish conditionally on $\mathcal F_s$,
because the later row in each pair has a time strictly after $s$.
Thus the contribution of the group is
$X_{s,R}=A_{s,R}^2-B_{s,R}^2$. Both conditional norms have
$L^p$ norm at most $CB\sqrt{n_R}$, by summing the individual
conditional squares. More importantly,
\[
 \|A_{s,R}-B_{s,R}\|_p
 \le \|U-U^{(s)}\|_p\le C B b_R .
\]
Indeed, $E_s (U^{(s)})^2=E_{s-1}U^2$ when the fresh copy is
integrated out, so the first inequality is the conditional reverse
triangle inequality, and the second is \eqref{eq:block} on $I$.

\medskip\noindent
\textit{Step 2: the predictable variance.}
Keep $X_{s,R}$ on the event
\[
 |A_{s,R}-B_{s,R}|\le C_0 B b_R,\qquad
 B_{s,R}\le C_0B\sqrt{n_R},
\]
set it to zero elsewhere and subtract the conditional mean given
$\mathcal F_{s-1}$. Denote the result by $d_{s,R}$.
The two bounds on the retained event, together with
$E_{s-1}A_{s,R}^2=B_{s,R}^2$, give
\[
 |d_{s,R}|\le C B^2\sqrt{n_R}\, b_R,\qquad
 E_{s-1}d_{s,R}^2\le C B^2 b_R^2 B_{s,R}^2 .
\]
For the second inequality bound the retained square by
$C B^2 b_R^2(A_{s,R}+B_{s,R})^2$ before conditioning.
Let $M^a=\sum_s\sum_R d_{s,R}$, where the groups at each $s$ are
summed first, and let $V^a$ denote its predictable variance.
The increments are bounded by $C B^2$. The triangle
inequality, first in conditional $L^2$ and then over the sites, gives
\[
 \sqrt{V^a}\le CB\sum_R b_R
       \left(\sum_s B_{s,R}^2\right)^{1/2},
 \qquad
 \sum_s B_{s,R}^2\le\sum_{\ell\in\mathcal H_R}Q^{\ell+1}.
\]
For the last inequality, fix $i-s=\ell$ and sum the conditional
second moments given $\mathcal F_{i-\ell-1}$.

\medskip\noindent
\textit{Step 3: closing the bound over the ages.}
Choose $C_0$ so that the probability of discarding a given
$X_{s,R}$ is at most $e^{-8p}$. Since
$\|X_{s,R}\|_2\le C B^2 n_R$, the expected absolute difference
between $X_{s,R}$ and $d_{s,R}$ is at most $CB^2 n_R e^{-4p}$,
including the recentering. Only the ages $0\le a\le m_0$ matter, as
$Q^a=v$ thereafter. There are at most $2n$ sites and $n+1$ scales for
each such age. By Markov's inequality, outside an event of probability
at most $e^{-p}$, simultaneously for these ages,
\[
 |Q^a-v-M^a|\le B^2.
\]
Use this common good event as $\mathcal E$ in \eqref{eq:rad-local}.
Put $D=\sup_a\|\mathbf1_{\mathcal E}Q^a\|_u$, which is finite by the
moment assumption. The bound on $V^a$ gives
\[
 \|\mathbf1_{\mathcal E}V^a\|_u^{1/2}
 \le CB\sum_R b_R\sqrt{n_R D}\le C B\sqrt D .
\]
It follows from \eqref{eq:rad-local} that
$D\le v+B^2+C(B\sqrt{uD}+uB^2)$. Solving this quadratic inequality
proves \eqref{eq:rad-delay}.

\medskip\noindent
\textit{Step 4: the scalar sum.}
Truncate $\xi_i$ to $[-2e^4B,2e^4B]$ and subtract the conditional
mean given its past. The increments are bounded by $4e^4B$, and their
predictable variance is at most $Q^1$. The expected absolute change
in the sum is at most $4nB e^{-4(p-1)}$ by \eqref{eq:work}.
By \eqref{eq:rad-delay} and Markov's inequality, $Q^1\le
C(v+uB^2)$ outside a set of probability at most
$e^{-p}+e^{-u}$. Applying \eqref{eq:rad-freed}, and Markov's
inequality to the truncation error, gives \eqref{eq:rad-bern}.
\end{proof}

\subsection{The weighted strip}

We first record the anti-concentration bound for Gaussian maxima that
was already used in Section~\ref{sec:reduce}. It is a version of the
bounds in \cite{CCK15,Nazarov} without an additive constant.

\begin{lemma}[Gaussian strip bound]\label{lem:gstrip}
For a centered Gaussian vector $Z^\flat$ with unit marginal variances,
every interval $I$ and all offsets $c_j$,
\begin{equation}\label{eq:rad-gstrip}
 \Pr\{\max_j((Z^\flat)_j-c_j)\in I\}
 \le |I|\E\|Z^\flat\|_\infty.
\end{equation}
The covariance may be singular.
\end{lemma}
\begin{proof}
Integrate the distribution function of the uniform law
on $I$ from zero to $\max_j(z_j-c_j)$ to obtain a convex function
$F(z)$. Off ties and endpoints its Hessian is $e_je_j^\top/|I|$ in the
strip, where $j$ is the coordinate attaining the maximum, and zero
outside. Convolve $F$ with a smooth probability density supported in a
ball of radius $\varepsilon$. The Hessian of the convolution dominates
the convolution of this almost-everywhere Hessian, because the
gradient jumps across the interfaces of the convex pieces contribute
positive semidefinite measures. Gaussian integration by parts bounds
the expected covariance trace of the smoothed Hessian by
$\E\|Z^\flat\|_\infty$, since the gradient has $\ell_1$ norm at most
one. Now let $\varepsilon$ decrease to zero. The lower bound on the
covariance trace holds after convolution even on a tie, since every
active coordinate has variance one. The two endpoint events have
probability zero, which also handles intervals of length zero.
\end{proof}

Let $Z'$ be an independent copy of $Z$ and put $\rho_{jk}=\Gamma_{jk}$.
We consider either of the two choices
\[
 (S,V,\epsilon)=
 \begin{cases}
 (Y,Y,\delta), &0\le t\le1/2,\\
 (Y+\sqrt{t/2}\,Z',Z',0), &0\le t\le1 .
 \end{cases}
\]
In the first case $V$ is the sum itself, and in the second it is a
Gaussian vector. For the first choice we use the hypotheses of
Lemma~\ref{lem:delay}, the cut estimate \eqref{eq:cut} in $L^4$ and
the strip estimate \eqref{eq:strip} on intervals of length at least
$n/20$. For the second choice only \eqref{eq:strip} on the full sum
is needed.

\begin{lemma}[Weighted strip]\label{lem:weight}
In each of the two cases there is a weight $\mathcal W\ge1$,
independent of the auxiliary Gaussian vector and of the logistic
thresholds used in the test function, such that
\begin{align}
 |V_j|&\le C(\mathcal W+\epsilon\mathcal W^2),\notag\\
 |V_j+V_k|&\le C\big(\sqrt{1+\rho_{jk}}\,\mathcal W+
                          \epsilon\mathcal W^2\big),\label{eq:rad-pairs}\\
 \E\big[\mathcal W^l\mathbf1_{\{\max_j(S_j-c_j)\in I\}}\big]
 &\le C G_* L^{l/2}(|I|+w),\qquad l=0,1,2,
 \label{eq:rad-weight}
\end{align}
for all coordinates $j,k$, all intervals $I$ and arbitrary thresholds
$c$.
\end{lemma}

\begin{proof}
\textit{The first case: a cut with a random error.}
Divide the observations into six consecutive pieces
of nearly equal lengths. Each length is at least $n/20$ in the
nontrivial range. Give each piece its own independent past, keeping
the original innovations within that piece. Write
\[
 Y=\sum_{a=1}^6(S_a+R_a),\qquad
 \rho_a=\|R_a\|_\infty,\qquad
 \|\rho_a\|_4\le C\delta\sqrt L
\]
by \eqref{eq:cut}, where the $S_a$ are the recoupled sums on the
scale $r/\sqrt n$. The six inputs, each consisting of the original
innovations in a piece and its independent past, are independent.
We may include all the original innovations preceding the sample in
the first input. Each $S_a$ uses only the input $a$, and each $R_a$
uses at most two neighboring inputs since $m_0<n/20$.

Let $\mathcal W_a$ be the least value at least one for which
both inequalities in \eqref{eq:rad-pairs} hold for $V=S_a$ with a
fixed sufficiently large constant. Martingale orthogonality bounds the
variance of $(S_a)_j+(S_a)_k$ by $2(1+\rho_{jk})$. Applying
\eqref{eq:rad-bern} to the unnormalized sums of coordinates and of
pairs gives
$\Pr\{\mathcal W_a>C\sqrt u\}\le Cm^2e^{-u}$
for $3L\le u\le p/4$. This interval is nonempty since
$p\ge16\max\{4,\lceil\log(e\,n d)\rceil\}$. Consequently
$\E\mathcal W_a^4\le C L^2$. Indeed, integrate this estimate
up to $p/4$. On the remaining tail use the Cauchy--Schwarz inequality
and $\mathcal W_a^2\le C(1+\|S_a\|_\infty/\delta)$, whose $L^4$ norm
is at most $C n$ by \eqref{eq:work}. Thus the contribution
of this tail is at most $C n^2m e^{-p/8}\le C$, since
$e^{-p/8}\le(e\,nd)^{-2}$ and $m=2d$.

Take $\mathcal W=\sum_{a=1}^6(\mathcal W_a+\sqrt{\rho_a/\delta})$.
Then \eqref{eq:rad-pairs} follows by addition.
The strip event for $Y$ is contained in the union, over
$v=1,\ldots,6$, of the strip events for $\sum_a S_a$ with $I$ enlarged
by $6\rho_v$ at both ends. Bound $\mathcal W^l$ by a constant times
the sum of $U^l$ over its twelve summands $U$. For each pair $U,v$ at
least one input is used neither by $U$ nor by $\rho_v$. Condition on
all the other inputs. The sum on the unused piece supplies
\eqref{eq:strip} with translated thresholds and scale
$r\ge1/\sqrt2$. The contribution is at most
\[
 C G_* \E[U^l(|I|+12\rho_v+w)]
 \le C G_* L^{l/2}(|I|+w)
\]
by the Cauchy--Schwarz inequality, the fourth moments and
$\delta\sqrt L\le w$. This proves \eqref{eq:rad-weight}.

\medskip\noindent
\textit{The second case: the Gaussian weight.}
For $V=Z'$ write $Z'=(Z^{(1)}+Z^{(2)})/\sqrt2$ with two
independent copies of $Z$, independent also of the data. For each
half take the least weight at least one that satisfies the first two
inequalities of \eqref{eq:rad-pairs} for that half with $\epsilon=0$.
A contrast of zero variance vanishes almost surely. For the other
contrasts, Gaussian tails and a union bound give fourth moments
at most $CL^2$ for the two weights. Take $\mathcal W$ to be their
sum. For $l=1,2$ bound its $l$th power by the sum of their $l$th
powers times $2^{l-1}$.

For $t\ge1/2$ treat these two terms separately. Condition on $Y$
and on the half that supplies the weight in the term at hand. The
other half enters $S$ with the scale $\sqrt t/2$, so
\eqref{eq:rad-gstrip} and $g\le G_*$ give \eqref{eq:rad-weight}. For
$t\le1/2$ condition on both halves. This fixes both the weights and
the translation, and \eqref{eq:strip} applies to $Y$ since
$r\ge1/\sqrt2$. For $l=0$ the same argument applies with the constant
weight one.
\end{proof}

\subsection{Radial derivatives}

The following lemma collects the bounds on the total face weight $P$,
on the trace $\mathcal J$ and on the radial derivative of $P$, and it
controls the error made by regularizing the information $\mathcal I$.
The paths $y(s)$ in its statement will be the implicit changes of
variables of Section~\ref{sec:entropy}.

\begin{lemma}[Radial bounds and regularization]\label{lem:rad}
Assume the full-sum version of \eqref{eq:strip} with $G_*\ge g$,
and $\delta\le h$ with $hL\le w\le1/2$.
For $x=Y-b+s\mathbf1$, we have
\begin{equation}\label{eq:rad-endpoint}
 \langle\E P(t,x)\rangle\le C G_* \quad (0\le t\le1),\qquad
 \langle\E\mathcal J(t,x)\rangle\le C G_* L/t
       \quad(h\le\sqrt t\le1).
\end{equation}
For $0<t\le1/2$ let $y=y(s)$ be an absolutely continuous random path
satisfying $\|y-x\|_\infty\le w$ and $\partial_s y_j\ge1/2$ almost
everywhere, independent of the Gaussian vector used for convolution.
Then
\begin{align}
 \langle\E P(t,y)\rangle&\le C G_*,
 &\langle\E|Y^\top\nabla P(t,y)|\rangle
 &\le C G_* L/\sqrt t .\label{eq:rad-path}
\end{align}
The first estimate holds also at $t=0$. Only the second estimate of
\eqref{eq:rad-path} requires the additional hypotheses for the
first choice $(S,V)=(Y,Y)$ in Lemma~\ref{lem:weight}.

Take any $N\ge m$ and set
$\mathcal I_\gamma=\sum_j |U^\top\nabla p_j|^2/(p_j+\gamma)$
with $UU^\top=\Gamma$. For $y$ as above, $\gamma=MN^{-8}$ and
\[
 (\mathcal T,M)=
 \big([0,\min\{h^2N^2,N^{-2}\}],h^{-1}\big)
 \quad\text{or}\quad
 \big([N^{-2},1/2],N\big),
\]
one has
\begin{equation}\label{eq:rad-reg}
 \int_{\mathcal T}
 \langle\E(\mathcal I-\mathcal I_\gamma)(t,y)\rangle\,dt
 \le C G_* .
\end{equation}
\end{lemma}

\begin{proof}
\textit{Step 1: the geometric estimate.}
For either pair $(S,V)$ of Lemma~\ref{lem:weight}, take an
absolutely continuous path $z(s)$ with
$\|z-(S-b+s\mathbf1)\|_\infty\le w$ and $\partial_s z_j\ge1/2$
almost everywhere. Use a fresh Gaussian vector for convolution,
independent of the joint collection $(S,V,\mathcal W,z(\cdot))$.
For $0<\sigma\le1$ we claim that
\begin{equation}\label{eq:rad-aux}
 \langle\E P(\sigma^2,z)\rangle\le CG_*,
 \qquad
 \langle\E |V^\top\nabla P(\sigma^2,z)|\rangle
       \le CG_*L/\sigma .
\end{equation}
This is the deterministic argument of \cite[Section~7.4]{HC}.
We give the reduction to its geometric inequality, in order to
specify exactly where \eqref{eq:rad-weight} enters.

Let $G$ be a standard Gaussian vector, write $\zeta_j^\top$ for the
$j$th row of $U$, and put $w_j=\partial_j f_0$. With independent
standard exponential variables $E_0,\ldots,E_m$, independent of
everything else, put $\tau_j=h\log(E_j/E_0)$, so that
$f_0(v)=\Pr_\tau\{\max_j(v_j-\tau_j)>0\}$ as in
Section~\ref{sec:smooth}. For fixed $a\in\R^m$, the chain rule,
monotonicity and the displacements at the endpoints give
\[
 \left\langle\sum_j w_j(z+a)\right\rangle
 \le \frac{f_0(S-b+a+2w\mathbf1)-f_0(S-b+a-2w\mathbf1)}{w}.
\]
Conditioning on $\tau$ and using \eqref{eq:rad-weight} yields
\begin{equation}\label{eq:rad-face}
 \left\langle\E\mathcal W^l\sum_j w_j(z+a)\right\rangle
 \le CG_*L^{l/2},\qquad 0\le l\le2,\quad l\ \text{integer}.
\end{equation}
Taking $a=\sigma UG$ and integrating proves the first assertion of
\eqref{eq:rad-aux}, also for $\sigma=0$. When $l=0$ and $S=Y$ this
uses the full-sum strip bound alone.

For $j\ne k$ put $\omega_{jk}=-\partial_{jk} f_{\sigma^2}(z)\ge0$.
Gaussian integration by parts along $\zeta_j$ gives
\[
 V^\top\nabla P(\sigma^2,z)=
 \frac1\sigma\E_G\sum_j V_j(\zeta_j^\top G)\,w_j(z+\sigma UG)
 -\sum_{j<k}(V_j+V_k)(1-\rho_{jk})\omega_{jk}.
\]
Indeed $D_{\mathbf1}p_j=D_{\Gamma e_j}p_j-
\sum_{k\ne j}(1-\rho_{jk})\omega_{jk}$.
By \eqref{eq:rad-pairs} and \eqref{eq:rad-face}, the first term
costs at most $CG_*g(\sqrt L+\epsilon L)/\sigma\le CG_*L/\sigma$,
since $\epsilon\le h$ and $g\le C\sqrt L$.
Differentiating $f_0$ shows that $\sum_{j<k}\omega_{jk}\le P/h$.
Thus the part of the second term proportional to
$\epsilon\mathcal W^2$ costs at most $CG_*L\epsilon/h$. For the rest
put $\theta_{jk}=\arccos\rho_{jk}$ and use
$(1-\rho_{jk})\sqrt{1+\rho_{jk}}\le C\theta_{jk}\sin\theta_{jk}$.
The two-face formula and the disjoint normal sectors of
\cite[Section~7.4, (7.25), (7.35)]{HC} give
\[
 \sum_{j<k}\theta_{jk}\sin\theta_{jk}\,\omega_{jk}
 \le C\sigma^{-2}\E_{G,\tau}
 \left[\Lambda(G)^2\mathbf1_{\{0<Q_s\le C\sigma/\Lambda(G)\}}\right].
\]
Here $Q_s=\max_j(z_j(s)+\sigma\zeta_j^\top G-\tau_j)$, and the factor
$\Lambda(G)$ is one plus the largest norm of the projection of $G$
onto any subspace spanned by a pair of rows of $U$.
This inequality allows coincident and opposite normals, whose
coefficients are zero. The normal tail bound for projections of
dimension at most two gives $\E\Lambda(G)\le C\sqrt L$.

For the reader's convenience we recall the geometric step.
Conditionally on $z$, let $F_{jk}$ be the set of points $g$ with
$Q_s(g)=0$ at which exactly the faces $j,k$ are active. For
$0<\theta_{jk}<\pi$, the Jacobian of the two active linear functions
on the span of their normals is $\sigma^2\sin\theta_{jk}$. With
$\varphi$ the standard Gaussian density, the face formula is
\[
 \sigma^2\sin\theta_{jk}\,\omega_{jk}
   =\E_\tau\int_{F_{jk}}\varphi(g)\,dS(g).
\]
One way to verify it is to condition on $G$ in the exponential
representation of $f_0$. The negative mixed derivative at $j,k$
integrates the joint threshold density at
$\tau_j=z_j+\sigma\zeta_j^\top G$ and
$\tau_k=z_k+\sigma\zeta_k^\top G$, with the remaining thresholds
above their corresponding affine values. Indeed, given $E_0$,
the thresholds have independent smooth densities bounded by $C/h$,
so the two differentiations are justified by domination. Change
the two Gaussian coordinates in the span to these two thresholds
and apply Tonelli's theorem. The remaining Gaussian coordinates run
over $F_{jk}$, up to null sets, since the thresholds have a joint
density.

For fixed thresholds, attach to each $g\in F_{jk}$ the sector
of vectors $v$ in the positive cone of the two normals with
$0<|v|\le1/(4\Lambda(g))$. The points $g+v$ project onto $g$ in
the closed convex set $\{Q_s\le0\}$, so the sectors from distinct
base points are disjoint. The coordinates tangential and normal to
the face are orthogonal. Throughout the sector $\varphi(g+v)$ is
comparable to $\varphi(g)$, because $|g^\top v|\le1/4$. The function
$\Lambda$ is $1$-Lipschitz and at least one, so its values are
comparable as well. At least one active normal has a positive inner
product with $v$. Hence $0<Q_s(g+v)\le C\sigma/\Lambda(g+v)$.
The area of the sector is $\theta_{jk}/(32\Lambda(g)^2)$. Integrating
$\varphi\Lambda^2$ over these disjoint regions proves the geometric
inequality after averaging over the thresholds.

Now fix $G,\tau$ and put $\ell=C\sigma/\Lambda(G)$. The event in the
display can hold only for a set of $s$ of length at most $2\ell$,
since $Q_{s'}-Q_s\ge(s'-s)/2$ for $s'\ge s$. It requires
$\max_j(S_j-b_j+\sigma\zeta_j^\top G-\tau_j)\in[-2w,\ell+2w]$.
By \eqref{eq:rad-weight}, its average weighted by $\mathcal W$ is at
most
$CG_*\sqrt L\min(1,\ell/w)(\ell+5w)\le CG_*\sqrt L\,\ell$.
Integrating the geometric estimate therefore costs at most
$CG_*\sqrt L\,\E\Lambda(G)/\sigma$. This proves
\eqref{eq:rad-aux}, and the choice $S=V=Y$ gives \eqref{eq:rad-path}.

\medskip\noindent
\textit{Step 2: Gaussian scores.}
For $\sigma=\sqrt t>0$ the elementary envelope
\[
 w_j(v)\le h^{-1}\frac{e^{v_j/h}}{(1+e^{v_j/h})^2}
\]
has integral one in $v_j$. Hence $p_j(t,y)\le(\sqrt{2\pi}\sigma)^{-1}$.
Under the Gaussian measure tilted by $w_j(y+\sigma UG)/p_j$, the mean
of $G$ is $\sigma s_j$ for $s_j=U^\top\nabla\log p_j$, by integration
by parts. For any unit vector $a$, the tilted expectation of
$\exp((a^\top G)^2/4)$ is at most $C/(\sigma p_j)$, since the
exponential doubles the Gaussian variance in the direction $a$ up to
a factor $\sqrt2$, and the one-dimensional envelope still applies. By
Jensen's inequality, with $a$ along $s_j$ when $s_j$ is nonzero,
\begin{equation}\label{eq:rad-score}
 |s_j|^2\le C t^{-1}\big(1+\log(1/(\sigma p_j))\big).
\end{equation}

\medskip\noindent
\textit{Step 3: one coordinate after averaging.}
For $0\le t\le1/2$ let $y$ satisfy the path hypotheses; this includes
the choice $y=x$. For any interval $I$ of length $u>0$, the set of
$s$ with $y_j(s)\in I$ has length at most $2u$. If it is nonempty,
then $Y_j-b_j$ belongs to $I$ enlarged by $2w$ on each side.
Therefore \eqref{eq:strip} on the full sum and $r\ge1/\sqrt2$ give
\begin{equation}\label{eq:rad-one}
 \langle\Pr\{y_j(s)\in I\}\rangle
 \le C G_*\min(1,u/w)(u+w)\le C G_* u .
\end{equation}

\medskip\noindent
\textit{Step 4: the unshifted trace.}
For $t\le1/2$ and $\sigma\ge h$, the envelope split at
$|\sigma\zeta_j^\top G|=|x_j|/2$ gives
$p_j(t,x)\le C\sigma^{-1}e^{-c|x_j|/\sigma}$.
Indeed, on the Gaussian tail use the bound on its density there times
the integral of the envelope. On the complement use
$h^{-1}e^{-|x_j|/(2h)}$ for $|x_j|\ge\sigma$ and the uniform density
bound otherwise. Applying \eqref{eq:rad-one} with $y=x$ to successive
intervals of length $\sigma$ and summing a geometric series gives
$\langle\E\sqrt{p_j(t,x)}\rangle\le CG_*\sqrt\sigma$.
For $t\ge1/2$ the same conclusion follows from the uniform density
bound. Put $u=\sigma p_j$. The elementary inequality
$u\log(1/u)\le 2u\log m+C\sqrt u/m$ gives, by \eqref{eq:rad-score},
\[
 t\mathcal I(t,x)\le C L P(t,x)
 +\frac C{m\sqrt\sigma}\sum_j\sqrt{p_j(t,x)} .
\]
For $\sigma_0=\sqrt{t/2}$ and $x'=x+\sigma_0 Z'$ we have
$P(t,x)=\E_{Z'}P(t/2,x')$ and
\[
 \Gamma:D^2P(t,x)
 =\sigma_0^{-1}\E_{Z'}(Z')^\top\nabla P(t/2,x').
\]
Apply \eqref{eq:rad-aux} to $z=x'$ and $V=Z'$ at the scale
$\sigma_0$. It bounds the averaged $P(t,x)$ by $CG_*$ and the absolute
value of the averaged trace by $CG_*L/t$. Since
$\mathcal J=2\mathcal I-\Gamma:D^2P$, this proves
\eqref{eq:rad-endpoint}.

\medskip\noindent
\textit{Step 5: the regularization error.}
We have pointwise
\[
 \mathcal I-\mathcal I_\gamma
 =\sum_j\frac{\gamma p_j}{p_j+\gamma}|s_j|^2 .
\]
At early times, $|s_j|\le3/h$ follows by differentiating $w_j$
along $Ua$ for a unit vector $a$, also at $t=0$. Put
$d_j=|y_j(s)|$. The preceding envelope and the Gaussian
tail bound give
\[
 \sqrt{p_j(t,y)}\le C h^{-1/2}\exp(-c d_j/(h+\sqrt t)).
\]
Indeed, split at $|\sqrt t\,\zeta_j^\top G|=d_j/2$ and use the
bound $1/h$ on the envelope on the tail. Summing \eqref{eq:rad-one}
over successive intervals of length $h+\sqrt t$ with the exponential
weights gives
$\langle\E\sqrt{p_j(t,y)}\rangle\le C h^{-1/2}G_*(h+\sqrt t)$.
Use $\gamma p_j/(p_j+\gamma)\le\sqrt{\gamma p_j}$.
The integral over the early interval is at most
\[
 C m h^{-2}(h^{-1/2}N^{-4})(h^{1/2}G_*N)(h^2N^2)
 =CG_*\,m/N .
\]
At late times $\sigma^{-1}\le N$ and $\gamma=N^{-7}$.
Now \eqref{eq:rad-score} and the monotonicity of
$u(1+\log(N/u))$ on $(0,N]$ bound the integrand by
$Cm\gamma(1+\log(N/\gamma))/t$.
Its integral is at most $CmN^{-7}\log^2(eN)\le C G_*$.
\end{proof}

\section{The entropy correction}\label{sec:entropy}

The estimate of $\mathcal J$ at positive times contains the term
$2\mathcal I$, which is too large to be integrated near $t=0$. We use
the implicit test function of He and Cheng \cite[Section~4.2]{HC} to
give this term a favorable sign in the comparison. The price to pay
at the endpoints of a time interval is a shift of the thresholds by
at most $w$.

\subsection{The test and its sign}

Take $N=m^q$ with $q=12$; this choice is dictated by
Lemma~\ref{lem:gap}. Fix either pair
$(\mathcal T,M)$ of Lemma~\ref{lem:rad} and set $\gamma=MN^{-8}$.
On $\mathcal T$ we have $0<p_j(t,x)\le M$ for every $x$:
indeed $p_j\le h^{-1}$, and for $t>0$ the one-dimensional density
envelope in the proof of Lemma~\ref{lem:rad} gives
$p_j\le(2\pi t)^{-1/2}$. The numbers $M$ and $\gamma$ are kept
constant on the interval $\mathcal T$. Put
\[
 \ell(u)=\log\frac{M+\gamma}{u+\gamma},\qquad
 c_\gamma(u)=u-\gamma\log(1+u/\gamma),\qquad
 \mathbf p(t,y)=\nabla f_t(y).
\]
For $|a|\le c_qh$ define $y$ implicitly, and the corrected test
function $V_a$, by
\begin{equation}\label{eq:test}
 y=y_a(t,x)=x+a\ell(\mathbf p(t,y)),\qquad
 V_a(t,x)=f_t(y)+a\sum_j c_\gamma(p_j(t,y)),
\end{equation}
where $\ell$ acts coordinatewise. We use $y_0=x$ and $V_0=f_t$
at all times, including those outside the two intervals. This is the
construction of \cite{HC} associated with the regularized entropy
$u\mapsto u\ell(u)+c_\gamma(u)$ of the face weights, and the sign of
$a$ decides the direction of the correction.

\begin{lemma}[The corrected test function]\label{lem:corr}
Let $H=D^2 f_t$, $D=\operatorname{diag}(p_j)$ and
$R=\operatorname{diag}((p_j+\gamma)^{-1})$ be evaluated at $y$. If
$c_q$ is sufficiently small, then for $|a|\le c_qh$ the equation
\eqref{eq:test} has a unique solution, and the following holds.
\begin{enumerate}
\item The matrix $T=D_xy$ satisfies
\[
 T=D_x y=(\mathrm{Id}+aRH)^{-1},\qquad
 \|T-\mathrm{Id}\|_{\infty\to\infty}\le 1/2 .
\]
Moreover $\|y-x\|_\infty\le w=hL$, and along $x=Y-b+s\mathbf1$ we have
$\partial_s y=T\mathbf1\ge\mathbf1/2$ coordinatewise. Hence this path
satisfies the hypotheses of \eqref{eq:rad-path} and \eqref{eq:rad-reg}.
\item The derivatives of $V_a$ are
\[
 \nabla_x V_a=\mathbf p(t,y),\qquad D_x^2V_a=HT,\qquad
 \partial_t V_a=\tfrac12\Gamma:H,\qquad
 \partial_a V_a=\sum_j\{p_j\ell(p_j)+c_\gamma(p_j)\}.
\]
\item The corrected test is ordered with respect to shifted versions
of $f_t$:
\begin{equation}\label{eq:order}
 \begin{aligned}
 f_t(x)&\le V_a(t,x)\le f_t(x+w\mathbf1)&& (a\ge0),\\
 f_t(x-w\mathbf1)&\le V_a(t,x)\le f_t(x)&& (a\le0).
 \end{aligned}
\end{equation}
\item With $\mathcal I_\gamma=\Gamma:(HRH)$,
\begin{equation}\label{eq:sign}
 \tfrac12\operatorname{sgn}(a)\,\Gamma:(H-HT)
 \ge \tfrac14|a|\mathcal I_\gamma .
\end{equation}
\end{enumerate}
\end{lemma}

\begin{proof}
\textit{The path.}
We have
\[
 -D/h\preceq H\preceq D/h,\qquad
 \sum_k|H_{jk}|\le 3p_j/h .
\]
At $t=0$ these bounds follow from
$hH=D^{1/2}(\mathrm{Id}-2\lambda\lambda^\top)D^{1/2}$
with $\lambda_j=\sqrt{\pi_j}$ and $\|\lambda\|_2\le1$, and
Gaussian averaging preserves both inequalities.
Thus $\|RH\|_{\infty\to\infty}\le3/h$, and the fixed point map is
a contraction for $c_q\le 1/100$. Implicit differentiation gives
$T=(\mathrm{Id}+aRH)^{-1}$, and the Neumann series gives the bound on
$T-\mathrm{Id}$. As $0\le\ell(p_j)\le\log(1+N^8)\le C_qL$, decreasing
$c_q$ ensures $\|y-x\|_\infty\le w=hL$.

\medskip\noindent
\textit{The derivatives and the endpoint shift.}
The identity $c_\gamma'(u)=-u\ell'(u)$ cancels all the terms in
$d\mathbf p$ when \eqref{eq:test} is differentiated. Together with the
heat equation for $f_t$ this gives the formulas in (ii).
Since $0\le c_\gamma(u)\le u$ for $u\ge0$, there is a constant
$K_q$ such that $0\le \partial_a V_a\le K_q L D_{\mathbf1}V_a$.
Thus $u\mapsto V_u(t,x)$ is increasing and
$u\mapsto V_u(t,x+K_qL(a-u)\mathbf1)$ is decreasing.
Choose $c_q$ so that $K_qL|a|\le w$. Comparing $u=0$ and $u=a$,
and using the coordinatewise monotonicity of $f_t$, gives
\eqref{eq:order}.

\medskip\noindent
\textit{The signed term.}
The identity
\[
 H-HT=aHR^{1/2}
 (\mathrm{Id}+aR^{1/2}HR^{1/2})^{-1}R^{1/2}H
\]
and $\|R^{1/2}HR^{1/2}\|_{2\to2}\le1/h$ show that
$\operatorname{sgn}(a)(H-HT)\succeq |a|HRH/2$.
Contracting with $\Gamma\succeq0$ yields \eqref{eq:sign}.
\end{proof}

\subsection{Coordinatewise estimates for the corrected tests}

We now extend Lemma~\ref{lem:word} to the corrected test functions.
Write $y=y_a(t,x)$ and $T=D_xy$. At fixed $t$ let
\[
 j(v)=\sqrt{J_y[v]},\qquad
 F_1(x)=\nabla_x V_a(t,x)=\nabla f_t(y),\qquad
 F_2(x)=(\nabla P)(y).
\]
In $F_2$ the gradient is taken before the composition with $y$.
The difficulty is that the change of variables must preserve the
order of summation in Lemma~\ref{lem:word}. In particular, the
majorants for the different coordinate tuples must all refer to the
same unperturbed point.

\begin{lemma}[Two directions after the implicit change]\label{lem:mixed}
Suppose $|a|\le c h$ with $c$ a sufficiently small absolute constant.
Then
\begin{equation}\label{eq:ybound}
 j((T-\mathrm{Id})v)\le C|a|h^{-1}j(v),\qquad j(Tv)\le Cj(v).
\end{equation}
For $k\ge2$ let $\mathcal T$ be any of the $(k+1)$-linear forms
\[
 D^kF_1,\qquad hD^kF_2,\qquad hD^{k-1}_x(J_{y_a(t,x)}).
\]
A vector output is paired with an extra direction, and a matrix
output is evaluated on two directions. Select any two slots for $u,v$.
In the notation of \eqref{eq:wordbound}, there are positive
semidefinite forms $Q_{\mathbf a}$, chosen measurably from the
base point and independent of $z,u,v$, such that
\begin{equation}\label{eq:liftword}
 \begin{aligned}
 |\mathcal T_{x+z}[u,v\,;\mathbf a]|
 &\le h^{2-k}\sqrt{Q_{\mathbf a}[u]Q_{\mathbf a}[v]}
       &&(\|z\|_\infty\le h/2),\\
 \sum_{\mathbf a}Q_{\mathbf a}&\preceq C^k k!J_y .
 \end{aligned}
\end{equation}
In addition
\begin{equation}\label{eq:liftraw}
 \sup_x\sum_{a_0,\ldots,a_k}
 |\mathcal T_x[e_{a_0},\ldots,e_{a_k}]|
 \le C^k k! h^{-k-1}.
\end{equation}
In particular, for arbitrary other directions $v_i$, summing
\eqref{eq:liftword} gives
\begin{equation}\label{eq:pmixed}
 |\mathcal T_x[u,v\,;v_1,\ldots,v_{k-1}]|
 \le C^k k!h^{2-k}j(u)j(v)\prod_i\|v_i\|_\infty .
\end{equation}
\end{lemma}

The proof is a bookkeeping argument. Every tensor that occurs is
bounded by nonnegative numbers and positive semidefinite forms, and we
track three summability properties of these bounds, which together
are called a cost. Costs behave well under sums, products and
substitutions, and this allows us to differentiate the implicit map
to any order.

\begin{proof}
\textit{Step 1: scale and base point.}
The change
$(x,y,t,a,M,\gamma)\mapsto(x/h,y/h,t/h^2,a/h,hM,h\gamma)$
takes the implicit equation to unit scale. Each original tensor
equals $h^{-k-1}$ times its unit-scale version, and $J$ scales as
$h^{-3}$. Thus it suffices to take $h=1$. Fix $d_i=p_i(t,y)$ and
$E_i=E_{(i)}(y)$ as in Lemma~\ref{lem:word}. Then
$\sum_i d_i\le1$ and $\sum_i d_i E_i=J_y$.
We estimate the derivatives at $y'=y_a(t,x+z)$ using these fixed
weights. By the bound on $T$, $\|y'-y\|_\infty\le1$.
In particular $p_i(t,y')$ is comparable to $d_i$.

\medskip\noindent
\textit{Step 2: summation rules.}
Mark zero, one or two slots of a tensor for prescribed directions. The
other slots are filled with coordinate vectors indexed by a tuple
$\mathbf b$. A vector tensor that is inserted into another tensor has
an internal output index $i$ with weight $\mu_i=d_i$. At the outermost
tensor, the output indices of $F_1,F_2,J$ count as argument slots of a
scalar tensor, with a single output of weight one. We use nonnegative
numbers $B_{i,\mathbf b}$ and positive semidefinite forms
$Q_{i,\mathbf b}$, independent of the shift and of the marked
directions. Suppressing the indices, we bound the absolute values in
the three cases by
\[
 B,\qquad \sqrt{B Q[u]},\qquad \sqrt{Q[u]Q[v]},
\]
respectively. We take $Q=0$ in the unmarked case. With two marks
we retain $B$ as an auxiliary bound for use in products and
substitutions. We say that these bounds have cost $D$ if
\begin{equation}\label{eq:liftcost}
 \sup_i\sum_{\mathbf b} B_{i,\mathbf b}\le D,\qquad
 \sum_{i,\mathbf b:\,b_s=j}\mu_i B_{i,\mathbf b}\le Dd_j,\qquad
 \sum_{i,\mathbf b}\mu_i Q_{i,\mathbf b}\preceq DJ_y
\end{equation}
for every ordinary slot $s$ and every label $j$. The second condition
controls a sum with one coordinate held fixed. This is what allows
the substitution of a vector into a slot.

Costs add under sums, by the Cauchy--Schwarz inequality. For a product
of factors with disjoint slots and the same output index take
$B=\prod_r B_r$ and $Q=\sum_r Q_r\prod_{s\ne r} B_s$.
This bounds the product in each of the three cases. Its cost is at
most twice the product of the costs. Indeed, the first two bounds of
\eqref{eq:liftcost} use the row sums in all the factors except, for
the second bound, the factor that contains the fixed label. The last
bound uses a weighted sum in each marked factor in turn, and there
are at most two such factors.

The same cost rule holds for the substitution of vector tensors into
ordinary slots of an outer tensor. To see this, expand each
substituted vector in coordinates, multiply the bounds for the outer
tensor and all its children as above, and then sum over the connecting
labels. The row sums use the row bounds of the children first. For a
label fixed inside a child, sum the rows of the other children, and
then use the fixed-label bound of the outer tensor on the connecting
index $j$. This supplies $d_j$, which is the weight for the
fixed-label bound of the child. The same calculation handles a $Q$ in
the child, using its last bound in \eqref{eq:liftcost}. A $Q$ in the
outer tensor requires only the row bounds of the children. These
arguments also allow some marked directions to enter the outer tensor
directly.

\medskip\noindent
\textit{Step 3: the local tensors.}
For each $l\ge1$ the following vector tensors at $y'$ have cost
at most $C^l l!$ for every placement of marks among the $l$ inputs:
\begin{equation}\label{eq:pdet}
 d_i^{-1}D^l p_i,\qquad D^l(\ell\circ p_i).
\end{equation}
For the first tensor expand the ordinary coordinates by
\eqref{eq:wordstep}. For a branch ending at $w$ with absolute
multiplier $\lambda$, take $B=C^{|w|}\lambda p_w(y)/d_i$ and, for
a marked term, $Q=B E_w(y)$, using \eqref{eq:wordtwo}. The row and
quadratic bounds follow from \eqref{eq:wordmass}.
For the fixed-label bound observe that the positive updates
\[
 p_w\longmapsto n_j(w)p_w+(|w|+1)p_{wj}
\]
commute on words identified up to permutation. Applying two such
updates in either order gives the same coefficients, since
$n_j(wb)=n_j(w)+\mathbf1_{\{j=b\}}$. Thus we may put the fixed
coordinate $j$ first in the sum of the majorants. Its two terms start
with $\mathbf1_{\{j=i\}}p_i$ and $2p_{ij}$, and their sum over $i$ is
at most $3d_j$. The remaining steps cost at most $C^l l!$, by the
iteration in \eqref{eq:wordmass} started at a length of at most two.
This proves the three bounds. For $l=0$ the unmarked normalized
weight $p_i(y')/d_i$ has bounded cost as well.

For the logarithm expand $\log(1+\Delta p_i/(p_i+\gamma))$ to
order $l$ at $y'$. A list of positive sizes $s_1+\cdots+s_b=l$
gives $l!/\prod_r s_r!$ distributions of the labeled slots and a
coefficient of absolute value $1/b$. Each factor in the product
is the first tensor of \eqref{eq:pdet} times the uniformly bounded
ratio $d_i/(p_i(y')+\gamma)$. The product rule for costs cancels
the factorials in the denominator, and there are at most $2^l$
lists of sizes. This proves \eqref{eq:pdet} for the logarithm.

We also need scalar tensors before the change of variables.
For $l\ge1$ the tensors
\[
 D^{l+1}f_t,\qquad D^{l+1}P,\qquad D^l J
\]
have cost at most $C^l l!$ at $y'$, with the proviso that the first
tensor has at least one ordinary slot. For that tensor use one
ordinary label $i$ to obtain $d_i$ times the first tensor in
\eqref{eq:pdet}; fixing this particular label uses its row bound.
For $P$ sum the normalized derivatives of $p_i$ with the weights
$d_i$. The $D^2P$ part of $J$ is treated in the same way. For the
other part, differentiate $Dp_i\otimes Dp_i/p_i$ as in the proof of
Lemma~\ref{lem:word}. With $l$ differentiations, the two numerator
factors receive $r_1,r_2\ge0$ slots, and each factor from the
reciprocal receives $r_s\ge1$ slots for $s>2$, with
$\sum_s r_s=l$. For each of the $l!/\prod_s r_s!$ distributions, the
product of normalized derivatives has orders
$r_s+\mathbf1_{\{s\le2\}}$ and multiplier
$d_i(d_i/p_i(y'))^{b-1}$ for $b$ factors, up to sign.
Use the product rule and sum with the weights $d_i$. The two extra
factorial ratios cost at most $(l+1)^2$, which is absorbed in $C^l$
together with the number of ordered size lists. This proves the
scalar bounds.

\medskip\noindent
\textit{Step 4: the implicit map.}
Use primes for matrices evaluated at $y'$. By \eqref{eq:pdet} there
is a nonnegative matrix $B$ which dominates $|R'H'|$ entrywise, with
row sums bounded by $C$ and $\sum_i d_i B_{ij}\le C d_j$.
For small enough $|a|$ the Neumann series $\sum_{l\ge0}|a|^lB^l$
has both bounds with a numerical constant and dominates
$|T'|$ entrywise. Thus $T'$ on an ordinary slot has bounded cost.
On a marked slot split
\[
 T'u=u-aT'R'H'u .
\]
Pass the first term directly to the outer tensor. The second has
bounded cost by \eqref{eq:pdet} for one marked slot and the
substitution rule. At $z=0$, the same argument gives
\eqref{eq:ybound} directly. In fact, $T$ is bounded in the weighted
Euclidean norm $\|v\|_{2,d}^2=\sum_i d_i|v_i|^2$ by its row and
weighted column bounds and the Cauchy--Schwarz inequality. Also
$\|RHv\|_{2,d}\le j(v)$ since $I\preceq J$, and
$j(v)\le C\|v\|_{2,d}$ by \eqref{eq:wordstable}.

For $s\ge2$, implicit differentiation expresses $D^s_xy$ at $x+z$
as
\[
 aT'\sum_{\pi:\,|\pi|\ge2}
 D^{|\pi|}(\ell\circ\mathbf p)(y')
   \big[ D_x^{|A|} y(x+z):A\in\pi\big],
\]
where $\pi$ runs over the partitions of the $s$ labeled slots and
$t,a$ are held fixed. The term with a single block has been moved to
the left and inverted. A singleton marked child uses the preceding
split, so there are at most four choices per partition.
All the other children use the substitution rule.
For $s\ge2$ let $D_s$ bound the cost at order $s$. For $s=1$,
$D_1$ counts an ordinary singleton, the marked correction, and the
direct insertion of a marked direction into the outer tensor at cost
one. The marked identity acts inside the outer estimate. With this
singleton rule we may take
\begin{equation}\label{eq:sharpjets}
 \frac{D_s}{s!}=
 \sum_{l=2}^s C_0^l
 \sum_{\substack{s_1+\cdots+s_l=s\\s_i\ge1}}
       \prod_{i=1}^l\frac{D_{s_i}}{s_i!}
\end{equation}
for a sufficiently large $C_0$. Indeed, the local factor $C^l l!$
cancels the divisor $l!$ in counting partitions by ordered block
sizes. The generating function $A(z)=\sum_{s\ge1}D_s z^s/s!$
satisfies $A=D_1z+(C_0A)^2/(1-C_0A)$, and hence is analytic at zero
by the implicit function theorem. It follows that $D_s\le C^s s!$.

\medskip\noindent
\textit{Step 5: the final composition.}
Use the partition rule once more, with one of the three scalar
tensors above as the outer tensor. The original vector or matrix
output slots are kept as separate arguments. The proviso for
$D^{l+1} f_t$ is automatic if $l\ge2$. If $l=1$, the sole child has
order $k\ge2$ and is expanded in coordinates, which supplies the
required ordinary slot even when the child contains marks. The same
count as in \eqref{eq:sharpjets}, now with $l\ge1$, costs at most
$C^k k!$, by the analyticity of $\sum_{l\ge1}(C A(z))^l$ near zero.
The last bound of \eqref{eq:liftcost} with two marks gives
\eqref{eq:liftword}, and the first bound with no marks gives
\eqref{eq:liftraw}. Restoring the scale and using the Cauchy--Schwarz
inequality proves the lemma.
\end{proof}

\section{Summing the effects of a single innovation}
\label{sec:tree}

This section contains the ordered expansion, which proves the
comparison estimates needed for Theorem~\ref{th:main}. Here
$H_0=\kappa$, $\delta=B/\sqrt n$ and $h=A\bar\delta=A H_0\delta$.
We work over a contiguous interval
$\Lambda\subset\{1,\ldots,n\}$ with the normalization of
Section~\ref{sec:swap}, and we use the full sum unless otherwise
specified. Recall that $\mathcal N=e\,nd$.

The plan is as follows. Starting from the identity
\eqref{eq:initial}, we repeatedly resample single innovations. Each
resampling produces row differences $\Delta_vD_{v+\ell}$, which we
picture as edges from a site $v$ to a later site $v+\ell$, and one more
derivative of the test function. Two of the directions in each
resulting term are estimated in the quadratic form $J$ by
Lemma~\ref{lem:mixed}; the other directions are summed by a square
function estimate (Lemma~\ref{lem:square}) and a counting argument
for the admissible scales (Lemma~\ref{lem:ordered}).

\subsection{An outgoing square function}

For a site $q$ let $V_{q,\ell}=\Delta_q D_{q+\ell}$, where the
destination is restricted to $\Lambda$ by setting $V_{q,\ell}=0$ if
$q+\ell\notin\Lambda$. We use one fresh copy at each site and work
on the original stream. For $R\in\mathcal D_n$ let
$\mathcal H_R=[R,2R)\cap\mathbb Z$, and also set
$\mathcal H_0=\{0\}$. Define
\[
 n_R=R,\qquad v_R=\min(\sqrt R,\sqrt p)b_R,\qquad
 \lambda_R=\sqrt{n_R}\,v_R\quad(R>0),\qquad
 n_0=v_0=\lambda_0=1 .
\]
The sum over $R\in\{0\}\cup\mathcal D_n$ satisfies
$\sum_R\lambda_R\le2$ by \eqref{eq:budget}. The following estimate
explains the factor $c_R$ in Theorem~\ref{th:main}.
\begin{lemma}[Square function by time scale]\label{lem:square}
For each scale, with the maximum taken over the sites that can affect
the sum,
\begin{equation}\label{eq:square}
 \left\|\max_{q,j}
 \left(\sum_{\ell\in\mathcal H_R}|V_{q,\ell,j}|^2\right)^{1/2}
 \right\|_p\le C B v_R .
\end{equation}
Therefore
\begin{equation}\label{eq:outabs}
 \left\|\max_{q,j}\sum_{\ell\ge0}|V_{q,\ell,j}|\right\|_p
 \le C B .
\end{equation}
\end{lemma}
\begin{proof}
We first show that the square function of a scalar martingale is
bounded by $C\sqrt p$ times the martingale in $L^p$; compare
\cite{Burkholder}. For a scalar martingale $M_i$ starting at zero, put
$S_i^2=\sum_{a\le i}(M_a-M_{a-1})^2$ and $A_i=S_i^{p-2}$.
Convexity gives
\[
 S_l^p\le(p/2)\sum_{i\le l} A_i (M_i-M_{i-1})^2.
\]
Replace $A_i$ by $A_{i-1}+(A_i-A_{i-1})$. In expectation, the
first part of the sum is $\E\sum_i A_{i-1}(M_i^2-M_{i-1}^2)$, which is
bounded by $\E A_l M_l^2$ by summation by parts. The other part
is bounded by $4A_l\max_{i\le l}|M_i|^2$. H\"older's and Doob's
inequalities give $\|S_l\|_p\le C\sqrt p\,\|M_l\|_p$.

For positive lags the differences $V_{q,\ell,j}$ are martingale
differences in the original future after $q$, with both versions of
the innovation at $q$ known. Their sum within a scale has norm at
most $CB b_R$ by \eqref{eq:block}. Apply the preceding inequality,
or else bound the individual terms by \eqref{eq:work} and use the
triangle inequality in $L^{p/2}$. The smaller of the two bounds gives
\eqref{eq:square}, after maximizing over at most $(n+m_0)m$ choices.
The zero lag follows directly from \eqref{eq:work}. The
Cauchy--Schwarz inequality within each scale and the bound on the sum
of the $\lambda_R$ give \eqref{eq:outabs}.
\end{proof}

\subsection{An expansion at the original argument}\label{sec:expand}

We shall bound $\mathcal S(F)$ for the corrected fields $F_1,hF_2$
and for scalar Fourier tests. The estimates use the same summation.
The \emph{depth} of a term is the number of row differences already
present in it, with one additional slot counted in the covariance
expansion below. Set
\[
 k_*=\lceil\log(en)\rceil+2 .
\]
If $H$ is a multilinear field and $d$ a displacement, Taylor's formula
with $l$ remaining slots is
\begin{equation}\label{eq:treeTaylor}
\begin{aligned}
 H(x)-H(x-d)
 &=\sum_{b=1}^{l-1}\frac{(-1)^{b-1}}{b!}D^bH(x)[d^{\otimes b}]\\
 &\quad+\frac{(-1)^{l-1}}{(l-1)!}
  \int_0^1(1-\theta)^{l-1}D^l H(x-\theta d)[d^{\otimes l}]\,d\theta .
\end{aligned}
\end{equation}
Only the new slots are displayed. In particular, the total absolute
coefficient for a group of $b$ slots is at most $1/b!$, including
the integral remainder. All nonterminal terms are evaluated at $x$.
In \eqref{eq:treeTaylor} we take $l$ to be $k_*$ minus the current
depth, which starts at zero in the first application below and at one
in the covariance application.

Initially $d=\Delta_v x$ at a site $v$. By \eqref{eq:pshift}, each
slot in a group gives an \emph{edge} from $v$ to $v+\ell$, with
direction $V_{v,\ell}$ and factor $r/\sqrt n$. The following two
applications lead to the same counting problem.
\begin{enumerate}
\item \emph{The first two terms of \eqref{eq:initial}.}
Start at $i$ with the direction $D_i$. Apply \eqref{eq:treeTaylor} to
$F(x)-F(x^{(i)})$, retaining the groups with at least two edges.
In the linear term for $j>i$, retain the edge $i\to j$ as a group
of size one, and subtract $DF(x^{(j)})$ from $DF(x)$ by centering, as
in the proof of \eqref{eq:initial}. This second difference is already
subject to the rule below. The linear term for $j=i$ leads to the
covariance case. With $k$ edges the field is $D^kF$, with its output
paired with $D_i$. Apart from the Taylor coefficients, the
normalization, with the average over $i$ written separately, is
$r^k n^{-(k-1)/2}$.
\item \emph{A covariance term.}
Start with the average over the sites $q$, with divisor $n$, of
\[
 \E\{(G_1(x)-G_1(x^{(q)}))[T_q,P_q]\}.
\]
The two initial directions $T_q,P_q$ depend only on the original
stream through $q$ and on independent auxiliary variables. They may
use the replacement at $q$. After $k-1$ forward edges we have
$D^{k-1}G_1$ and the normalization $(r/\sqrt n)^{k-1}$. We count $P_q$
as an extra slot in the depth $k$. Only the forward edges count toward
the threshold $\kappa$ below.
\end{enumerate}

\paragraph{The stopping rule.}
At every Taylor step choose $l$ so that the depth reaches $k_*$ in
the remainder. Stop if a new lag is zero, if two lags in the new group
coincide, or if the depth reaches $k_*$. Otherwise the latest
destination $v$ in the new group is unique. Its direction is centered
in the original innovation at $v$, and every other direction is fixed
when that innovation is integrated. We may therefore subtract the
field evaluated at $x^{(v)}$ in expectation, and start a new group at
$v$. The parents strictly increase, and every edge uses a single-site
change on the original stream.

\paragraph{The scale restriction.}
As long as fewer than $\kappa$ forward edges have been generated,
use the whole displacement in \eqref{eq:treeTaylor}. Once at least
$\kappa$ edges are present and a further step is required, let $R$ be
the smallest dyadic scale among all the previous forward edges. All
previous lags are positive. Split $\Delta_v x=d_<+d_\ge$ according to
whether the new lag is below $R$ or at least $R$, so that
\[
 d_\ge=\frac r{\sqrt n}B_{v,R},\qquad
 B_{v,R}=\sum_{\substack{\ell\ge R\\v+\ell\in\Lambda}}V_{v,\ell},
 \qquad \|B_{v,R}\|_{p,\infty}\le CB b_R
\]
by \eqref{eq:block}. Use the identity
\begin{equation}\label{eq:tailsplit}
 H(x)-H(x^{(v)})
 =H(x)-H(x-d_<)
  +\frac r{\sqrt n}\int_0^1
       DH(x-d_<-\theta d_\ge)[B_{v,R}]\,d\theta .
\end{equation}
The integral is terminal, and we count it as a final group of size
one. For the first difference use \eqref{eq:treeTaylor} with $d=d_<$.
Thus every continuing group after the threshold has all its scales
strictly below every scale in each earlier group. The last integral
retains a signed block sum, and it uses the small factor $b_R$.

All the arguments in a final term are equal to $x$ or to a
displacement of $x$ that is determined by the last parent, a cutoff
scale and an integration parameter. All these points are of the form
$rW'-b+s\mathbf1$, where $W'$ is independent of the parameters
$t,s$ and of the Gaussian vector used for convolution. The variable
$W'$ is a function of the innovations, their copies, the indices
and the integration parameter.

\subsection{Counting the admissible scales}

A \emph{shape} specifies the ordered group sizes $b_1,\ldots,b_l$, the
child selected to continue in each nonterminal group, the type of
stop, and one or two distinguished positions as needed below.
It includes the group that first reaches $\kappa$, if there is one.
The group sizes $b_i$ are positive integers; a factor $b_R$ attached
to a scale $R$ continues to denote the dependence weight.
For depth $k$ there are at most $C^k$ shapes. Indeed, the sizes
form a composition, the product of the sizes is at most $2^k$,
and the remaining choices are polynomial in $k$. Ambiguities are
broken by the order of the slots. Write $e=k$ or $k-1$ for the number
of forward slots, including the final block in \eqref{eq:tailsplit}.

We reserve the initial direction $T_q$ ($D_q$ in the first
application) and one single-site edge $V_*$ for second moments.
For a fixed shape and scale assignment, give an unreserved ordinary
edge at scale $R'$ the weight $\lambda_{R'}$. Define $\Omega$ to be
the product of those weights times the multiplier in the following
list.
\begin{itemize}
\item For a zero lag or tied siblings, reserve the zero edge or one
of the tied edges. The multiplier is one. The reserved lag is fixed
or determined by its sibling.
\item In the integral of \eqref{eq:tailsplit}, reserve an earlier
edge at the minimum scale $R$. The multiplier is $R b_R$. Here $R$
counts the choices of the missing lag, and $b_R$ pays for the block.
\item At a stop solely by depth, reserve a last-group edge at scale
$R_*$, with multiplier $n_{R_*}$.
\end{itemize}
The Taylor coefficient is kept outside $\Omega$. The covariance
direction $P_q$ will have a separate bound.

\begin{lemma}[Ordered scales]\label{lem:ordered}
For $2\le k\le k_*$,
\begin{equation}\label{eq:ordered}
 \sum_{\rm shapes}\ \sum_{\rm scales}
 \frac{k!}{\prod_i b_i!}\,\Omega
 \le C^k\kappa^{k-2}(1+3n\mathbf1_{\{k=k_*\}}).
\end{equation}
The same bound holds if every ordinary edge is given its own
$\lambda$ weight and a terminal block has weight $b_R$.
\end{lemma}
\begin{proof}
Suppose that $M$ edges in a sequence of groups have scales that
strictly decrease from each group to the next; within a group
the scales can be arbitrary. If the remaining group sizes are $a_i$,
then
\begin{equation}\label{eq:perm}
 \sum_{\rm ordered}\prod_{j=1}^M\lambda_{R_j}
 \le \frac{\prod_i a_i!}{M!}\Big(\sum_R\lambda_R\Big)^M .
\end{equation}
Indeed, for any multiset of scales, a uniform random permutation of
its labeled entries has probability at most $\prod_i a_i!/M!$ of
this event. A tie across a group boundary makes the event impossible.

For a zero, tied or depth stop, discard the first $\kappa-1$
unreserved ordinary positions from the ordering argument, or all of
them if fewer are present. Their weights are summed separately, at a
cost of at most $2$ each. The remaining positions are in the group
that first reached $\kappa$ or in later groups, so \eqref{eq:perm}
applies. The reserved scale costs nothing at a zero or a tie, and at
most $\sum_R n_R\le3n$ at an unrestricted depth stop.

For a block stop, fix the reserved position and its scale $R$.
There are at least $\kappa-1$ other earlier edges, all with scales
at least $R$. Sum the first $\kappa-1$ of them without ordering,
keeping this lower bound. Their total with the multiplier, summed
over $R$, is at most
\[
 \sum_{R\in\mathcal D_n} R b_R
  \left(\sum_{\substack{S\in\mathcal D_n\\S\ge R}}\lambda_S\right)^{\kappa-1}
 \le 1
\]
by \eqref{eq:budget}. The remaining positions again obey
\eqref{eq:perm}. In all cases $a_i\le b_i$ and
$k-M\le\min(k,\kappa+2)$. Consequently
\[
 \frac{k!}{M!}=\binom{k}{M}(k-M)!
 \le C^k\kappa^{k-2}.
\]
For example, bound the first two factors in the factorial by a
constant and each subsequent one by $3\kappa$.
This proves \eqref{eq:ordered} after counting the shapes. The
alternative weights only decrease the terms, since $\lambda_R\le1$
and the multipliers for missing lags count at least one choice.
\end{proof}

\subsection{Two directions kept in a quadratic form}

Write $J_y$ with $y=y_a(t,x)$, including $a=0$. Fix $\mathcal U>0$,
and let $\mathcal Q$ be the set of initial sites for the application,
fixed before the forward lags are assigned. Let $\mathcal L$ specify a
shape and a list of lags, and write $\mathcal Q(\mathcal L)$ for the
sites at which this list is admissible. Assume
\begin{equation}\label{eq:rootcost}
 \frac1n\sum_{q\in\mathcal Q}\E J_y[T_q]\le a_0^2\mathcal U,\qquad
 \sup_{\mathcal L}\frac1n\sum_{q\in\mathcal Q(\mathcal L)}
      \E J_y[V_*]\le C\mathcal U .
\end{equation}
The first estimate is over the entire initial set. The reserved
edge $V_*$ in the second estimate is determined by the list,
its shape and the site $q$. Suppose further that
$|\mathcal Q|\le2n$,
$\|\max_q\|T_q\|_\infty\|_p\le CnB$, and in the second application
$\|\max_q\|P_q\|_\infty\|_p\le CB a_1$, $0\le a_1\le C$.

\begin{lemma}[Summing the expansion]\label{lem:path}
Under \eqref{eq:rootcost}, for fields $F,G_1$ whose respective
tensors $D^k F,D^{k-1}G_1$ satisfy \eqref{eq:liftword} and
\eqref{eq:liftraw}, the absolute values of the two applications are
bounded, respectively, by
\[
 C r^2\bar\delta\,a_0\mathcal U+r^2\mathcal N^{-40},
 \qquad C r\bar\delta\,a_0a_1\mathcal U+r\mathcal N^{-40}.
\]
The constants are independent of $\kappa$ and uniform in sufficiently
large $A$.
\end{lemma}

\begin{proof}
\textit{Step 1: the event for absolute estimates.}
Perform all the centerings first. Let $M_0\ge1$ be the maximum of the
following quantities, where ratios with zero denominator are omitted;
the corresponding numerators then vanish almost surely.
\begin{itemize}
\item The outgoing square functions in \eqref{eq:square} divided by
$Bv_R$, the maximum norms of all $B_{v,R}$ divided by $B b_R$,
and those of the full sums $\sum_{\ell\ge0}V_{v,\ell}$ divided by $B$.
\item The maximum of $\|T_q\|_\infty/(nB)$ and, if present,
$\|P_q\|_\infty/(B a_1)$.
\end{itemize}
Then $\|M_0\|_p\le C$, because the number of sites and scales is
polynomial. Write $\mathbf1_{\rm cut}$ for the indicator of
$\{M_0\le C_{\rm cut}\}$. By Markov's inequality and
$p\ge16\log\mathcal N$, a fixed choice of $C_{\rm cut}$ makes the
probability of the complement at most $\mathcal N^{-140}$, or any
prescribed smaller power of $\mathcal N$. On this event every
displacement is bounded by $C r\delta\le h/2$, by \eqref{eq:pshift}
and \eqref{eq:block}; for a partial displacement use the difference
of the full sum and a tail sum. Additional restrictions on innovations
and copies can be imposed after the centering, provided the combined
exceptional event still has probability at most $\mathcal N^{-140}$.
Exceptional terms are treated in Step~4.

\medskip\noindent
\textit{Step 2: fixed shape and fixed scales.}
In \eqref{eq:liftword} use the two reserved directions. All the other
slots have coordinate labels $\mathbf a$, including the optional
$P_q$ and the final block. The form $Q_{\mathbf a}$ depends on the
original point and on the chosen slots, and it is common to all sites
and lag assignments. Temporarily extract $C B a_1$ for $P_q$ and
$CB b_R$ for a final block, if present. Let $E'$ be the set of
unreserved ordinary edges, and let $N_{\rm free}$ equal one at a zero
or a tie, $R$ for a block stop, or $n_{R_*}$ at an unrestricted depth
stop.

Apply the Cauchy--Schwarz inequality jointly over the lag
assignments, $q$, $\mathbf a$ and the probability space. Omitting
$h^{2-k}$, the bound is the geometric mean of the following two
quantities:
\begin{equation}\label{eq:treeCS}
 \begin{aligned}
 &\frac1n\sum_{q,\mathbf a}\E\left[
     \mathbf1_{\rm cut}Q_{\mathbf a}[T_q]\sum_{\rm lists}
        \prod_{j\in E'}|V_{v_j,\ell_j,a_j}|^2\right],\\
 &\frac1n\sum_{q,\mathbf a}\E\left[
     \mathbf1_{\rm cut}\sum_{\rm lists}Q_{\mathbf a}[V_*]\right].
 \end{aligned}
\end{equation}
The second quantity is bounded by
$C^k k!\mathcal U N_{\rm free}\prod_{j\in E'} n_{R_j}$,
by \eqref{eq:rootcost} and \eqref{eq:liftword}, since the bound for
each fixed lag list is uniform in the list.

In the first quantity sum the products backwards over the groups. At
each parent, an unreserved child costs $(CBv_{R_j})^2$ by
\eqref{eq:square} on the event. A tied leaf is removed before its
sibling. For an internal reserved edge, sum the descendants first, at
a cost that is uniform in the destination of that edge. Thus the
removal of the reserved lag costs at most $N_{\rm free}$. Now drop the
event and apply \eqref{eq:liftword} and the bound on $T_q$ over the
whole set $\mathcal Q$ in \eqref{eq:rootcost}. The first quantity is
at most
\[
 C^k k! a_0^2\mathcal U N_{\rm free}
       \prod_{j\in E'}(CBv_{R_j})^2.
\]

Restoring the extracted factors and the power of $h$, the cost before
normalization is
\begin{equation}\label{eq:treeunit}
 C^k k! h^{2-k} B^{k-1} \Omega\,a_0\mathcal U
 \begin{cases}1&\text{in the first application},\\
 a_1&\text{in the second application}.\end{cases}
\end{equation}
This argument also works with distinct nonnegative quadratic factors
for the two reserved directions: one takes the geometric mean of
the corresponding averaged bounds. We shall use this version in
Section~\ref{sec:gap}.

\medskip\noindent
\textit{Step 3: summation.}
Restore the normalizations and the Taylor coefficients, and apply
Lemma~\ref{lem:ordered}. After extracting $r^2\delta a_0\mathcal U$
in the first case and $r\delta a_0a_1\mathcal U$ in the second, the
remaining sum is at most
\begin{equation}\label{eq:ordersum}
 \sum_{k=2}^{k_*} C^k (\kappa\delta/h)^{k-2}
            (1+3n\mathbf1_{\{k=k_*\}})\le C .
\end{equation}
Indeed, $h=A\bar\delta=A H_0\delta$ and $k_*-2\ge\log(en)$, and we
choose $A$ so that $C/A\le e^{-3}$. The bound remains true with any
fixed polynomial in $k$ in the sum, by increasing $A$. Since
$\delta\le\bar\delta$, this gives the asserted main terms.

\medskip\noindent
\textit{Step 4: the exceptional event.}
Fix the final parent, the cutoff scale and the integration parameter
before summing over the coordinates. There are at most $C n^2$
discrete choices, including the undisplaced case. The evaluation point
is now common. For fixed labels, the absolute sum of the outgoing
coordinates on a scale is bounded by $M_0 B\lambda_R$, by the
Cauchy--Schwarz inequality. Sum all the ordinary edges from the leaves
upwards using this bound. Charge $M_0 B b_R$ for the final block,
$M_0 n B$ for the root and $C M_0 B$ for the possible extra direction.
These estimates are independent of the labels. We can therefore apply
\eqref{eq:liftraw} pointwise after the lag summation. On any event of
probability at most $\mathcal N^{-140}$,
$\E[\mathbf1_{\rm event} M_0^{k+1}]\le C^k\mathcal N^{-70}$ by
H\"older's inequality, since $2(k_*+1)\le p$. The alternative weights
in \eqref{eq:ordered} preserve the ordering gain; indeed, we have
dropped path restrictions only for fixed scales. Finally
\[
 n^{-(k-1)/2} B^{k+1}h^{-k-1}
    =B^2\delta h^{-3}(\delta/h)^{k-2}.
\]
All additional factors are polynomial in $n$, since $B\le\sqrt n$
and $h^{-1}\le\sqrt n$. The sum \eqref{eq:ordersum} now gives the
claimed exceptional bounds, retaining $r^2$ and $r$, respectively.
\end{proof}

\subsection{The covariance term and the averaged energy}
\label{sec:covnew}

Lemma~\ref{lem:path} requires bounds on the form $J_y$ evaluated on
rows, averaged over the sites. We now show that such averaged
energies are controlled by the trace $\E\mathcal J(y)$. Let
$y=y_a(t,x)$ and keep the correction parameter $a$ fixed. For each
integer $\tau\ge0$ let $Z_i^\tau$ denote the row $D_i$ computed
from the original innovations at the sites $s\le i-\tau$ and an
independent stream at the sites $s>i-\tau$. In particular
$Z_i^0=D_i$. We use the \emph{same} independent stream for all the
rows in a sum. Define
\begin{equation}\label{eq:avenergy}
 U_*=\sup_{\tau\ge0}\frac1n\sum_{i=1}^n \E J_y[Z_i^\tau],
 \qquad
 \widetilde U=U_*+(e\,nd)^{-20}.
\end{equation}
These quantities are finite by $J_y[v]\le Ch^{-3}\|v\|_\infty^2$.
The order in which the average and the supremum are taken will allow
us to use orthogonality across the time indices.

\begin{lemma}[Averaged covariance comparison]\label{lem:avcov}
Take any of the symmetric matrix fields
\[
 G_1(x)=DF_1(x),\qquad
 G_1(x)=h\{DF_2(x)+DF_2(x)^\top\}/2,\qquad G_1(x)=hJ_y .
\]
Then, for $A$ sufficiently large,
\begin{equation}\label{eq:avcov}
 \sup_{\tau\ge0}\left|\frac1n\sum_{i=1}^n
 \E\left[\big(Z_i^\tau(Z_i^\tau)^\top-\Gamma\big):G_1(x)\right]\right|
 \le C r\bar\delta\widetilde U+r(e\,nd)^{-30}.
\end{equation}
In particular,
\begin{equation}\label{eq:avclose}
 U_*\le 2\E\mathcal J(y)+(e\,nd)^{-15}.
\end{equation}
\end{lemma}

\begin{proof}
\textit{Step 1: changing a bounded number of inputs.}
If $V_j$ is a row computed after replacing a bounded number of
innovations at prescribed sites, then
\begin{equation}\label{eq:avfew}
 \E J_y[V_j]\le C \E J_y[D_j]+(e\,nd)^{-30}.
\end{equation}
Indeed, by exchanging the copies at those sites, the left-hand side
equals $\E J_{y'}[D_j]$, with $x'$ computed using the replacements and
$y'=y_a(t,x')$. Each single-site displacement is bounded in the
maximum norm in $L^p$ by $C r\delta$, by \eqref{eq:pshift} and
\eqref{eq:block} on the full interval. Thus
$\|y'-y\|_\infty\le2\|x'-x\|_\infty\le h$ on the usual cutoff event
if $A$ is sufficiently large, and \eqref{eq:wordstable} applies. On
the exceptional set use the global bound on $J$ and H\"older's
inequality. This argument is uniform over the sites and the choices of
copies, which may depend deterministically on $j$.
For any fixed list of forward lags, the row time
$j=q+\ell_1+\cdots+\ell_b$ along the branch to the reserved edge
is injective in $q$, and the forward expansion retains only
$1\le j\le n$. Hence every forward difference $V$ along that list
satisfies
\[
  \frac1n\sum_q\E J_y[V]\le C\widetilde U
\]
by \eqref{eq:avfew} and the quadratic inequality for differences.

\medskip\noindent
\textit{Step 2: grouping before taking absolute values.}
Fix $\tau$. Apply \eqref{eq:pswap} to $Z_i^\tau(Z_i^\tau)^\top$ in
descending order of the original sites, using the common independent
stream also for the new replacements. This is permissible row by row,
because the newly replaced sites are at most $i-\tau$ and hence
disjoint from the auxiliary sites already used in $Z_i^\tau$. At a
site $q\le i-\tau$ the two rows are
\[
  u_i=Z_i^{i-q},\qquad u'_i=Z_i^{i-q+1}.
\]
Thus the contribution at $q$ is paired with
$G_1(x)-G_1(x^{(q)})$, where $x^{(q)}$ uses the independent
innovation at $q$. For $H\in\{0\}\cup\mathcal D_n$ let
\[
 I=I(q,H,\tau)=\{i\in[1,n]\cap\mathbb Z:\ i-q\in\mathcal H_H,\quad
            \tau\le i-q\le m_0\}.
\]
At $H=0$ the only possible row is $i=q$, and it occurs only for
$\tau=0$. Each positive scale $H$ comprises at most $H$ rows.
Further lags give zero increments, by the finite memory. Write
\[
 A_q=\sum_{i\in I}u_i,\qquad B_q=\sum_{i\in I}u'_i,\qquad
 P_q=A_q-B_q,\qquad T_q=A_q+B_q .
\]
For positive lags, condition on the original stream and on the
independent stream through time $q$. Both evaluations of $G_1$ are
then fixed, while each row sequence in the display is a martingale
difference sequence in the remaining fresh innovations. Its cross
terms therefore vanish in conditional expectation. For the group
$i=q$ there are no cross terms. Since $G_1$ is symmetric, the sum on
the left of \eqref{eq:avcov}, before the absolute value and the
supremum are taken, is exactly
\begin{equation}\label{eq:avgroup}
 \frac1{2n}\sum_H\sum_q
 \E\left[\big(G_1(x)-G_1(x^{(q)})\big)[T_q,P_q]\right],
\end{equation}
including the separate zero-lag group. This step uses the matrix
identity $A_qA_q^\top-B_qB_q^\top=(T_qP_q^\top+P_qT_q^\top)/2$.

The two arguments in \eqref{eq:avgroup} have complementary bounds.
We measure the change $P_q$ in the maximum norm and the sum $T_q$
in the random quadratic form. This choice retains the small
dependence coefficient on the first and costs only $\sqrt{n_H}$
on the second. The first estimate below uses \eqref{eq:block} on a
single common input stream, since $u_i,u'_i$ differ only at $q$. The
second uses the same conditional orthogonality. At $H=0$ we have
$b_0=n_0=1$.
\begin{align}
 \|P_q\|_{p,\infty}&\le C B b_H,\notag\\
 \frac1n\sum_q\E J_y[T_q]
 &\le \frac2n\sum_q\sum_{i\in I(q,H,\tau)}
     \E\{J_y[Z_i^{i-q}]+J_y[Z_i^{i-q+1}]\}
 \le 4n_H U_* .\label{eq:avgroupenergy}
\end{align}
For the last inequality, fix $i-q$ first. Each of the two offsets
is then constant, so \eqref{eq:avenergy} applies to the sum over $i$.
For $i=q$, use \eqref{eq:work} for the first bound and
\eqref{eq:avenergy} with ages zero and one for the second.

\medskip\noindent
\textit{Step 3: the forward expansion.}
Use the second application of Lemma~\ref{lem:path} on each group,
with $\mathcal Q=\{q:I(q,H,\tau)\ne\varnothing\}$,
$a_0=2\sqrt{n_H}$, $a_1=b_H$ and $\mathcal U=\widetilde U$.
Both $P_q$ and $T_q$ are fixed when any original innovation after
$q$ is integrated out. Choose the forward copies at the subsequent
sites independently of the fresh future in $T_q,P_q$. The first
replacement at $q$ is shared with $x^{(q)}$, as required by
\eqref{eq:pswap}. For each fixed $\tau,H$ we can use one stream of
independent copies for the forward differences, and separate
independent streams for the fresh futures of the roots. This
preserves the joint law of each summand. In particular
\eqref{eq:square} holds simultaneously for the forward edges in this
realization. The root estimates are \eqref{eq:avgroupenergy} and
\eqref{eq:avfew}, with
$\|\max_q\|T_q\|_\infty\|_p\le C n B$ by the triangle inequality.
The maximum over $q$ in the bound for $P_q$ costs a numerical
constant by our choice of $p$. Thus the total cost is bounded by
\[
 C r\bar\delta\widetilde U\left(1+\sum_{H\in\mathcal D_n}\sqrt H\,b_H\right)
   +r(e\,nd)^{-30}.
\]
By \eqref{eq:weakbudget} this proves \eqref{eq:avcov}. With
$G_1=hJ_y$, divide by $h$ and take the supremum over $\tau$. We get
\[
 U_*\le\E\mathcal J(y)+ C A^{-1}\widetilde U
                       + h^{-1}(e\,nd)^{-30}.
\]
Using $h^{-1}\le\sqrt n$ and increasing $A$ proves \eqref{eq:avclose}.
\end{proof}

\subsection{Consequences for the tests}

We can now state the three estimates which are the output of the
expansion and the input of Sections~\ref{sec:twoface}--\ref{sec:finish}.
They are \eqref{eq:papp}, with its consequences \eqref{eq:papp1} and
\eqref{eq:papp2}, and the Fourier estimate \eqref{eq:pcf}.

\begin{lemma}[Corrected comparison]\label{lem:energy}
For $F_1(x)=\nabla_x V_a(t,x)$ and $F_2(x)=(\nabla P)(y)$, with
$|a|\le c_qh$ as in the entropy construction,
\begin{equation}\label{eq:papp}
 |\mathcal S(F_1)|+h|\mathcal S(F_2)|
 \le C r^2\bar\delta\,\E\mathcal J(y)+r^2\mathcal N^{-12}.
\end{equation}
For $r=\sqrt{1-t}$, $t<1$ and fixed $a$ and regularization on each
time interval, this implies
\begin{align}
 \left|\frac{d}{dt}\E V_a(t,x)
      -\frac12\E[\Gamma:(H-HT)]\right|
     &\le C r\bar\delta\,\E\mathcal J(y)+r\mathcal N^{-10},
       \label{eq:papp1}\\
 \left|\E[Y^\top\nabla P(y)]
      -r^2\E[(2\mathcal I-\mathcal J)(y)]\right|
     &\le C r^2\frac{r\bar\delta+|a|}{h}\E\mathcal J(y)
             +r^3\mathcal N^{-10}.
       \label{eq:papp2}
\end{align}
\end{lemma}

\begin{proof}
For each of $F_1,hF_2$ use Lemma~\ref{lem:path} with
$\mathcal Q=\{1,\ldots,n\}$, $a_0=1$, $\mathcal U=\widetilde U$
and $T_i=D_i$. The root estimate is \eqref{eq:avenergy} at age zero,
and \eqref{eq:avfew} supplies the estimate on the reserved
difference. Use Lemma~\ref{lem:avcov} with age zero on the last
term of \eqref{eq:initial}, which carries an extra factor $r$.
This proves \eqref{eq:papp} by \eqref{eq:avclose}.

Since $\partial_t V_a=\Gamma:H/2$ at fixed $x$, $DF_1=HT$ and
$r'=-1/(2r)$, the difference inside \eqref{eq:papp1} equals
$-\mathcal S(F_1)/(2r)$ for $t<1$.
For \eqref{eq:papp2}, $DF_2=(D^2P)T$ gives the exact identity
\[
 \E[Y^\top\nabla P(y)]
   =r^2\E[\Gamma:((D^2P)(y)T)]+r\mathcal S(F_2).
\]
In particular the error in \eqref{eq:papp} for $hF_2$ is multiplied
by $r/h$. To remove $T$ in the trace, use
\[
 |D^2P(y)[v,(T-\mathrm{Id})v]|
 \le j(v) j((T-\mathrm{Id})v)
 \le C|a|h^{-1}J_y[v].
\]
The first inequality follows from $D^2P=I-K$ with $I,K\succeq0$, and
the second is \eqref{eq:ybound}. Take the trace against $\Gamma$ and
use $\Gamma:D^2P=2\mathcal I-\mathcal J$.
\end{proof}

\paragraph{One-dimensional projections.}
We also need a Fourier estimate. For a contiguous $\Lambda$ as in
Section~\ref{sec:swap}, $F(x)=v\exp(i\lambda v^\top x)$, $v\in\R^m$,
$\lambda\in\R$, and $h|\lambda|\|v\|_1\le1$, we have
\begin{equation}\label{eq:pcf}
 |\mathcal S(F)|\le C r^2\lambda^2\bar\delta\|v\|_1
 \left\{v^\top\Gamma v+\mathcal N^{-10}\|v\|_1^2\right\}.
\end{equation}
To verify this, use the same expansion on $\Lambda$ throughout,
including the covariance grouping \eqref{eq:avgroup} with age zero
and $i\in\Lambda$. The case $\lambda v=0$ is immediate. The two
reserved slots use the fixed quadratic form $v v^\top$.
By \eqref{eq:plag}, the mean square of a reserved projection is at
most $4v^\top\Gamma v$ for an ordinary row difference. For $T_q$
in a group of length at most $n_H$ it is at most
$4n_H v^\top\Gamma v$, by martingale orthogonality. Each ordinary
coordinate label $j$ has the weight $|v_j|$. Thus the counterpart of
the factor $C^k k!h^{2-k}$ in \eqref{eq:treeunit} is at most
\[
 |\lambda|^k\|v\|_1^{k-1}\le
 \lambda^2\|v\|_1 h^{2-k}.
\]
The full absolute coefficient sum is at most
$\lambda^2\|v\|_1^3 h^{2-k}$, so the proof for the exceptional event
also applies after these powers have been extracted. The sums over the
scales, including $\sum_{H\in\mathcal D_n}\sqrt H b_H$, give
\eqref{eq:pcf}. Note that this proof uses interval sums normalized by
$\sqrt n$.

\section{The product expansion for polynomial dependence}
\label{sec:product}

In this section we work under the assumptions of
Theorem~\ref{th:product}, with $h=A\delta$, and prove
\eqref{eq:papp}--\eqref{eq:pcf} with $\bar\delta=\delta$.
The ordered argument of Section~\ref{sec:tree} estimates the size of
several changes along a martingale path, and a direct $L^p$ bound on
the square function in \eqref{eq:square} can cost $\sqrt p$. Here we
proceed differently. We project the sum onto sets of innovations, as
in the Hoeffding decomposition \cite{Hoeffding,EfronStein}, and use
orthogonality under a random replacement of sites, that is, under the
noise operator on a product space \cite{ODonnell}. The order of the
operations matters: we sum squares at the earliest site of each
tuple, and then use an operator norm to combine the two time
directions.

Several letters have a local meaning in this section. The input
stream is denoted by $X$, and $Y,Y',Y^\pm$ are partially resampled
versions of it; $I$ is the index set of the innovation sites, $S$ is
the unnormalized sum, and $D,\mathcal D$ denote sets of sites.

\subsection{Projections on the innovation sites}

Let $\Lambda$ be a contiguous subinterval of $\{1,\ldots,n\}$. For
$0\le r\le1$ write
\[
 I=\{1-m_0,\ldots,n\},\quad X=(\varepsilon_i)_{i\in I},\quad
 S=\sum_{v\in\Lambda}D_v,\quad W=S/\sqrt n,\quad
 x=rW-b+s\mathbf1.
\]
We use \eqref{eq:block} with $b_\ell=(1+\ell)^{-\alpha}$,
$\alpha>1/2$, and write $\gamma_0=\alpha-1/2$. Constants may depend on
$\alpha$. Let $\mathsf E_i$ be the operator that integrates only the
site $i$, and put $\Pi_i=\mathrm{Id}-\mathsf E_i$. These projections
commute. Define
\begin{equation}\label{eq:prodnoise}
 \begin{gathered}
 \mathsf L=\sum_{i\in I}\Pi_i,\qquad
 \mathsf T_u=\prod_{i\in I}(\mathsf E_i+u\Pi_i),\qquad
 Q=\mathsf L^{-1}S=\int_0^1\mathsf T_u S\,\frac{du}{u},\\
 z_i=\Pi_i Q,\qquad A_{ij}=\Pi_i\Pi_j Q,\qquad
 H_{ijk}=\Pi_i\Pi_j\Pi_k Q .
 \end{gathered}
\end{equation}
The inverse of $\mathsf L$ acts on centered functions. Repeated
indices are allowed, so $A_{ii}=z_i$. For $D\subset I$ put
$\Pi_D=\prod_{i\in D}\Pi_i$. The orthogonal projections
$\Pi_D\prod_{i\notin D}\mathsf E_i$ sum to the identity; their ranges
are the components of the Hoeffding decomposition. On the range
indexed by $D$, the operators $\mathsf L$ and $\mathsf T_u$ act as
multiplication by $|D|$ and $u^{|D|}$, respectively. This proves the
integral formula in \eqref{eq:prodnoise} and gives
\begin{equation}\label{eq:prodparse}
 \sum_i z_i=S,\qquad
 \sum_i\E z_i^{\otimes2}\preceq
 \sum_{i,j}\E A_{ij}^{\otimes2}
 =\E S^{\otimes2}=|\Lambda|\Gamma .
\end{equation}
Indeed, a nonempty component indexed by $D$ contributes $|D|$
singleton terms and $|D|^2$ ordered pairs, each with the squared
multiplier $|D|^{-2}$. The last equality uses martingale
orthogonality. This is the identity announced in the introduction:
the covariance of the sum is represented exactly as a sum of squares
of the vectors $A_{ij}$.

Each projected row still depends only on the innovations in
$[v-m_0,v]$, and it vanishes if a marked site is outside that
interval. In particular $A_{ij}$ vanishes for $|i-j|>m_0$ and depends
only on $[i-m_0,i+m_0]\cap I$.

We use independent copies at the sites, and write $\mathsf E'_i$ for
the integration of the copy at $i$. Since $\sum_j A_{ij}=\Pi_i S$,
\[
 d_i=x-x^{(i)}=\frac r{\sqrt n}\Delta_i S,\qquad
 \Delta_i S=\sum_j(A_{ij}-A_{ij}^{(i)}).
\]
For $t\ge i$ put $S^{\ge t}=\sum_{v\in\Lambda,\,v\ge t}D_v$. Then
\begin{equation}\label{eq:prodtail}
 \begin{aligned}
 \|\Pi_i S^{\ge t}\|_{p,\infty}
 &\le\|\Delta_i S^{\ge t}\|_{p,\infty}\le CB(1+t-i)^{-\alpha},\\
 \|\Pi_k\Delta_i S\|_{p,\infty}
 &\le CB(1+|k-i|)^{-\alpha}.
 \end{aligned}
\end{equation}
The first line follows by integrating the copy and applying
\eqref{eq:block} on the remaining interval. For $k>i$ only the rows
from $k$ onward contribute, so we apply the first line with $t=k$
and use $\|\Pi_k\|_{p\to p}\le2$. For $k<i$ commute the operators
and apply the first line at the site $k$ with $t=i$ before
differencing. For $k=i$ the copy is fixed by $\mathsf E_i$, and
$\Pi_i\Delta_i S=\Pi_i S$. In particular
$\|d_i\|_{p,\infty}\le Cr\delta$.

\subsection{Square sums at the earliest site}

Fix a product input $x_0$ and $0<u<1$. To form a random input $Y$,
retain each site of $x_0$ independently with probability $u$, and
otherwise draw it afresh from its law $P_i$. Write $\omega_i$ for the
retention indicators and $\mu_i=u\delta_{x_{0,i}}+(1-u)P_i$. For a
square-integrable Hilbert-valued function $f$,
\begin{equation}\label{eq:prodbessel}
 \begin{aligned}
 \Pi_D\mathsf T_u f(x_0)
 &=\E\left[f(Y)\prod_{i\in D}\frac{\omega_i-u}{1-u}\right],\\
 \sum_{|D|=l}\|\Pi_D\mathsf T_u f(x_0)\|^2
 &\le \left(\frac u{1-u}\right)^l\mathsf T_u\|f\|^2(x_0).
 \end{aligned}
\end{equation}
The first formula follows by integrating one site at a time.
The products of the scores $(\omega_i-u)/(1-u)$ for distinct sets are
orthogonal, with squared norm $(u/(1-u))^l$, and this gives the second
formula by Bessel's inequality. All evaluations use versions defined
almost everywhere. There are only finitely many retention patterns,
and applying Fubini's theorem to each of them gives a common set of
bases $x_0$ of full measure for all $0<u<1$.

In each summand we may evaluate one chosen site $i\in D$ at a
fresh value and integrate its square in that value; the choice may
depend on $D$. To see this, decompose $f$ orthogonally under
$\prod_i\mu_i$. The kernel integrates all unmarked sites against
$\mu_i$ and annihilates constants at each mark, so only the component
for $D$ survives. At an ordinary mark the kernel
$u(\delta_{x_{0,i}}-P_i)$ has norm at most $\sqrt{u/(1-u)}$ on
$L^2(\mu_i)$, by the score formula. At a fresh mark the output, as a
function of $w\sim P_i$, is $u(f(w)-\int f\,dP_i)$ in that variable.
Its $L^2(P_i)$ norm is bounded by $u(1-u)^{-1/2}\|f\|_{L^2(\mu_i)}$.
Multiplying the one-site bounds and summing the orthogonal squares
proves the assertion. Ordered distinct labels cost at most $l!$ in
the sum of squares.

Use a superscript $\ge t$ on the arrays in \eqref{eq:prodnoise} when
$S$ is replaced by $S^{\ge t}$. For a coordinate $a$, a scale $R\ge2$
and $t\ge i$ we have
\begin{equation}\label{eq:prodout}
 \begin{aligned}
 \left\|\left(\sum_{i\le j\le i+2R}|A^{\ge t}_{ij,a}|^2\right)^{1/2}\right\|_p
 &\le CB(1+t-i)^{-\alpha},\\
 \left\|\left(\sum_{i\le j,k\le i+2R}|H^{\ge t}_{ijk,a}|^2\right)^{1/2}\right\|_p
 &\le CB(1+t-i)^{-\alpha}\log(eR).
 \end{aligned}
\end{equation}
The indices are restricted to $I$. Either bound allows a fixed
additional projection $\Pi_q$ on the entries, or one fresh marked site
with its square integrated inside the sum, or both. The projection
precedes the fresh evaluation.

To prove \eqref{eq:prodout}, take $f=\Pi_i S^{\ge t}_a$, with the
optional $\Pi_q$ applied as well. The factor of $\mathsf T_u$ at the
site $i$ acts on $f$ as multiplication by $u$. Thus each entry is the
integral against $du$ of $\Pi_D\mathsf T_{u,-i} f$, where
$\mathsf T_{u,-i}$ omits the site $i$ and $D$ comprises the distinct
remaining marks different from $i$. Each set arises at most three
times in either sum. Keep $i$ fixed in \eqref{eq:prodbessel},
integrating its square too if that site is fresh. Splitting according
to whether the fresh site is $i$ allows either version of the bound.
Taking the square root and the $L^p$ norm costs at most
$C(u/(1-u))^{|D|/2}\|f\|_p$ at each fixed cardinality, by the
contraction property on $L^{p/2}$. For zero or one remaining mark this
integrates to $C\|f\|_p$. With two marks integrate only up to
$1-R^{-2}$, at a cost $C\log(eR)\|f\|_p$. On the remaining interval
bound the $O(R^2)$ entries separately in $L^p$ by $4\|f\|_p$ and sum
their squares by Minkowski's inequality, at a cost $CR\|f\|_p$ before
integration. A fresh evaluation obeys the same individual bound, by
Jensen's inequality. Now use \eqref{eq:prodtail}. If the earliest site
itself is evaluated on one common fresh input without averaging, the
resulting array also has the same $L^p$ estimate, by equality in law.

\subsection{Operator bounds in both time directions}

For the product calculation use the scales $R=2,4,8,\ldots$ with the
distance classes $\mathcal H_2=[0,4)$ and $\mathcal H_R=[R,2R)$ for
$R\ge4$. For a fixed coordinate $a$ put
\[
 \begin{aligned}
 M_{ij,a}&=|A_{ij,a}|+(\mathsf E'_i|A_{ij,a}^{(i)}|^2)^{1/2},\\
 N_{ijk,a}&=|H_{ijk,a}|+(\mathsf E'_i|H_{ijk,a}^{(i)}|^2)^{1/2},
 & C_{ik}&=B(1+|i-k|)^{-\alpha}.
 \end{aligned}
\]
We allow a fixed $\Pi_q$ on the entries before these weights are
formed. Suppress $a$, and restrict $M_R$ to $|j-i|\in\mathcal H_R$ and
$N_R$ to $\max(i,j,k)-\min(i,j,k)\in\mathcal H_R$.
There is a common random variable $\mathsf M_*=\mathsf M_*(X)\ge1$,
with $\|\mathsf M_*\|_p\le C$, such that
\begin{equation}\label{eq:prodspec}
 \begin{aligned}
 \|M_R\|_{2\to2}&\le CB\mathsf M_* R^{-\gamma_0},
 \qquad\sup_i\Big(\sum_k C_{ik}^2\Big)^{1/2}\le CB,\\
 \sum_{i,j,k}u_i(N_R)_{ijk}V_{jk}
 &\le CB\mathsf M_* R^{-\gamma_0}\log(eR)\,\|u\|_2\|V\|_{\rm F}
 \qquad(u,V\ge0).
 \end{aligned}
\end{equation}
To construct $\mathsf M_*$, take the maximum of one and of the square
roots in \eqref{eq:prodout}, each divided by its displayed bound,
including the versions with a fixed projection and an integrated
fresh site. For the latter use each fixed choice of the fresh
position in the tuple. Only polynomially many coordinates, fixed
sites, integer cutoffs and dyadic scales up to $2|I|$ occur. Thus the
$L^p$ cost of the maximum is bounded by a constant. For a tuple of
diameter in $\mathcal H_R$ with earliest site $e$, use $t=e+R$ if
$R\ge4$ and $t=e$ otherwise; earlier rows vanish after the projection
at the latest site. This gives the bounds
$CB\mathsf M_* R^{-\alpha}$ and
$CB\mathsf M_* R^{-\alpha}\log(eR)$ for the respective square roots
with the earliest site fixed.

In the upper triangle of $M_R$ these are estimates for the rows. Apply
the Cauchy--Schwarz inequality in each row and count at most $2R+1$
rows for each column. In the lower triangle they are estimates for the
columns, with the later site fresh in the second summand of
$M_{ij,a}$. Apply the same argument to the transpose. The bound for
$C_{ik}$ follows from $2\alpha>1$.

For $N_R$ assign ties to one earliest position. If $i$ is earliest,
the Cauchy--Schwarz inequality in $(j,k)$ and then in $i$ costs the
stated square root bound times $\sqrt{2R+1}\|u\|_2\|V\|_{\rm F}$,
since each $(j,k)$ occurs for at most $2R+1$ choices of $i$. If $j$ is
earliest, the factor after the square root bound is at most
\[
 \sum_j\Big(\sum_{|i-j|\le2R}u_i^2\Big)^{1/2}
       \Big(\sum_k V_{jk}^2\Big)^{1/2}
 \le\sqrt{4R+1}\|u\|_2\|V\|_{\rm F}.
\]
For $k$ earliest use the columns of $V$ instead. This proves
\eqref{eq:prodspec}. Both bounds are summable over the dyadic scales;
this is where $\alpha>1/2$ is used. On the joint space of inputs and
copies, the normalized maxima in \eqref{eq:prodtail} also have a
bounded $L^p$ norm, by the same count. Markov's inequality at a
sufficiently large constant makes the failure probability at most
$(e\,nd)^{-M}$ for any fixed $M$.

\subsection{The covariance on the product space}\label{sec:productcov}

By \eqref{eq:prodparse}, the covariance of the sum is the expectation
of $\sum_{i,j}A_{ij}^{\otimes2}$. In the expansion this random matrix
has to be compared with its mean, and for this purpose we need to
write its centered projections through vectors that can be measured
in the quadratic form $J$. This is the content of
Lemma~\ref{lem:prodrep} below.

For a deterministic mask $M\subset I$ let $X^M$ be the input that uses
a fresh stream on $M$ and the original innovations elsewhere. The same
mask is used for all pairs. With $\mathcal N=e\,nd$, put
\begin{equation}\label{eq:prodenergy}
 \mathcal U_0=\sup_M\frac1n\sum_{i,j}\E J_x[A_{ij}(X^M)],
 \qquad \mathcal U=\mathcal U_0+\mathcal N^{-20}.
\end{equation}
Here $J_x$ can be any positive semidefinite form depending on the
original stream through $x$. Any auxiliary randomness in the
forms is independent of the original stream, of all copies and of all
retention indicators. We assume, for some fixed $C_0$,
\[
 J_{x+z}\preceq C J_x\quad(\|z\|_\infty\le h),\qquad
J_x[v]\le Ch^{-3} Z_*\|v\|_\infty^2,\qquad
 \|Z_*\|_4\le\mathcal N^{C_0}.
\]
Up to a constant we can use
$Z_*=h^3\sup_{\|v\|_\infty\le1}J_x[v]$. This scalar envelope
then has the same moment bound after an exchange of streams.
We take $A\delta\le h\le1$ with $A$ sufficiently large. Examples
include the original $J_x$, its composition $J_{y_a(t,x)}$ and
their multiples by $h$. For the composition use the bound on
$D_xy_a$ and apply \eqref{eq:wordstable} in two steps.

The bound $Cn\mathcal U$ for the sum in \eqref{eq:prodenergy}
allows two changes to the common mask, chosen separately for each
pair. More precisely, for a deterministic $F\subset I$ with
$|F|\le2$,
\begin{equation}\label{eq:prodexchange}
 \E J_x[A_{ij}(X^{M\triangle F})]
 \le C\E J_x[A_{ij}(X^M)]+\mathcal N^{-40}.
\end{equation}
To see this, exchange the two streams at $F$ to move the change to
$x$. By \eqref{eq:prodtail}, each of the at most two moves has an
$L^p$ maximum norm of at most $C\delta$. Outside an event of
probability $\mathcal N^{-C_1}$ both are at most $h$, for any fixed
$C_1$ if $A$ is sufficiently large, and stability applies there. On
the exceptional event use H\"older's inequality, the bound on $Z_*$ on
the exchanged stream, $\|A_{ij}\|_{p,\infty}\le CB$ from
\eqref{eq:prodout} and $B,h^{-1}\le\sqrt n$. This gives the stated
error when $C_1$ is fixed large enough. For a constant form the two
expectations are equal.

Define the symmetric matrices
\begin{equation}\label{eq:prodB}
 C_M(X)=\E_{\rm copies}\sum_{i,j}A_{ij}(X^M)^{\otimes2},
 \qquad B_q=\Pi_q\mathsf L^{-1}(C_M-\E C_M).
\end{equation}
By \eqref{eq:prodparse}, $\E C_M=|\Lambda|\Gamma$. Since
$\sum_q B_q=C_M-\E C_M$ and $\mathsf E_q B_q=0$, a symmetric
matrix field $G_1$ satisfies, whenever the products are integrable,
\begin{equation}\label{eq:prodBcenter}
 \E[(C_M-|\Lambda|\Gamma):G_1(x)]
 =\sum_q\E[B_q:(G_1(x)-G_1(x^{(q)}))].
\end{equation}

\begin{lemma}[Representatives of the covariance terms]\label{lem:prodrep}
Index the terms by $\iota=q$ or by $\iota=(q,k)$ with $k\ne q$.
There are vectors $V_{\iota,a}$, $1\le a\le m$, such that
\begin{equation}\label{eq:prodrep}
 \operatorname{sym}\sum_a e_a\otimes V_{\iota,a}
 =\begin{cases}
 B_q&\iota=q,\\
 \Pi_k B_q&\iota=(q,k),
 \end{cases}
 \qquad \operatorname{sym}T=(T+T^\top)/2 .
\end{equation}
They depend only on $X$ in $[q-2m_0,q+2m_0]\cap I$, vanish for
$|k-q|>2m_0$ in the second case, and belong to the range of $U$
almost surely. They are independent of the test parameters.

Let $a$ be any specified entry of a coordinate tuple $\mathbf a$.
For positive semidefinite forms $Q_{\mathbf a}$ depending only on the
original stream and the independent auxiliary randomness, with
$\sum_{\mathbf a}Q_{\mathbf a}\preceq D J_x$ at the common base
point, the representatives satisfy
\begin{equation}\label{eq:prodcost}
 \E\sum_{\mathbf a,\iota}Q_{\mathbf a}[V_{\iota,a}]
 \le C D B^2 n\mathcal U .
\end{equation}
In particular for every $a,v$ we have
\[
 \sum_\iota\E |v^\top V_{\iota,a}|^2
 \le C B^2\big(|\Lambda|\Gamma[v]+n\mathcal N^{-20}\|v\|_1^2\big).
\]
For the raw sizes and the empirical squares of each coordinate $c$
we have
\begin{equation}\label{eq:prodraw}
 \left\|\max_{\iota,a}\|V_{\iota,a}\|_\infty\right\|_{p/2}
 \le C n^2 B^2,
\end{equation}
\begin{equation}\label{eq:prodvariance}
 \operatorname{Var}\left(\sum_{i,j} A_{ij,c}^2\right)\le C B^2 n .
\end{equation}
\end{lemma}

\begin{proof}
Write $\mathcal D$ for the set of sites in $\iota$ and
$l=|\mathcal D|$. The matrix in \eqref{eq:prodrep} is
\[
 \int_0^1\Pi_{\mathcal D}\mathsf T_u C_M\,w(u)\,\frac{du}{u},
 \qquad w(u)=1 .
\]
For $l=1$ we also prove the estimates for the weight
$w(u)=(-\log u)^{-1/2}/\sqrt\pi$, which gives
$\Pi_q\mathsf L^{-1/2}(C_M-\E C_M)$ by integration on each
nonconstant component. The contribution vanishes if
$\mathcal D\cap M\ne\varnothing$. Otherwise form $Y$ as in
\eqref{eq:prodbessel} with base $X$, always drawing fresh inputs on
$M$. Write $\E_\circ$ for the integration of this noise and of any
additional draws given $X$, and $\omega_s$ for the retention
indicators. Set
\[
 \rho_{\mathcal D}=\prod_{s\in\mathcal D}\frac{\omega_s-u}{1-u},
 \qquad \E_\circ|\rho_{\mathcal D}|=(2u)^l .
\]
The integrand before multiplication by $w(u)/u$ is
$\E_\circ\rho_{\mathcal D}\sum_{i\le j}c_{ij}A_{ij}(Y)^{\otimes2}$
with $c_{ii}=1$ and $c_{ij}=2$ for $i<j$. We construct vector
representatives inside this integral. The identity
\[
 \operatorname{sym}\big((v-v')\otimes(v+v')\big)
       = v^{\otimes2}-(v')^{\otimes2}
\]
permits us to assign the difference to the ordinary coordinate
$a$ in every symmetric contraction. The two cases of
\eqref{eq:prodrep} are constructed separately.

\medskip\noindent
\textit{Step 1: partition of the sites.}
Use an auxiliary dyadic width $H\ge2$, namely the smallest one for
which the integers $\lfloor v/H\rfloor$, $v\in\{i,j\}\cup\mathcal D$,
have span at most one. For $H>2$ the diameter of the set of sites lies
between $H/2$ and $2H$. For $H\ge 8$ specify the leftmost block and
the cells of width $H/8$ occupied by the individual sites in the two
blocks. These data decide both span conditions at the widths $H$ and
$H/2$. For $H<8$ specify the sites within the two blocks exactly.
At a fixed width each given site belongs to only a bounded number
of patterns, including the location of the blocks. The restrictions
on $i,j$ are separate from those on the marked sites. We retain
$i\le j$ and require distinct marks in the two-site case.

In each construction we also define preliminary cut vectors
$\widehat V$, by restricting just the ordinary coefficients inside
$\E_\circ$. We estimate them in the seminorm
\[
 \|V\|_{\mathcal Q}^2
   =\E\sum_{\mathbf a,\iota}Q_{\mathbf a}[V_{\iota,a}],
 \qquad K_* = B\sqrt{D n\mathcal U}.
\]
The cutoffs will be taken large enough in terms of a fixed
exceptional exponent $P$, and the forms are held fixed in $\E_\circ$.
We may sum squared estimates for different patterns of one width
at a constant cost, since a fixed output belongs to boundedly many
patterns. Take $H\ge8$ and first consider $0<u\le1-H^{-8}$.

\medskip\noindent
\textit{Step 2: a later site.}
Suppose that some site is at least two cells to the right of the cell
of $i$. Put $t_i=i+H/8$. If $j$ is such a site, use
$L_{ij}=A_{ij}(Y)$ and $R_{ij}=A_{ij}(Y)$.
Otherwise a marked site is at least $t_i$. For $Y'$ keep the
noise of $Y$ strictly before $t_i$. From $t_i$ onward redraw both
the retention indicators and the fresh values independently given
$X$, with the same mask rule. In this case put
\[
 L_{ij}=A_{ij}(Y)-A_{ij}(Y'),\qquad
 R_{ij}=A_{ij}(Y)+A_{ij}(Y').
\]
The subtracted square has zero expectation against
$\rho_{\mathcal D}$, since the score at the later mark is centered
and independent of its arguments given $X$ and the other noise.
At a fixed $i$ use a common $Y'$ for all $j$ and all scored labels
in the pattern. The vector contribution is
\[
  \sum_i\E_\circ\rho_{\mathcal D} F_{i,a},
  \qquad F_{i,a}=\sum_j c_{ij} L_{ij,a}R_{ij}.
\]
Only the rows from $t_i$ onward contribute to $L_{ij}$. In the first
case this follows from $\Pi_j$, and in the second the earlier
rows agree on the two inputs even after projection.
Thus by \eqref{eq:prodout}
\[
 \left\|\max_a\Big(\sum_j |L_{ij,a}|^2\Big)^{1/2}\right\|_p
 \le C B H^{-\alpha}.
\]
This holds conditionally on any pattern of the retention indicators,
since each stream still has the product law when $X$ and the
fresh inputs are integrated. The maximum over the coordinates costs
$m^{1/p}\le C$. For $\widehat V$ retain $F_{i,a}$ only when
the maximum is at most $C_P B H^{-\alpha}$, and denote the restricted
vector by $\widehat F_{i,a}$. The cutoff is common to all scored
labels. The Cauchy--Schwarz inequality gives
\[
 Q_{\mathbf a}[\widehat F_{i,a}]
 \le C B^2 H^{-2\alpha}\sum_j Q_{\mathbf a}[R_{ij}].
\]
There are at most $CH$ possible $i$ for a fixed output.
The Cauchy--Schwarz inequality in $i$ and Bessel's inequality on the
marks for each $i$ give, within a pattern,
\[
 \sum_\iota Q_{\mathbf a}\Big[\sum_i
      \E_\circ\rho_{\mathcal D}\widehat F_{i,a}\Big]
 \le CH\Big(\frac u{1-u}\Big)^l
        \sum_i\E_\circ Q_{\mathbf a}[\widehat F_{i,a}].
\]
Indeed, condition on $X$ and on the auxiliary randomness of the
forms, and apply Bessel's inequality to
$Q_{\mathbf a}^{1/2}\widehat F_{i,a}$ on the noise space. The scores
stay orthogonal with the extra draws present. Ordered mark tuples
give each score at most twice.

After the coordinate forms have been summed, the remaining sum of
$\E J_x[R_{ij}]$ over pairs and patterns is at most
$Cn\mathcal U_0$. Each of $Y,Y'$ has, conditionally on $X$, the law
of a mixture of common deterministic masks, with the same mixing
distribution for every $i$. Thus we can sum the expectations over all
pairs before taking the supremum over masks. A given pair occurs in
boundedly many patterns. The resulting bound in
$\|\cdot\|_{\mathcal Q}$, before multiplication by $w(u)/u$, is
\begin{equation}\label{eq:prodlater}
 C K_* H^{-\gamma_0}\left(\frac u{1-u}\right)^{l/2}.
\end{equation}

\medskip\noindent
\textit{Step 3: an earlier mark.}
Otherwise the extreme cell indices differ by at least four, so
some marked site $e_0$ lies at least two cells to the left of $i$.
Choose it by the cell designations, breaking ties by the position in
$\iota$. Fix $e_0$ and form $Y^+,Y^-$ using the same noise off $e_0$,
with $X_{e_0}$ and a fresh draw, respectively, at $e_0$. Integrating
the score at $e_0$ gives the contribution
\[
 \begin{gathered}
 u\,\E_\circ\rho_{\mathcal D\setminus\{e_0\}}
       \sum_{i\le j} c_{ij}L_{ij,a}R_{ij},\\
 L_{ij}=A_{ij}(Y^+)-A_{ij}(Y^-),\qquad
 R_{ij}=A_{ij}(Y^+)+A_{ij}(Y^-).
 \end{gathered}
\]
Here the empty score equals one. Since the streams differ only at
$e_0$, $L_{ij}=H_{e_0ij}(Y^+)-H_{e_0ij}(Y^-)$. All pairs satisfy
$e_0+H/8\le i\le j\le e_0+2H$. The second estimate of
\eqref{eq:prodout} with $t=e_0+H/8$ gives
\[
 \left\|\max_a\Big(\sum_{i\le j}|L_{ij,a}|^2\Big)^{1/2}\right\|_p
 \le CB H^{-\alpha}\log(eH).
\]
Use the corresponding cutoff at a fixed large multiple for
$\widehat V$, again before scoring. The pair set and the cutoff
are common to every remaining mark in the pattern. Apply the
Cauchy--Schwarz inequality over the pairs and Bessel's inequality on
the remaining $l-1$ marks. When squares are summed over $e_0$, each
pair appears at most $CH$ times, because $e_0$ is within $2H$ of $i$.
Given a common realization of the retention indicators, the two
streams use the corresponding common mask with the bit at $e_0$
forced. Use \eqref{eq:prodexchange} after summing the coordinate
forms, and then count the occurrences of each pair. The resulting
bound in $\|\cdot\|_{\mathcal Q}$, before multiplication by
$w(u)/u$, is
\begin{equation}\label{eq:prodearlier}
 C K_* H^{-\gamma_0}\log(eH)\,
       u\left(\frac u{1-u}\right)^{(l-1)/2}.
\end{equation}

\medskip\noindent
\textit{Step 4: the end of the noise integral.}
For $u>1-H^{-8}$ use the original score on all $l$ marks with
the column $A_{ij,a}(Y)A_{ij}(Y)$. Use this rule on the entire
interval for $H<8$. For $\widehat V$ impose
$\|A_{ij}(Y)\|_\infty\le C_P B$. There are at most $CH^2$ pairs
per output and $CH^2$ outputs per pair at this width. By the
Cauchy--Schwarz inequality over the pairs and under the probability
law with density $|\rho_{\mathcal D}|/(2u)^l$ relative to the noise
law, the bound in $\|\cdot\|_{\mathcal Q}$ is
\[
 C K_* H^2(2u)^l .
\]
In fact, the tilted law changes only the retention probabilities
of the marked sites. Couple its indicators to a common unmodified
family by redrawing those at the marks only. After summing the forms,
\eqref{eq:prodexchange} gives the bound on the resulting energy
with at most two bit changes per term. The two multiplicity
bounds give $CH^2$ in norm.

This last bound integrates against $w(u)\,du/u$ at a cost
$C K_* H^{-2}$ for $H\ge8$, and $CK_*$ for smaller widths.
On $(0,1-H^{-8}]$ the factors involving $u$ in
\eqref{eq:prodlater} and \eqref{eq:prodearlier} integrate at
a cost of at most $C\log(eH)$ for each allowed $l,w$. Near zero the
integrand is $O(u^{-1/2})$, and near one it is $O((1-u)^{-1})$.
Minkowski's inequality and
$\sum_H H^{-\gamma_0}\log^2(eH)<\infty$ over the dyadic widths give
$\|\widehat V\|_{\mathcal Q}\le CK_*$.

\medskip\noindent
\textit{Step 5: support and removal of the cutoffs.}
The uncut columns give \eqref{eq:prodrep} by construction.
For any individual pair their dependence on the input is confined to
$[i-m_0,i+m_0]$, by \eqref{eq:prodparse} and the support of the
projected rows. A mark outside this interval gives zero by
centering its score, or by the zero difference if it is $e_0$.
This proves the claimed support and vanishing properties of
$V$. All columns lie in the range of $U$, since \eqref{eq:prodparse}
puts every $A_{ij}$ there almost surely.

Conditionally on any retention indicators, each summand before
scoring has an $L^{p/2}$ maximum norm of at most $CB^2$, by
\eqref{eq:prodout} and H\"older's inequality. The probability of
failing any individual cutoff in that summand is at most
$\mathcal N^{-C_2}$ with $C_2$ arbitrarily large, by the
conditional $L^p$ estimates and the choice of the cutoff. Thus the
discarded summand has an $L^8$ maximum norm of at most
$CB^2\mathcal N^{-C_2/16}$, by H\"older's inequality. Integrate first
at fixed indicators and then against the absolute scores, by
Minkowski's inequality. Their first moments are $(2u)^l$ or
$u(2u)^{l-1}$, which are integrable against $w(u)\,du/u$. There are at
most $C n^2$ pairs at each output across the partition, and
polynomially many outputs and coordinates. This gives
\eqref{eq:prodraw} and
\[
 \left\|\max_{\iota,a}\|V_{\iota,a}-\widehat V_{\iota,a}\|_\infty\right\|_8
 \le C_P\mathcal N^{-P}
\]
by taking $C_2$ sufficiently large. For $T=V-\widehat V$,
\[
 \E\sum_{\iota,\mathbf a}Q_{\mathbf a}[T_{\iota,a}]
 \le D\sum_{\iota,a}\E J_x[T_{\iota,a}]
\le C D n^2m h^{-3}\|Z_*\|_4
        \left\|\max_{\iota,a}\|T_{\iota,a}\|_\infty\right\|_8^2.
\]
This is absorbed by the floor $\mathcal N^{-20}$ in $\mathcal U$ for
sufficiently large $P$, which proves \eqref{eq:prodcost}. The
directional bound follows by using just the specified ordinary label
and the constant form $vv^\top$ for $\|v\|_1=1$, and then rescaling.

\medskip\noindent
\textit{Step 6: the variance bound.}
Finally take $M=\varnothing$, $l=1$ and the weight for
$\mathsf L^{-1/2}$. The $cc$ entry of the symmetric matrix is
the $c$th component of its representative with ordinary label $c$.
Use \eqref{eq:prodcost} with the single form $e_c e_c^\top$.
For $f=\sum_{i,j}A_{ij,c}^2$ the component decomposition gives
\[
 \operatorname{Var}(f)=
 \sum_q\E|\Pi_q\mathsf L^{-1/2}(f-\E f)|^2
 \le CB^2 n ,
\]
since $\mathcal U_0=|\Lambda|/n\le1$ for this form.
This proves \eqref{eq:prodvariance}.
\end{proof}

\subsection{The comparison on the product space}
\label{sec:prodpath}

The goal is to pay the factor $B/\sqrt n$ only once, irrespective of
how many innovations affect a row. The matrices in
\eqref{eq:prodspec} control the ordinary directions of each
derivative. Two directions are kept in quadratic forms, and their
squares are summed by \eqref{eq:prodparse} and
Lemma~\ref{lem:prodrep}.

For any mask $M$ use the conditional covariance sum $C_M$ of
Section~\ref{sec:productcov}. Write $C_{\rm orig}$ for the choice
with every original site retained, so that
$C_{\rm orig}=\sum_{i,j}A_{ij}^{\otimes2}$. Put
\begin{align}
 \mathcal R(F)&=\E W^\top F(x)-\frac r n\E[C_{\rm orig}:DF(x)],
       \notag\\
 \mathcal C_M(G_1)&=\frac1n\E[(C_M-\E C_M):G_1(x)] .
       \label{eq:prodcompare}
\end{align}
Here $G_1$ is symmetric. Since $\E C_M=|\Lambda|\Gamma$, we have
$\mathcal S(F)=\mathcal R(F)+r\mathcal C_{\rm orig}
((DF+DF^\top)/2)$, where the subscript denotes the all-original mask.
Thus the discrepancy splits into a part $\mathcal R$, in which the
Gaussian covariance is replaced by the random matrix $C_{\rm orig}$,
and a covariance comparison.

\begin{lemma}[Comparison by paths of sites]\label{lem:productpath}
Let $h=A\delta$, $\delta=B/\sqrt n$, with $A$ sufficiently large.
Suppose that the tensors $D^kF$ or $D^{k-1}G_1$ satisfy
\eqref{eq:liftword} and \eqref{eq:liftraw} for $k\ge2$,
with a common form $J_x$ in place of $J_y$. The label forms are
measurable in the base point and common to all displacements
in the indicated ball and all site lists. Assume
$J_x[v]\le Ch^{-3}\|v\|_\infty^2$ and
$J_{x+u}\preceq C J_x$ for $\|u\|_\infty\le h/2$.
Two such steps give the stability on a ball of radius $h$ that is
required in \eqref{eq:prodexchange}.
Use the energy $\mathcal U$ in \eqref{eq:prodenergy}.
Then, with $\mathcal N=e\,nd$,
\begin{equation}\label{eq:prodpath}
 |\mathcal R(F)|\le C r^2\delta\mathcal U+r^2\mathcal N^{-15},
 \qquad
 \sup_M|\mathcal C_M(G_1)|\le C r\delta\mathcal U+r\mathcal N^{-15}.
\end{equation}
The same estimates hold for complex fields, by taking real and
imaginary parts. Only the derivative orders specified below are used.
\end{lemma}

\begin{proof}
\textit{Step 1: starting a path.}
Define $D_{ij}^\circ=A_{ij}-A_{ij}^{(i)}$. This is a vector indexed by
two sites, and should not be confused with a coordinate of a
martingale row. Center $z_i$ at $i$ and integrate the first
derivative along the segment from $x$ to $x^{(i)}$. By
\eqref{eq:prodnoise},
\[
 \E W^\top F(x)=\frac r n\sum_{i,j}\E\int_0^1
 z_i^\top DF(x-\theta d_i)D_{ij}^\circ\,d\theta .
\]
Subtract and add $DF(x)$ under this integral. In the added term
the fresh part of $D_{ij}^\circ$ integrates to zero. Write
$z_i=A_{ij}+\mathsf E_jz_i$. The first part gives the covariance
that is subtracted in $\mathcal R$. In the second, center $A_{ij}$ at
$j$, and then substitute $\mathsf E_jz_i=z_i-A_{ij}$. Thus
$\mathcal R(F)$ is the sum of
\begin{align}
 &\frac r n\sum_{i,j}\E\int_0^1
 z_i^\top\{DF(x-\theta d_i)-DF(x)\}D_{ij}^\circ\,d\theta ,
       \label{eq:prodstart1}\\
 &\frac r n\sum_{i\ne j}\E
 (z_i-A_{ij})^\top\{DF(x)-DF(x^{(j)})\}A_{ij}.
       \label{eq:prodstart2}
\end{align}
In the term with $-A_{ij}$ integrate once along the segment, keeping
both copies of $A_{ij}$ as the two distinguished directions and using
the full $\Delta_j S$ as an ordinary direction. This term is finished,
with $k=2$ and the factor $r^2 n^{-3/2}$.
The other term starts with $z_i$, one edge $i\to j$ carrying
$A_{ij}$, and a field difference at the new parent $j$.

For the covariance comparison, $\sum_q B_q=C_M-\E C_M$ by
\eqref{eq:prodB}, with $\mathsf E_q B_q=0$. Hence
\begin{equation}\label{eq:prodcstart}
 \mathcal C_M(G_1)
 =\frac1n\sum_q\E B_q:\{G_1(x)-G_1(x^{(q)})\}.
\end{equation}
This starts with a matrix at $q$ and a field difference at $q$.

\medskip\noindent
\textit{Step 2: one new site at a time.}
In a field difference at a parent $i$, use the fundamental theorem
of calculus. In the single displacement that is produced, expand
$\Delta_i S=\sum_j D_{ij}^\circ$. Each term now has a selected
edge $i\to j$, the factor $r/\sqrt n$, and a derivative evaluated
at $x-\theta d_i$. Choose the dyadic scale $R$ of the edge by
$|i-j|$. An immediate stop on the segment has $b=0$, subject to the
first-edge subtraction described below. Otherwise expand the
derivative back at $x$ to an order $b_{\max}$ specified below. In the
expansion retain the $b$ extra directions $\Delta_i S$ as whole
vectors, and call them the \emph{siblings} of the selected edge. Their
factor is $(r/\sqrt n)^b$, and the absolute Taylor coefficient,
including integrations, is at most $1/b!$. The integral remainder has
$b=b_{\max}$ and stops on the segment. Lower terms are evaluated at
$x$.

These rules also apply to \eqref{eq:prodstart1}, with $b=0$
deleted by the subtraction. For the $z_i$ term of
\eqref{eq:prodstart2} the initial edge is already at $x$ with
$b=0$, and it continues at $j$. For any path let $l$ be its number
of edges and $g_a=1+b_a$ the total size of the group $a$. Set
\[
 k=\sum_{a=1}^l g_a
 \quad\text{for }\mathcal R,\qquad
 k=1+\sum_{a=1}^l g_a\quad\text{for }\mathcal C_M .
\]
In each terminal term $k\ge2$. The fields are $D^k F$ and
$D^{k-1}G_1$, respectively. Apart from the Taylor coefficients, the
normalizations, including the factor $1/n$ for the summation over
the initial site, are
\begin{equation}\label{eq:prodnormal}
 \frac1n n^{-(k-1)/2}
 \begin{cases}
 r^k &\text{for }\mathcal R,\\
 r^{k-1} &\text{for }\mathcal C_M.
 \end{cases}
\end{equation}

\medskip\noindent
\textit{Step 3: centering and stopping.}
Stop at a repeated vertex. For a first edge with $i=j$ in
\eqref{eq:prodstart1}, first write the subtracted difference there
as a single integral with one sibling, and then stop.
Otherwise all parents are distinct. At a new child $j$,
$D_{ij}^\circ$ is centered in the original innovation at $j$, but
other factors can depend on that innovation. Let $U_1,\ldots,U_b$
denote all the factors preceding the selected edge, including the
root and all siblings in its own group. Order the siblings at each
parent before its selected edge. For a lower Taylor term, suppress
the tensor notation and write $P=\prod_a U_a$. Then
\begin{align}
 \E D_{ij}^\circ P\,G(x)
 &=\E D_{ij}^\circ P\,\{G(x)-G(x^{(j)})\}\notag\\
 &\quad+\E D_{ij}^\circ
     \left\{P-\prod_a\mathsf E_j U_a\right\}G(x^{(j)}).
 \label{eq:prodcenter}
\end{align}
Here $G$ denotes the current field, and all copies are held fixed
when the original site is integrated. This identity follows by adding
and subtracting the second evaluation and centering. Only the
first term continues, with $j$ as the next parent. In the second term
expand $\mathsf E_j U_a=U_a-\Pi_j U_a$. Each nonempty subset of
projected factors gives a terminal term. One application of this rule
per group creates at most $2^{k+1}$ choices at the terminal group,
with no branching into additional continuing paths.

\medskip\noindent
\textit{Step 4: scales and Taylor orders.}
Put $\beta=\gamma_0/4$. For an edge of scale $R_a$ write
$s_a=\log R_a$ and $S_a=\sum_{i=1}^a s_i$, $S_0=0$.
In addition to the repeat rule, stop on the segment whenever
\begin{equation}\label{eq:prodfree}
 \sqrt{R_a}\le e^{\beta S_{a-1}} .
\end{equation}
Otherwise take $b_{\max}=\lceil c_\alpha s_a\rceil$, with
$c_\alpha>0$ small. The first edge cannot satisfy
\eqref{eq:prodfree}. For every continuing edge
$S_a>(1+2\beta)S_{a-1}$. Since all distances are at most $2n$,
every path ends, and
\begin{equation}\label{eq:proddegree}
 l\le C_\alpha(1+\log\log(en)),\qquad S_l\le C_\alpha\log(en).
\end{equation}
Indeed, for the last continuing edge
$S_{l-2}<s_{l-1}/(2\beta)$ if $l\ge2$, and the first bound follows
from the geometric growth and $s_1\ge\log 2$. Thus
$k\le 2+2l+c_\alpha S_l$. Fix $c_\alpha$ sufficiently small, and
then increase the minimum nontrivial $n$ by increasing $A$.
We may therefore suppose $8(k+2)\le p$ in all terms.

For each $\epsilon>0$ the coefficients satisfy
\begin{equation}\label{eq:prodfact}
 \frac{k!}{\prod_{a=1}^l b_a!}
 \le C_{\alpha,\epsilon}^k e^{\epsilon S_{l-1}} .
\end{equation}
To see this, note that replacing $b_a!$ by $g_a!$ costs
$\prod_a g_a\le2^k$, and the extra covariance slot costs at most $k$.
Use the multinomial theorem with probabilities proportional to
$2^{a-l}$. The multinomial coefficient is at most
$2^k\exp\{(\log 2)\sum_{a<l}(l-a)g_a\}$.
For $a<l$, $g_a\le C_\alpha s_a$ and
$s_a\le S_{l-1}(1+2\beta)^{-(l-1-a)}$. The terms with $l-a$
larger than a fixed cutoff therefore contribute at most
$\epsilon S_{l-1}$ to the exponent, and the others at most
$C_{\alpha,\epsilon}k$. This proves \eqref{eq:prodfact}.

\medskip\noindent
\textit{Step 5: the exceptional event.}
All the preceding identities hold before any restriction to events.
Require $\mathsf M_*$ and the normalized absolute changes of
\eqref{eq:prodtail}, including those at distance zero, to be
bounded by a sufficiently large constant. This event is independent
of the comparison parameters $r,t,s$ and of the Gaussian vector used
for convolution. On it every shift from $x$ is at most $h/2$, by
choosing $A$ large. Only the last shift remains, since each continuing
Taylor term is evaluated at $x$. We may prescribe the failure
probability $\mathcal N^{-D}$ for any fixed $D$.

There are only polynomially many discrete terms, even before the
paths are summed. At fixed scales a list of sites costs at most
$2n\prod_a(5 R_a)$ choices, by counting neighbors. This is
polynomial by \eqref{eq:proddegree}. The number of scale lists is
bounded by $(C\log(en))^l$, which is also polynomial. The choices of
group sizes, projections and stopping rules cost at most $C^k$ for
each $k$. For an individual summand use \eqref{eq:liftraw}
before expanding any coordinate labels. Each edge and sibling,
projected or unprojected, has an $L^p$ maximum norm of at most $CB$,
by \eqref{eq:prodtail} and \eqref{eq:prodout}. The root $z_i$
or its projection has the same bound. The matrix root or its
projection has a polynomial $L^{p/2}$ maximum norm, by contraction
in \eqref{eq:prodB} after the marked factor $u$ has been taken out.
Expanding the two labels of a matrix root on this event costs
at most $m^2$.
Thus H\"older's inequality and \eqref{eq:prodfact} bound the absolute
expectation on the exceptional event by $\mathcal N^{-D/2}$ times a
polynomial, retaining $r^2$ or $r$. In fact, after
\eqref{eq:prodnormal} has been used, the powers reduce to
\[
 n^{-(k-1)/2} B^{k+1}h^{-k-1}
   = B^2\delta h^{-3}(\delta/h)^{k-2},
\]
up to a fixed polynomial for the matrix root. Here
$B,h^{-1}\le\sqrt n$. The constants in the powers $C^k$ are fixed with
respect to the cutoff in this raw estimate. This proves an arbitrarily
small polynomial error, by choosing $D$ first and then $A$.

\medskip\noindent
\textit{Step 6: the two distinguished directions.}
Reserve the root and the last edge. For a matrix root, use
Lemma~\ref{lem:prodrep} after all the centerings, in the unprojected
or the projected version as required. The symmetry of the two matrix
slots is preserved by differentiation. One slot takes a coordinate
label $a$, and the other takes the vector $V_{\iota,a}$ of that lemma.
This procedure contributes one ordinary slot, which is already counted
in $k$. For a scalar root use $z_i$, or $A_{ij}$ if the final child
$j$ projects the root. The term in \eqref{eq:prodstart2} with two
copies of $A_{ij}$ uses those two directions.

We spell out the slightly more general estimate that is used for the
heat integral in Section~\ref{sec:gap}. For a fixed pattern of slots
and ordinary labels $\mathbf a$, suppose that the two distinguished
directions $v,y$ contribute
\[
 h^{2-k}\sqrt{Q_{\mathbf a}^1[v] Q_{\mathbf a}^2[y]},
 \qquad \sum_{\mathbf a}Q_{\mathbf a}^i\preceq C^k k!J_x^i,\quad i=1,2 .
\]
Extra labels may be summed with the coordinate labels. The
positive forms may depend on the input through $x$ and on
auxiliary randomness that is independent of the original stream
and of every copy used on the path. The forms are common to all site
lists. In \eqref{eq:liftword} both families are the same. In the
general estimate use the root energy $\mathcal U_1$ of
\eqref{eq:prodenergy} with $J_x^1$ and the terminal energy
\begin{equation}\label{eq:prodend}
 \mathcal V_2=\frac1n\sum_{i,j}\E\big\{
 J_x^2[A_{ij}]+\chi_i J_x^2[A_{ij}^{(i)}]\big\},
 \qquad
 \chi_i=\mathbf1_{\{\|\Delta_i S\|_\infty\le C_{\rm cut}B\}} .
\end{equation}
Here $C_{\rm cut}$ is the cutoff on the unscaled displacements,
fixed before $A$ is chosen.
In the lemma, $\mathcal V_2\le C\mathcal U$ by exchanging the site $i$
in the second term. The event $\chi_i=1$ is invariant under the
exchange, the argument moves by at most $h/2$ there, and we may then
drop the restriction. This comparison only uses the stability of the
\emph{sum} bound $J_x^2$. For the general estimate it suffices to
bound \eqref{eq:prodend} directly. The root form must satisfy the
hypotheses of Lemma~\ref{lem:prodrep}.

\medskip\noindent
\textit{Step 7: summation for fixed ordinary labels.}
On the good event extract $CB$ for every unprojected sibling,
and $C C_{ij}$ for a sibling at $i$ projected at $j$, using
\eqref{eq:prodtail}. Except at the first projected factor one
can replace $C_{ij}$ by $B$. Retain the bound on $\mathsf M_*$
and the cutoff $\chi_i$ of the last edge for a final parent $i$.
Drop all the other restrictions on the copies. Each parent is
distinct. For instance, if a new terminal site $j$ projects an earlier
edge $i\to v$, then $j\ne i$ and
\[
 \Pi_jD_{iv}^\circ=H_{ivj}-H_{ivj}^{(i)} .
\]
Thus the copy of each parent now occurs only on its own selected
edge. Conditionally on the input and the auxiliary randomness,
integrating the ordinary edges in absolute value
gives the matrices $M_R$ of \eqref{eq:prodspec}, with the indicated
projection at a fixed terminal child if necessary. The first edge
in \eqref{eq:prodstart2} has no copy and obeys the same bound.
For the terminal edge use the array
\[
 Y_{ij}=\sqrt{Q_{\mathbf a}^2[A_{ij}]}+
           \big(\mathsf E'_i\,\chi_i Q_{\mathbf a}^2[A_{ij}^{(i)}]\big)^{1/2}.
\]
It is measured in the Frobenius norm. Write $u$ for the array of
square roots of $Q_{\mathbf a}^1$ evaluated on the reserved root.
It has one index for an unprojected root and two for a projected root.
Every ordinary selected edge at scale $R$ transfers a vector in the
Euclidean norm at a cost $CB R^{-\gamma_0}$. We give the remaining
contractions explicitly. In the list below $j$ is the terminal child.
\begin{itemize}
\item \emph{A repeat.} Transfer $u$ to the first occurrence of $j$.
Apply the remaining ordinary edge matrices separately to each column
$Y_{\cdot j}$ and take the diagonal. Its Euclidean norm is at most
the resulting Frobenius norm. The Cauchy--Schwarz inequality pairs
this diagonal with the transferred root.
\item \emph{A projection on the root.} Transfer $Y_{\cdot j}$ back
to the root using the ordinary matrices at fixed $j$. Pair the
two arrays in the Frobenius norm. The operator bounds are uniform in
$j$, even if some of those matrices carry $\Pi_j$.
\item \emph{A first projection on a sibling at $i$.} Transfer the
root to $i$ by the preceding matrices, giving $u'$. All these
matrices are independent of the label $j$. The remaining matrices
act column by column as above, giving $Y'$. The sum
$\sum_{i,j}u'_i C_{ij}Y'_{ij}$ is bounded by
$CB\|u'\|_2\|Y'\|_{\rm F}$, by \eqref{eq:prodspec}.
\item \emph{A first projection on an earlier edge $i\to v$.}
The same split gives $\sum_{i,v,j}u'_i N_{ivj}Y'_{vj}$.
Its restriction to $|v-i|$ of scale $R$ costs
$CB R^{-\gamma_0}\log(eR)\|u'\|_2\|Y'\|_{\rm F}$, by summing
\eqref{eq:prodspec} over all diameters at least that scale.
\item \emph{A free final edge.} At the scale $R_l$ sum the entries of
$Y$ in each row by the Cauchy--Schwarz inequality over at most
$5R_l$ neighbors. The cost is at most $\sqrt{5R_l}\|Y\|_{\rm F}$.
\end{itemize}
In these estimates one may drop unused restrictions on the sites,
since the arrays are nonnegative. At a repeat or a projection the last
scale is summed inside $Y$ at cost one. Indeed, for a fixed lower
Taylor degree the bound and the coefficient are common to all allowed
last scales, and the distance classes partition the entries of $Y$.
In the special term with two copies of $A_{ij}$, pair the two arrays
directly by the Cauchy--Schwarz inequality and extract $CB$ for its
single sibling.

After summing the coordinate labels and averaging over the input,
apply the Cauchy--Schwarz inequality again. The sum of the expected
squared norms of $Y$ is at most $C^k k! n\mathcal V_2$. The analogous
bound for the root is $C^k k! n\mathcal U_1$, using $A_{ii}=z_i$ and
the common mask. For a matrix root use \eqref{eq:prodcost} instead,
which gives the additional factor $B^2$ for the ordinary slot at that
root. The matrix direction and the ordinary labels are summed jointly
at this step. The two norms together thus contribute a single
factor $C^k k!$, and the $n$ cancels the average in
\eqref{eq:prodnormal}.

\medskip\noindent
\textit{Step 8: summing the scales.}
Apart from powers of $r$, the bound for a pattern before the scales
are summed is
\begin{equation}\label{eq:prodpattern}
 C^k \delta\, A^{-(k-2)}
 \frac{k!}{\prod b_a!}\sqrt{\mathcal U_1\mathcal V_2}\,
 \left(\prod_{a<l}R_a^{-\gamma_0}\right)
 (1+S_{l-1})\,D_{\rm last}.
\end{equation}
Here $B^{k-1}$ came from all the ordinary slots, and $1+S_{l-1}$
allows for the one logarithm on a projected edge. For repeats and
projections $D_{\rm last}=1$, with the last scale already summed.
The other two stopping rules use $D_{\rm last}=\sqrt{5R_l}$.
For a stop by \eqref{eq:prodfree} the sum of $\sqrt{5R_l}$ is
at most $Ce^{\beta S_{l-1}}$. For a Taylor remainder at a fixed
$b_l=\lceil c_\alpha\log R_l\rceil$, the sum of $\sqrt{5R_l}$
is at most $C\exp(b_l/(2c_\alpha))\le C_\alpha^k$.
Using \eqref{eq:prodfact} with $\epsilon=\gamma_0/4$ leaves at
least $\gamma_0/2$ in the exponent for the preceding scales,
before $1+S_{l-1}$ is absorbed. Each dyadic sum now costs a constant.
There are at most $C^k$ group patterns at degree $k$. Thus, after
increasing $A$, the sum over $k\ge2$ costs at most
\[
 C\delta\sqrt{\mathcal U_1\mathcal V_2}.
\]
This proves \eqref{eq:prodpath}, including its stated powers of $r$.
The argument for \eqref{eq:prodpattern} also applies to bounds
on the good event after the expansion has been formed; only the raw
tensor bound was used on its complement.
\end{proof}

\subsection{Consequences of the product comparison}\label{sec:prodcons}

We now derive \eqref{eq:papp}--\eqref{eq:pcf} for the product
expansion. Use $J_x=J_{y_a(t,x)}$ in the notation of
Lemma~\ref{lem:productpath}. The global bound and the stability under
shifts follow from Lemma~\ref{lem:word} and the Lipschitz bound on
$y_a$. For the full sum with $G_1=hJ_{y_a(t,x)}$,
Lemma~\ref{lem:mixed} verifies the assumptions on the derivatives.
Divide the second bound of \eqref{eq:prodpath} by $h$, and then take
the supremum over the masks. Since $h=A\delta$, $h^{-1}\le\sqrt n$
and $\E C_M=n\Gamma$,
\[
 \mathcal U\le \E\mathcal J(y_a(t,x))
     +(C/A)\mathcal U+\mathcal N^{-13}.
\]
Increasing $A$ absorbs the second term. Apply
\eqref{eq:prodpath} again, with each of $F_1,hF_2$ and the
symmetric part of its derivative. Symmetrizing just averages two
orders of the matrix slots, which is allowed by
Lemma~\ref{lem:mixed}. This proves \eqref{eq:papp}
with $\bar\delta=\delta$. The differentiation and the trace argument
in the proof of Lemma~\ref{lem:energy} then give \eqref{eq:papp1} and
\eqref{eq:papp2} with this same choice.

For an interval $\Lambda$, take $F(x)=v e^{i\lambda v^\top x}$
as in \eqref{eq:pcf}. Normalize $\|v\|_1=1$ and suppose
$0<|\lambda|\le h^{-1}$. Extract $\lambda^2$ from the derivative
bounds, and use $J_x=vv^\top$ with the ordinary label weights
$|v_j|$; indeed $|\lambda|^{k-2}\le h^{2-k}$. Each mask gives exactly
$c_\Lambda v^\top\Gamma v$ in the energy before the additive
error, by \eqref{eq:prodparse}. After the normalization of $v$ has
been restored, \eqref{eq:prodpath} gives
\begin{equation}\label{eq:pcfproduct}
 |\mathcal S(F)|\le C r^2\lambda^2\|v\|_1
 \left\{\delta c_\Lambda\Gamma[v]+\mathcal N^{-15}\|v\|_1^2\right\},
 \qquad h|\lambda|\|v\|_1\le1 .
\end{equation}
This includes the case $\lambda v=0$ directly. Since $c_\Lambda\le1$
and $\delta\ge n^{-1/2}$, it implies \eqref{eq:pcf} with
$\bar\delta=\delta$. In particular, the variance term keeps the
length fraction $c_\Lambda$ even on a short interval.

\section{Concentration for two faces}\label{sec:twoface}

This section and the next treat the intermediate range of times,
which is not covered by the entropy correction. There we shall
differentiate the test function in directions that can have large
coordinates after whitening, and the weights on these derivatives
will require only second moments. The key tool is a concentration
estimate for the sum near the intersection of two faces, weighted by
a function of a few rows. Its proof uses the Fourier bound
\eqref{eq:pcf}, and therefore it applies to both parameter choices,
by Sections~\ref{sec:tree} and~\ref{sec:prodcons}.

Here and below we use the full sum $W$ and $r=\sqrt{1-t}$, unless
a smaller interval is explicitly indicated. Put
\[
 \begin{aligned}
 \pi_0(z)&=1-f_0(z), & \pi_j(z)&=e^{z_j/h}\pi_0(z),\\
 w_j(z)&=\pi_0(z)\pi_j(z)/h, &
 q_{jk}(z)&=2\pi_0(z)\pi_j(z)\pi_k(z)/h^2\quad(j\ne k).
 \end{aligned}
\]
Thus $w_j=\partial_j f_0$ and $q_{jk}=-\partial_{jk}f_0$.
Write $\rho=\Gamma_{jk}$ and $\nu=(1-\rho^2)^{1/2}$ for a fixed pair.

\begin{lemma}[Weighted two-face estimate]\label{lem:boxes}
Suppose $hL\le\sigma\le m^{-1}$, $1/\sqrt2\le r\le1$ and
$x=rW-b+s\mathbf1$ with $b,s$ deterministic.
Let $T\ge0$ be integrable and depend on the innovations in at most
five deterministic windows of length at most $m_0+1$, allowing
independent copies at the same times. For any unit vector $a$ that is
independent of $G$ and measurable in the innovations and their
copies, any fixed $C_0$, and $\nu>0$,
\begin{equation}\label{eq:ptwobox}
 \E\left[T(1+|a^\top G|)\sup_{\|z\|_\infty\le C_0h}
         q_{jk}(x+z+\sigma UG)\right]
 \le \frac{C}{\nu\sqrt\sigma}\,\E T .
\end{equation}
The constant may depend on $C_0$.
\end{lemma}

\begin{proof}
\textit{Step 1: integrating the Gaussian vector first.}
Write $b_\perp=h+\nu\sigma$ and $u=x+\sigma UG$.
The supremum of the logistic weight is bounded by
\[
 C h^{-2}\exp\{-c(|u_j|+|u_k-\rho u_j|)/h\}.
\]
Indeed, $\pi_0\pi_j\le e^{-|u_j|/h}$, and the geometric mean of the
singleton bounds controls $\pi_0\pi_j\pi_k$. A shift of size $C_0h$
only changes the constant. Conditionally on the innovations and
copies, the two variables $(UG)_j$ and $((UG)_k-\rho(UG)_j)/\nu$ are
independent standard normal variables. At their value $v\in\R^2$, the
conditional mean of $1+|a^\top G|$ is at most $C(1+\|v\|_2)$, by
orthogonal projection. Absorb this factor into the Gaussian density by
doubling its variance. For $\eta\ge0$ we have
\[
 \int_{\R}h^{-1}e^{-c|z+\eta v|/h}e^{-v^2/4}\,dv
 \le \frac{C}{h+\eta}e^{-c'|z|/(h+\eta)}.
\]
To see this, extract the exponential on the right using
$|z|\le|z+\eta v|+\eta|v|$, and then integrate the remaining Gaussian
factor for $\eta\le h$ and the remaining exponential for $\eta>h$.
Applying this estimate with $\eta=\sigma$ and $\eta=\nu\sigma$ reduces
the left side of \eqref{eq:ptwobox} to at most
\begin{equation}\label{eq:originalenvelope}
 \frac{C}{\sigma b_\perp}\,
 \E T\exp\{-c(|x_j|/\sigma+|x_k-\rho x_j|/b_\perp)\}.
\end{equation}

\medskip\noindent
\textit{Step 2: the cost of a cut.}
Give a stretch of observations a fresh past, by replacing all the
innovations strictly before the stretch with independent copies. For
any fixed number of such cuts let $R$ be the resulting change in a sum
normalized by $\sqrt n$ and multiplied by $r$. By \eqref{eq:cut},
$\|R\|_{64,\infty}\le C\delta\sqrt{64+L}$, since $p\ge64$.
Here $\sigma\le m^{-1}$ gives $\sqrt{64+L}\le C\sigma^{-1/16}$.
Consequently
\begin{equation}\label{eq:cutprob}
 \Pr\{\|R\|_\infty>C\delta\sigma^{-1/8}\}\le C\sigma^4 .
\end{equation}

\medskip\noindent
\textit{Step 3: a two-dimensional concentration estimate.}
For a contiguous interval $I$ in $\{1,\ldots,n\}$ of length at least
$n/20$ put $V=r n^{-1/2}\sum_{i\in I}D_i$. We claim that, uniformly in
the centers $a_1',a_2'$,
\begin{equation}\label{eq:pslabpair}
 \Pr\{|V_j-a_1'|\le\sigma,\
       |V_k-\rho V_j-a_2'|\le b_\perp\}
 \le C\frac{\sigma b_\perp}{\nu\sigma^{1/4}} .
\end{equation}
Divide $I$ into twenty-four consecutive pieces of nearly equal length
and give each a separate independent past. The resulting sums are
independent. Each piece has length at least $n/1000$ for large $n$,
which we may assume by taking $A$ large, since $h\ge A/\sqrt n$.
By \eqref{eq:cutprob} the two enlarged radii
\[
 a_1=C_1\sigma^{7/8},\qquad a_2=C_1 b_\perp\sigma^{-1/8}
\]
cover the displacements outside an event of probability $C\sigma^4$.
Here both original radii are at least $h\ge\delta$.

For $|u|\le1/a_1$, $|v|\le1/a_2$ let
$\theta=r\{u e_j+v(e_k-\rho e_j)\}$. Thus
\[
 \Gamma[\theta]=\theta^\top\Gamma\theta=r^2(u^2+\nu^2 v^2),\qquad
 h\|\theta\|_1\le 3 C_1^{-1}\sigma^{1/8}\le1 .
\]
For a piece $J$ let $\phi(\lambda)$ be the characteristic function
of $\theta^\top n^{-1/2}\sum_{i\in J}D_i$. Use \eqref{eq:pcf} at
the unscaled sum argument with zero offsets; the parameter
$r$ of Section~\ref{sec:swap} is set to one there, since $\theta$
already includes the required factor $r$. With $a_J=|J|/n$ this gives
\[
 |\phi'(\lambda)+\lambda a_J\Gamma[\theta]\phi(\lambda)|
 \le C\lambda^2 h\|\theta\|_1
    \big(\Gamma[\theta]+(e\,nd)^{-10}\|\theta\|_1^2\big)
       \qquad(0\le\lambda\le1).
\]
The last summand in parentheses is bounded by a constant, since
$h^{-1}\le\sqrt n$. Integrating with the factor
$\exp\{-a_J\Gamma[\theta](1-\lambda^2)/2\}$ gives
\[
 |\phi(1)|\le e^{-c(u^2+\nu^2v^2)}+C\sigma^{1/8},
\]
since the integral of the factor is at most $C/(1+\Gamma[\theta])$.
The product of the twenty-four moduli is bounded by
$C\{\exp(-c'(u^2+\nu^2v^2))+\sigma^3\}$.

The indicator of $|y|\le a$ is bounded by a constant times the
squared sinc function $(\sin z/z)^2$ at $z=y/(2a)$. This majorant
has a Fourier transform that is supported on $[-1/a,1/a]$ and bounded
by $Ca$, being the convolution of two interval indicators. Two such
majorants and Fourier inversion bound the probability for the
recoupled sum by
\[
 C a_1a_2
 \int_{|u|\le1/a_1,\ |v|\le1/a_2}
       \{e^{-c'(u^2+\nu^2v^2)}+\sigma^3\}\,du\,dv
 \le C(a_1a_2/\nu+\sigma^3).
\]
Since $\sigma b_\perp/(\nu\sigma^{1/4})\ge\sigma^{7/4}$, this
also absorbs the exceptional probability and proves
\eqref{eq:pslabpair}.

\medskip\noindent
\textit{Step 4: keeping the cut errors independent of the weight.}
Enlarge each window supporting $T$ by $m_0+1$ sites at both ends.
Their union covers at most $15(m_0+1)$ indices. Its complement in
$\{1,\ldots,n\}$ has at most six components, so it contains a
deterministic interval $I$ of length at least $n/20$.
Give $I$ and the stretch following $I$, if any, separate independent
pasts, using new copies that are independent of the data and of $T$.
Write $x=V+z_0+R$, with $V$ the recoupled contribution from $I$,
$z_0$ the recoupled sum outside $I$ including the thresholds, and $R$
the error. Then $V$ has the law in \eqref{eq:pslabpair} and is
independent of $(T,z_0)$. Moreover $R$ is independent of $T$.
Indeed, a cut immediately before a time $a$ affects only the rows
$a,\ldots,a+m_0-1$, and it uses the original sites in
$[a-m_0,a+m_0-1]$ and fresh copies. The enlarged windows ensure
disjointness for both cuts, including the cut immediately after $I$.

The contribution to the expectation in \eqref{eq:originalenvelope}
of the exceptional event of \eqref{eq:cutprob} is at most
$C\sigma^4\E T$, by this independence. On the other event, divide the
plane of $(x_j,x_k-\rho x_j)$ into boxes of widths $\sigma,b_\perp$.
Membership in a given box implies membership of the corresponding
pair for $V+z_0$ in the box enlarged by $C\delta\sigma^{-1/8}$
in both directions. Each enlarged box is covered by at most
$C\sigma^{-1/4}$ boxes of the original widths. Drop the cut event,
condition on $(T,z_0)$ and apply \eqref{eq:pslabpair} to each box.
The exponential weights of the original boxes are summable. Thus the
expectation in \eqref{eq:originalenvelope} is bounded by
\[
 C\left(\sigma^4+\sigma^{-1/4}
        \frac{\sigma b_\perp}{\nu\sigma^{1/4}}\right)\E T .
\]
Dividing by $\sigma b_\perp$ gives \eqref{eq:ptwobox}.
\end{proof}

\subsection{Averaging conditional second moments}\label{sec:delayed}

To integrate a signed derivative we need a bound with a common
random weight on many rows. For an integer $a\ge0$ put
\[
 Q_{a,j}=\frac1n\sum_{i=1}^n E_{i-a}D_{ij}^2,\qquad
 Q_a^*=\max_{j\le m}Q_{a,j}.
\]
\begin{lemma}[Delayed second moments]\label{lem:delayed}
If $h\le m^{-2}$, then uniformly in the fixed age $a$,
\[
 \|Q_a^*\|_4\le C,\qquad \Pr(Q_a^*>C)\le h^{10}.
\]
\end{lemma}
\begin{proof}
For each coordinate apply \eqref{eq:rad-delay} to the full interval.
Intersect the resulting good events to obtain an event $\mathcal E$
with $\Pr(\mathcal E^c)\le me^{-p}$. Since $v=n$, for
$2\le u\le p/4$ we get
\[
 \|\mathbf1_{\mathcal E}Q_a^*\|_u
 \le C m^{1/u}(1+u\delta^2).
\]
Take $u=\max\{8,\lceil2\log(m/h)\rceil\}$. Since $h\ge n^{-1/2}$
and $m=2d$, the assumed lower bound on $p$ gives $u\le p/4$.
Now $m^{1/u}\le\sqrt e$ and $u\delta^2\le u h^2\le C$, because
$h\le m^{-2}$. Thus the displayed norm is at most a constant $C_1$.
At the threshold $e^6 C_1$, Markov's inequality gives a probability of
at most $e^{-6u}+m e^{-p}\le h^{10}$, including the exceptional event.
For the fourth moment on $\mathcal E^c$, the contraction property of
conditional expectations at order $p/2$ gives
$\|Q_a^*\|_8\le m^{2/p} B^2\le C n$. Hence
$\|\mathbf1_{\mathcal E^c}Q_a^*\|_4\le Cn(me^{-p})^{1/8}\le C$
by H\"older's inequality.
\end{proof}

\section{A signed integral at intermediate scales}\label{sec:gap}

The interval of times between the two corrected intervals of
Lemma~\ref{lem:rad} can cover arbitrarily many scales for a fixed
dimension. A single face already contributes a normal second
derivative whose absolute estimate costs $1/t$. We therefore use the
heat equation before integrating that derivative: the normal second
derivative is written as a total time derivative, which is integrated
with its sign, plus terms that involve two faces or the moving
argument and can be estimated absolutely. The argument applies to
every order of the expansion, including a terminal block.

\begin{lemma}[Intermediate interval]\label{lem:gap}
Use the ordered expansion and let $N=m^{12}$. If $hN<N^{-1}$, then
\begin{equation}\label{eq:gap}
 |F(N^{-2},b)-F(h^2N^2,b)|\le C\bar\delta G_*
\end{equation}
uniformly in $b$.
\end{lemma}

\begin{proof}
Put $\sigma=\sqrt t$. On the interval in question
$hL\le hN\le\sigma\le1/N$, $r=\sqrt{1-t}\ge1/\sqrt2$, and
$h<m^{-2}$. The change equals
\[
 -\frac12\int_{h^2N^2}^{N^{-2}}
        r^{-1}\langle\mathcal S(\nabla f_t)\rangle\,dt .
\]
Apply \eqref{eq:initial}, the grouping in \eqref{eq:avgroup} with
age zero and the expansion of Section~\ref{sec:tree}. All algebraic
operations precede the restriction to events. Use the event of
Lemma~\ref{lem:path}, with the probability exponent taken
sufficiently large. It is chosen on row sums and differences before
multiplication by $r$; thus it is independent of $G$ and fixed
throughout the time integral. On the exceptional event use the
absolute coefficient estimate as in Lemma~\ref{lem:path}, directly on
$D^{k+1}f_t$. This costs at most $C\mathcal N^{-30}$ after summation
and integration, before any inverse covariance factors are
introduced.

\medskip\noindent
\textit{Step 1: one common form for all terms.}
At depth $k$ use $v=T_q$ and $y=V_*$ for the two reserved
directions, with $T_q=D_q$ in the first application. In this proof
$y$ denotes a direction. Pick any other direction $a$, and call the
remaining list $\mathbf d=(d_1,\ldots,d_{k-2})$. Write
$\partial_{\mathbf d}=\prod_i D_{d_i}$, with the empty product
equal to the identity. Up to numerical signs, Taylor weights and
the average over $q$, the integrand is
\begin{equation}\label{eq:gapform}
 n^{-(k-1)/2} r^{k-1}
 \E\{D^{k+1}f_t(x')[a,v,y,\mathbf d]\},\qquad
 x'=rW'-b+s\mathbf1 .
\end{equation}
Indeed, for the covariance terms the factor $r$ in \eqref{eq:initial}
cancels the outer $r^{-1}$. All directions and $W'$ are fixed in time.
On the event, $\|W'-W\|_\infty\le C\delta$.

\medskip\noindent
\textit{Step 2: spatial and time derivatives.}
Write $u_j=\Gamma e_j$, $C_j=\Gamma-u_j u_j^\top$,
$p_j=\E_G w_j(x'+\sigma UG)$ and
$\omega_{jl}=-\partial_{jl}f_t(x')=\E_G q_{jl}(x'+\sigma UG)$
for $l\ne j$. Suppress the arguments when they equal $(t,x')$.
Writing $\rho=\Gamma_{jl}$ in each pair, the identity
\[
 D_v p_j=v_j D_{u_j}p_j+
          \sum_{l\ne j}(\rho v_j-v_l)\omega_{jl}
\]
follows by expanding the two directions in coordinates.
Apply $D_y$ and use the identity a second time. This gives
\begin{align}
 D^{k+1} f_t(x')[a,v,y,\mathbf d]
  &=\sum_j a_j v_j y_j \partial_{\mathbf d} D_{u_j}^2 p_j\notag\\
  &\quad+\sum_{j\ne l}a_j
     \left\{(\rho v_j-v_l)D_y\partial_{\mathbf d}\omega_{jl}
       +v_j(\rho y_j-y_l)D_{u_j}\partial_{\mathbf d}\omega_{jl}
     \right\}.
 \label{eq:gapfaces}
\end{align}
Since $C_j e_j=0$, the heat equation yields the crucial identity
\begin{equation}\label{eq:gapheat}
 \partial_{\mathbf d}D_{u_j}^2p_j
 =2\frac{d}{dt}\{\partial_{\mathbf d}p_j(t,x')\}
   +r^{-1}D_{W'}\partial_{\mathbf d}p_j
   +\sum_{l\ne j} D_{C_j e_l}\partial_{\mathbf d}\omega_{jl}.
\end{equation}
Indeed $\Gamma:D^2p_j=D_{u_j}^2p_j-\sum_{l\ne j}D_{C_j e_l}\omega_{jl}$
and $dx'/dt=-W'/(2r)$. Only the first term of \eqref{eq:gapheat}
is integrated with its sign.

\medskip\noindent
\textit{Step 3: coordinate envelopes.}
For either $w=w_j$ or $w=q_{jl}$, and a tuple $\mathbf c$ of $b'$
coordinate labels, form $M_{\mathbf c}(w)$ as follows.
At $x+\sigma UG$ expand $\partial_{\mathbf c}w$ by repeated
application of \eqref{eq:wordstep} with the time parameter zero,
starting from the word $(j)$ or $(j,l)$ and retaining the
prefactor of $w$. Add the absolute values of the individual
terms before cancellation, and multiply by $e^{2(b'+3)}$.
Each product of softmax probabilities in this expansion, counting
the outside alternative, has at most $b'+3$ factors. Hence
$M_{\mathbf c}(w)$ dominates the absolute derivative at any point
within $h$ in the maximum norm. In particular it works for $x'$.
Moreover, its ratio under an additional displacement $z$ is
bounded above by $\exp(2(b'+3)\|z\|_\infty/h)$, which is interpreted
as domination if the envelope vanishes.
For $b'=k-2$ or $k-1$, the scalar version of \eqref{eq:wordmass} gives
\begin{equation}\label{eq:gapenv}
 \sum_{\mathbf c}M_{\mathbf c}(w)
   \le C^k k!h^{-b'} w(x+\sigma UG).
\end{equation}
For a two-letter start the total scalar multiplier at the $b$th
step is at most $2b+3$. Its product through step $b'$ is at most
$C^{b'+1}(b'+2)!\le C^k k!$ for $b'\le k-1$, which justifies
the same estimate for $q_{jl}$.
For a fixed $j$, the coefficient $a_j$ is simply an additional
ordinary slot whose label is fixed to $j$.

To apply \eqref{eq:treeCS}, replace the quadratic factors by
\[
 \sqrt{Q_{\mathbf a}[v]Q_{\mathbf a}[y]}
 \quad\longrightarrow\quad M_{\mathbf c}(w) A(v) B(y)
\]
for nonnegative scalar factors $A(v),B(y)$. The envelope may also
carry a common nonnegative weight. Use the joint
Cauchy--Schwarz inequality in \eqref{eq:treeCS}, now including
$s,G$ in the expectation. The first square uses the common weight
times $M_{\mathbf c}(w)A(v)^2$, and the second the same weight times
$M_{\mathbf c}(w)B(y)^2$. A factor depending on the list can be
included on the second side. This leaves separate weighted second
moments after \eqref{eq:gapenv} has been summed. The second estimate
is needed for each fixed lag list.

In this proof we use $H=1$ as shorthand for the size of a single
row, either at an ordinary root or at a zero-lag covariance root,
with $a_1=1$ in both cases. In a positive-lag covariance group of
scale $H$ use $a_1=b_H$, including $b_1$ at lag one. In the estimates
below we extract the common factor
\begin{equation}\label{eq:gapfactor}
 C^k k!\,h^{2-k}B^{k-1}\Omega\,a_1\sqrt H
\end{equation}
for a fixed shape and scale assignment, before the normalization and
the Taylor coefficient. Its form follows from \eqref{eq:treeunit}, and
we verify the factor $\sqrt H$ for the root in each estimate.
If $a$ is an ordinary edge, its label $j$ is included in the
list of unreserved coordinates for \eqref{eq:treeCS}. If it is
$P_q$ or a terminal block, its maximum norm has already been
extracted, and $j$ is still summed in the envelope estimates.

\medskip\noindent
\textit{Step 4: terms with two faces.}
Use $\lambda(z)=\|U^\dagger z\|_2$ on the range of $U$, where
$U^\dagger$ is the Moore--Penrose inverse. A Gaussian derivative in
the direction $z$ costs a score bounded by $\lambda(z)|G|/\sigma$,
by Gaussian integration by parts. With $\nu=\sqrt{1-\rho^2}$ we have
$\lambda(u_j)=1$ and $\lambda(C_j e_l)=\nu$; in fact
$C_j e_l=u_l-\rho u_j$. For the two reserved directions the following
estimates hold coordinatewise, uniformly in the indices:
\begin{equation}\label{eq:gaprms}
 \|\xi_j\|_2\le C,\qquad
 \|\rho\xi_j-\xi_l\|_2\le C\nu,\qquad
 \|\lambda(\xi)\|_2\le C\sqrt m,\qquad
 \xi=v/\sqrt H\ \text{or}\ y .
\end{equation}
Each version of a row has covariance $\Gamma$ and hence lies in the
range of $U$ almost surely. For $T_q$ use orthogonality in each of the
two row sums, of length at most $H$, and the triangle inequality.
Each such $T_q$ uses at most two windows of length $m_0+1$, since
the destination interval has length at most $m_0+1$. The row
difference $y$ uses one window. These facts apply also to internal
reserved edges.

If $\nu=0$, both contrasts vanish almost surely and $C_j e_l=0$.
Otherwise place the derivative outside $\partial_{\mathbf d}$ on
the Gaussian density in each two-face term. The remaining factors,
apart from $a_j$, the envelope $M_{\mathbf c}(q_{jl})$ and
$|G|/\sigma$, are bounded by the sum of
\[
 |\rho v_j-v_l|\lambda(y),\qquad
 |v_j||\rho y_j-y_l|,\qquad
 \nu |v_j||y_j|.
\]
Apply the weighted Cauchy--Schwarz inequality just described, using
\eqref{eq:ptwobox} separately on each remaining square after summing
the labels and dropping the indicators. The factor
$|G|\le\sum_i|G_i|$ costs at most $m$ in that estimate. By
\eqref{eq:gaprms}, the unweighted product of the two root mean squares
is at most $C\sqrt H\,\nu\sqrt m$, including the explicit $\nu$ for
the third product. For example, the two squared estimates for the
first product, before the factor $1/\sigma$, are
\[
 C m H\nu/\sqrt\sigma,\qquad
 C m^2/(\nu\sqrt\sigma).
\]
Thus $1/\nu$ cancels in the geometric mean. Summed over the pairs, the
cost in addition to \eqref{eq:gapfactor} is bounded by
\begin{equation}\label{eq:gappaircost}
 C m^4\sigma^{-3/2}.
\end{equation}

\medskip\noindent
\textit{Step 5: two weights for a single face.}
For the moving argument it is useful to measure the cost of a
direction using both types of differentiation. Define
\[
 D_\sigma(z)=\inf_{u\in\operatorname{range}U}
  \left\{\lambda(u)+(\sigma/h)\|z-u\|_\infty\right\},
 \qquad D=1+D_\sigma(W).
\]
Then $D\le1+\lambda(W)$ and $D\le1+(\sigma/h)\|W\|_\infty$.
The latter bound gives a polynomial $L^8$ norm. For fixed $s,b$,
regard $W=(x+b-s\mathbf1)/r$ as a function of $x$. The variation
of $D$ under a move by $z$ in $x$ is at most
$(\sigma/(rh))\|z\|_\infty$, by the triangle inequality. Since
$D\ge1$, its ratio under a shift of size at most $h$ is bounded
by a constant. These estimates also give the stability and
moment bounds for the root form in Section~\ref{sec:productcov}.

For the unshifted $x$ put
\[
 P_0=P(t,x),\qquad P_1=\sum_j\E_G (1+|G|) w_j(x+\sigma UG).
\]
Here the index on $P_i$ distinguishes the two weights of this step.
For every fixed age $a'$ the following estimates hold:
\begin{equation}\label{eq:gapweighted}
 \begin{aligned}
 \langle\E P_0 Q_{a'}^*\rangle&\le C G_*,\\
 \langle\E P_1 D Q_{a'}^*\rangle
       &\le C m^2 G_*\,\sigma^{-1/2}.
 \end{aligned}
\end{equation}
For the first use $\langle\E P_0\rangle\le CG_*$ and $P_0\le1/h$
with Lemma~\ref{lem:delayed}. For the second,
$\langle\E P_1\rangle\le C\sqrt m G_*$ by \eqref{eq:rad-face}
at a fixed Gaussian argument, followed by Gaussian integration.
Also $P_1\le C m^{3/2}/\sigma$. Indeed, for one coordinate condition
on $(UG)_j=z$. The conditional mean of $|G|$ is at most
$|z|+\sqrt m$. Use the boundedness of $(1+|z|)$ times the Gaussian
density and the unit-integral logistic envelope in the coordinate $j$.
Since $\E D^2\le2+2\E\lambda(W)^2\le 2+2m$, by
$\E\lambda(W)^2=\operatorname{rank}\Gamma\le m$,
the Cauchy--Schwarz inequality gives the second bound on
$\{Q_{a'}^*\le C\}$ by using $P_1^2\le C m^{3/2}P_1/\sigma$. Its
complement costs at most $C m^2 h^{10/4}/\sigma$ by H\"older's
inequality and Lemma~\ref{lem:delayed}, which is absorbed in the
stated bound.

For either weight $P_0$ or $P_1 D$ the corresponding
estimate applies to the average of squared root coordinates.
More precisely, if $L_j$ is $p_j(t,x)$ or
$D\E_G (1+|G|)w_j(x+\sigma UG)$, the relevant expression is
\[
 \frac1n\sum_q\sum_j\langle \E L_j (T_q)_j^2\rangle .
\]
At an ordinary root, sum over $q$ at fixed $j$ and apply
\eqref{eq:gapweighted} with age zero. At a covariance root,
drop the event restrictions in the nonnegative expression. Condition
on the original stream and use the fresh-future orthogonality of
\eqref{eq:avgroupenergy}. At each fixed lag $\ell=i-q$ the two
conditional second moments are $E_q D_{ij}^2$ and $E_{q-1}D_{ij}^2$,
and the map $q\mapsto i$ is injective. The two weighted sums are
therefore bounded using $Q_\ell^*$ and $Q_{\ell+1}^*$, respectively.
There are at most $H$ choices of the lag. The bound is therefore at
most $CH$ times the right side of the corresponding estimate in
\eqref{eq:gapweighted}. The same reasoning includes the zero-lag
case with ages zero and one.

\medskip\noindent
\textit{Step 6: the time derivative.}
For a fixed list the reserved edge $y$ is a difference of two rows
at a time $i=q+\text{constant}$, hence injective in $q$.
For its original row the first weight bound just proved applies with
$H=1$. For a row changed at a site $v'$, exchange the original and the
fresh innovation at $v'$. On the event
$\|W-W^{(v')}\|_\infty\le C\delta$, which is invariant under the
exchange, the logistic weights at the two arguments are comparable.
Drop all the other restrictions before this exchange, and then drop
the remaining event. This proves the same bound for the changed row.

Consequently, using \eqref{eq:gapenv} for $w_j$, the cost of
$\sum_j a_j v_j y_j\partial_{\mathbf d}p_j(t,x')$ is bounded by
\eqref{eq:gapfactor} times $C G_*$. Here the sum over $j$ is
inside the two squared estimates, which keeps the factor $P_0$.
Integrate the first term of \eqref{eq:gapheat} by parts against
$r^{k-1}$. The boundary values and the integral against the
derivative of this power cost at most three times the same uniform
bound, apart from the factor two in \eqref{eq:gapheat}, since
$r^{k-1}$ decreases from at most one to a nonnegative value.
The event, the directions and the Taylor coefficients are independent
of $t$. For fixed $n,m,h$ the operation is justified by bounded
derivatives, the finite moments and the finite sums.

\medskip\noindent
\textit{Step 7: the moving argument.}
Consider $D_{W'}\partial_{\mathbf d}p_j$. For any $u$ in the
range of $U$, transfer $D_u$ to the Gaussian density and
differentiate the logistic weight along the residual direction.
On the event $\|W'-W\|_\infty\le C\delta$ this gives
\[
 |D_{W'}\partial_{\mathbf c}p_j(t,x')|
 \le \frac{\lambda(u)}{\sigma}\E_G |G|M_{\mathbf c}(w_j)
   +(\|W-u\|_\infty+C\delta)\sum_i\E_G M_{(\mathbf c,i)}(w_j)
\]
for each tuple of ordinary coordinate labels. Taking the infimum
in the bound obtained by factoring out
$\lambda(u)+(\sigma/h)\|W-u\|_\infty+C\sigma\delta/h$
gives
\begin{equation}\label{eq:gapmove}
 |D_{W'}\partial_{\mathbf c}p_j(t,x')|
 \le \frac{CD}{\sigma}
  \left\{\E_G |G| M_{\mathbf c}(w_j)
        + h\sum_i\E_G M_{(\mathbf c,i)}(w_j)\right\}.
\end{equation}
Here $\sigma\delta/h\le1$. The factor $h$ pays for the extra
derivative in \eqref{eq:gapenv}. Keep $D$ in both squared factors.
After the label sum the first is bounded using the second line of
\eqref{eq:gapweighted} with the factor $CH$. On the reserved side
split the difference $y$ into its two rows and exchange the
innovations at $v'$ for the changed row. On the invariant event
used for the time derivative, $D$ changes by at most
$C\sigma\delta/h$, and the logistic factors change by bounded
ratios. Thus the same bound at age zero applies with $H=1$.
Including $\sigma^{-1}$, the cost in addition to
\eqref{eq:gapfactor} is at most $Cm^2G_*\sigma^{-3/2}$.

\medskip\noindent
\textit{Step 8: integration and summation.}
The two absolute estimates integrate at a cost of at most
\[
 C G_*m^4\int_0^{N^{-2}} t^{-3/4}\,dt
 \le C G_*m^4 N^{-1/2}\le C G_*.
\]
We used $r^{-1}\le\sqrt2$ and $G_*\ge\sqrt{2/\pi}$.
The signed term has already been integrated. Sum \eqref{eq:gapfactor}
with the normalization in \eqref{eq:gapform} and the Taylor weights.
The root groups cost at most $1+\sum_H\sqrt H b_H\le C$.
The summation in Lemma~\ref{lem:path} now gives
$C\bar\delta G_*$ in total. This proves \eqref{eq:gap}.
\end{proof}

\subsection{The intermediate interval for site projections}

The same argument applies to the product expansion, with the energies
of Section~\ref{sec:product} in place of the averaged row energies.

\begin{lemma}[Intermediate interval, product expansion]
\label{lem:productgap}
Under the hypotheses of Lemma~\ref{lem:productpath} for the full
sum of the standardized martingale rows, put $h=A\delta$ and
$N=m^{12}$. If $hN<N^{-1}$, then uniformly in $b$,
\[
 |F(N^{-2},b)-F(h^2N^2,b)|\le C_\alpha\delta G_* .
\]
\end{lemma}

\begin{proof}
Use the expansion of Lemma~\ref{lem:productpath} in
$-\langle\mathcal S(\nabla f_t)\rangle/(2r)$. Choose the cutoff on
the unscaled directions and displacements, common to the whole time
interval. Its exceptional part is estimated on the original tensors
by \eqref{eq:liftraw}, as in that lemma. On the cutoff event
\eqref{eq:prodnormal} gives \eqref{eq:gapform}, with the site sums
and the divisor $n$ of the expansion.
In particular the power of $r$ is $k-1$ also for a covariance term,
since its initial $r$ cancels $r^{-1}$. Use the root and the terminal
directions for $v,y$. At a covariance root take the representative
of Lemma~\ref{lem:prodrep} for $v$ and its ordinary coordinate vector
for $a$, using symmetry before applying \eqref{eq:gapfaces}.
The special term of \eqref{eq:prodstart2} uses $v=y=A_{ij}$ and
$a=\Delta_j S$, at $k=2$. All these choices,
the Taylor parameters and $W'$ in \eqref{eq:gapform} are fixed in
time.

Apply \eqref{eq:gapfaces}--\eqref{eq:gapheat}, keeping the total
time derivative signed until the integration by parts. In the absolute
estimates integrate the envelopes of \eqref{eq:gapenv} in $G$ at
the common argument $x+\sigma UG$, where $\sigma=\sqrt t$.
More explicitly, for a bound $M|B_1(v)B_2(y)|$ with $M$ the
nonnegative averaged envelope, the two label forms are
$h^{k-2} M B_i^2$, $i=1,2$, including the indicator that fixes the
ordinary label of $a$ to $j$. Here $B_i^2$ denotes the quadratic
form given by the square of a linear functional or of a seminorm
induced by an inner product. The common argument makes the
forms independent of all path copies given the original stream.
After the ordinary labels have been summed, \eqref{eq:prodpattern}
uses the root energy \eqref{eq:prodenergy} and the terminal energy
\eqref{eq:prodend}. Write the root energy without its additive error
as
\[
 \mathcal E(R)=\sup_M\frac1n\sum_{i,l}
            \E R_x[A_{il}(X^M)] .
\]
We average the geometric mean in $s$ by the Cauchy--Schwarz
inequality. The common factor $C^k k!h^{2-k}$ in the envelopes is
accounted for in the lemma. For the term with two copies of $A_{ij}$
the same two factors follow directly by the Cauchy--Schwarz
inequality, after $CB$ has been extracted for the displacement.

\medskip\noindent
\textit{Two faces.}
The proof of Lemma~\ref{lem:boxes} applies at this $h$, by
\eqref{eq:pcf} with $\bar\delta=\delta$ from
Section~\ref{sec:prodcons}. For $j\ne l$ use $\rho=\Gamma_{jl}$ and
$\nu=(1-\rho^2)^{1/2}$. By \eqref{eq:prodparse} all the projections
lie in the range of $U$ almost surely. This holds also for the
representatives, which are formed by summing and integrating scalar
multiples of such vectors. Thus for $\nu=0$ the two contrasts and
$C_j e_l$ vanish. For $\nu>0$ put
\[
 L_{jl}(x)=\E_G(1+|G|)q_{jl}(x+\sigma UG).
\]
For $R_x[z]=L_{jl}(x)B_1(z)^2$, we have
\[
 \mathcal E(R)\le \frac{Cm}{\nu\sqrt\sigma}
 \begin{cases}
  1 & B_1(z)=z_j,\\
  \nu^2 & B_1(z)=\rho z_j-z_l,\\
  m & B_1(z)=\lambda(z).
 \end{cases}
\]
The same bounds hold for \eqref{eq:prodend}. Indeed, drop $\chi_i$
and apply \eqref{eq:ptwobox} to each squared factor before
summing, using $|G|\le\sum_i|G_i|$. Each projection with first site
$i$ uses only $[i-m_0,i+m_0]$, which is covered by two admissible
windows. This argument includes a fresh evaluation at the endpoint
without any exchange. Each evaluation has the original marginal law,
so \eqref{eq:prodparse} gives the three unweighted bounds, with
$\operatorname{rank}\Gamma$ in the last case.

As in Lemma~\ref{lem:gap}, transfer the extra derivative to the
Gaussian density. The three products are
$|\rho v_j-v_l|\lambda(y)$, $|v_j||\rho y_j-y_l|$ and
$\nu|v_j||y_j|$. In each geometric mean the contrast or the explicit
$\nu$ cancels the denominator. Only the terminal vector is measured
by $\lambda$. Pair the additive error in the root energy separately
with the bound on \eqref{eq:prodend} obtained from $q_{jl}\le 2/h^2$
and the unweighted second moments above. This gives at most
$Cm^2/h^2$ on the terminal side, hence at most
$C\mathcal N^{-10}m/h\le C$ in the geometric mean, uniformly in
$\nu$. The root weights satisfy the hypotheses of \eqref{eq:prodcost}
by the logistic ratios and $q_{jl}\le 2/h^2$. Including $\sigma^{-1}$
and summing over the pairs costs at most $Cm^4\sigma^{-3/2}$.

\medskip\noindent
\textit{One face.}
Retain $P_0,P_1,D$ from the proof of Lemma~\ref{lem:gap}. For a common
mask put
\[
 C_j^M=\frac1n\sum_{i,l} A_{il,j}(X^M)^2,\qquad
 Z_M=\max_j|C_j^M-1|.
\]
Equations \eqref{eq:prodparse} and \eqref{eq:prodvariance} give
$\|Z_M\|_2\le C\sqrt m\,h$ uniformly in $M$. Use the two forms
\[
 R_x[z]=\sum_j L_j(x)z_j^2,\qquad
 L_j(x)=p_j(t,x)\quad\text{or}\quad
 D\,\E_G(1+|G|)w_j(x+\sigma UG).
\]
Their weights sum to $P_0$ and $DP_1$, respectively. For every $M$,
\[
 \left|\E\sum_j L_j(x)(C_j^M-1)\right|
 \le \E[(1+D)P_1 Z_M] .
\]
By $\E D^2\le C m$ and
$P_1\le C m^{3/2}/\sigma$ this is at most
$C m^{5/2}h/\sigma\le C$, since $\sigma\ge hN$. This bound is
uniform in $M$ at fixed $s$. The main terms $\E P_0$ and $\E D P_1$
are common to every mask. Thus we can take the supremum of the
expectations before averaging in $s$. In the two cases, respectively,
\[
 \langle\mathcal E(R)\rangle\le C G_*,
 \qquad
 \langle\mathcal E(R)\rangle\le C m^2G_*\,\sigma^{-1/2}.
\]
Here we used $\langle\E P_0\rangle\le C G_*$ and the Cauchy--Schwarz
inequality with $\langle\E P_1\rangle\le C\sqrt m\,G_*$, as in
\eqref{eq:gapweighted}. The forms satisfy the required stability
and moment bounds by the estimates for $D$ preceding that display.
For \eqref{eq:prodend} exchange the copy at $i$ into $x$ on the
invariant cutoff $\chi_i=1$ after summing the labels. Stability
gives the same two estimates.

Integrate the signed term in \eqref{eq:gapheat} by parts against
$r^{k-1}$ before taking absolute values. The first energy bound
controls both boundary values and the integral against the variation
of this power. By \eqref{eq:gapmove} the second bound costs one
additional $\sigma^{-1}$ for the moving argument. The remaining
absolute bounds integrate at a cost of at most
$C G_*m^4\int_0^{N^{-2}}t^{-3/4}\,dt\le C G_*$.
Summing the coefficients of \eqref{eq:prodpattern} supplies
$C_\alpha\delta$, which proves the assertion.
\end{proof}

\section{Finishing the comparison}\label{sec:finish}

Both expansions give \eqref{eq:papp1}--\eqref{eq:papp2} for their
respective choices of $\bar\delta$. We now combine these estimates
with Lemma~\ref{lem:gap} or Lemma~\ref{lem:productgap}, integrate over
the time interval $[0,1]$, and close the bound for $D_*$.

For the full sum set
\[
 M_a(t,b)=\langle\E V_a(t,rW-b+s\mathbf1)\rangle .
\]
Then $M_0(t,b)=F(t,b)$. An overbar on a trace denotes expectation
and averaging in $s$, with the trace evaluated at $y_a(t,x)$. All
bounds below are uniform in $b$.

\subsection{The corrected intervals}

Fix either of the two intervals in \eqref{eq:rad-reg}. Choose
$a=\pm B_0\bar\delta$, where $B_0$ is fixed before $A$, and take $A$
large enough that $B_0/A$ obeys the smallness conditions for the
entropy correction and for Lemma~\ref{lem:energy}. Equations
\eqref{eq:papp2} and \eqref{eq:rad-path} give, for every $t>0$ in the
chosen interval,
\[
 r^2\overline{\mathcal J}
 \le 2r^2\overline{\mathcal I}
   +C G_* L/\sqrt t
   + C r^2(1+B_0)A^{-1}\overline{\mathcal J}.
\]
The second term includes the negligible errors.
Since $r^2\ge1/2$, increasing $A$ gives
$\overline{\mathcal J}\le4\overline{\mathcal I}+C G_*L/\sqrt t$.
The signed inequality \eqref{eq:sign} and the first comparison
\eqref{eq:papp1} now imply
\[
 \operatorname{sgn}(a)\,\partial_t M_a(t,b)
 \ge \bar\delta\left\{(B_0/4-4C_1)\overline{\mathcal I_\gamma}
 -4C_1(\overline{\mathcal I}-\overline{\mathcal I_\gamma})
 -C G_*L/\sqrt t\right\},
\]
where $C_1$ is the constant in \eqref{eq:papp1}. Choose
$B_0\ge16C_1$, so that the first term is nonnegative. All the lower
bounds on $A$ can now be imposed, and the constants on the right are
independent of any further increase of $A$. The integral of the
negative terms has absolute value at most $C\bar\delta G_*L$, by
\eqref{eq:rad-reg}. Differentiation under the expectations on the
open intervals is justified by the bounded derivatives for fixed
$h,m,\gamma$ and the integrability of $W$. At the endpoints we use
continuity.

For the endpoints $t_0<t_1$ of this interval, use a positive $a$ for
the upper bound on $F(t_0,b)$ and a negative $a$ for the lower bound.
The one-sided comparisons \eqref{eq:order} give
\begin{equation}\label{eq:bridge}
 \begin{aligned}
 F(t_0,b)&\le F(t_1,b-w\mathbf1)+C\bar\delta G_*L,\\
 F(t_0,b)&\ge F(t_1,b+w\mathbf1)-C\bar\delta G_*L .
 \end{aligned}
\end{equation}
We keep the shift in the threshold until the Gaussian endpoint.

\subsection{The uncorrected intervals}

When the intermediate interval is present,
Lemma~\ref{lem:gap} or Lemma~\ref{lem:productgap} bounds its
contribution by $C\bar\delta G_*$. On $[1/2,1]$ use \eqref{eq:papp1}
with $a=0$ and \eqref{eq:rad-endpoint}; we may suppose $w\le1/2$
in the nontrivial range. The change of $F$ over this interval is at
most $C\bar\delta G_*L$. Now apply \eqref{eq:bridge} successively.
There are two shifts of size $w$ in the same direction. At $t=1$ the
function is a Gaussian exit probability averaged over independent
translations. Gaussian anti-concentration therefore gives
\[
 \sup_b |F(0,b)-F(1,b)|\le C_2 g w+C_3\bar\delta G_*L .
\]
By \eqref{eq:unsmooth} this proves
\begin{equation}\label{eq:hardcmp}
 d_{\rm R}(W,Z)\le C_4 gw+C_5\bar\delta G_*L .
\end{equation}

\subsection{Absorption over lengths and proof of the theorems}

The constants $C_4,C_5$ are uniform in any further increase of
$A$. Indeed, the moment cutoffs and the exponents of the exceptional
probabilities are chosen first, and increasing $A$ decreases
$\delta/h$ and $|a|/h$. The strip, regularization and signed integral
bounds are uniform for $w\le1/2$ in their stated ranges. In
particular, the cost of translating the endpoints by $w$ has been
charged entirely to the first term in \eqref{eq:hardcmp}.
Use \eqref{eq:undo} and $g\le Cg_\Sigma$ in \eqref{eq:hardcmp}.
With $\bar\delta=H_0B/\sqrt n$ and $w=A\bar\delta L$ this gives
\[
 \sqrt n\,\Delta_n\le C_6 A H_0 B g_\Sigma L+(C_7/A)D_* .
\]
The remaining lengths obey this inequality by the trivial bound one.
Taking the maximum over the lengths and choosing $A\ge2C_7$ proves
$D_*\le2C_6 A H_0 B g_\Sigma L$.

At the requested length $n=n_{\max}$, apply \eqref{eq:fulltransfer}
to obtain
\[
 \DR(S_n,Z^\Sigma)\le C H_0 B g_\Sigma L/\sqrt n .
\]
In the ordered argument, taking the infimum over $\kappa$ proves
Theorem~\ref{th:main}. In the product argument, substituting
\eqref{eq:hchoose} proves Theorem~\ref{th:product}.

\subsection{Proof of Corollary~\ref{th:critical}}\label{sec:corproof}

Take $q=1$ if $\alpha<1/2$ and $q=2$ otherwise. We can assume that
$K g_\Sigma\sqrt p\,[(LJ_n^q)^2/n]^\alpha$ is sufficiently small,
since the distance is at most one. Divide each coordinate by
$\sigma_j$. Put $b=\lfloor n/(LJ_n^q)^2\rfloor\ge1$, and in this
proof let $\widehat X_i$ be the conditional expectation of $X_i$ given
the innovations from $i-b$ through $i$. For the corresponding
normalized sum $\widehat S_n$, the truncation estimate in the proof of
Lemma~\ref{lem:trunc} gives
\[
 \max_j\|S_{nj}-\widehat S_{nj}\|_u
 \le C\sqrt u\,\Theta_p(b+1)
 \le C K\sqrt u\,b^{-\alpha},\qquad 2\le u\le p.
\]
The bound at order two holds for every sample length with the same
truncation. Hence it also holds for Gaussian couplings of the
corresponding targets, by passing to limits of joint covariance
matrices for the long-run option. Thus the new marginal standard
deviations lie in $[1/2,2]$, and the new width is comparable to
$g_\Sigma$ by Lemma~\ref{lem:gausscompare}. The Gaussian comparison
\eqref{eq:gausscompare} costs at most
$CKg_\Sigma\sqrt L\,b^{-\alpha}$. At order $p$, maximize over the
coordinates and apply Markov's inequality at a large constant times
$K\sqrt p\,b^{-\alpha}$. The exceptional probability is at most
$(e\,nd)^{-2}$. Enlarging and shrinking rectangles by this radius
therefore costs at most $CKg_\Sigma\sqrt p\,b^{-\alpha}$ in addition
to the comparison for the truncated process, by the Gaussian strip
bound.

The new coefficients vanish after $b$, and they are at most twice the
original ones, by the conditional Jensen inequality and the new
standardization. Apply Theorem~\ref{th:main} to them with
$\kappa=\lceil J_n\rceil$. The bound following Theorem~\ref{th:main}
now uses $R/c_R\le\max(1,\sqrt{b/p})$ on the contributing scales. Its
$\kappa$th root is bounded by a constant, since $b/p\le n/(pL^2)$.
Consequently $B_{n,\kappa}\le C\mathcal B_n$ for these coefficients.
Below the boundary, sum $\sqrt p\,R^{1/2-\alpha}$ over the
dyadic scales up to $b$. At the boundary, sum $\sqrt R$ up to
$p$ and $\sqrt p$ thereafter. This gives
$\mathcal B_n\le C_\alpha K\sqrt p\, b^{1/2-\alpha}J_n^{q-1}$.
The comparison for the truncated process therefore costs at most
$C_\alpha K g_\Sigma\sqrt p\,LJ_n^q b^{1/2-\alpha}/\sqrt n$,
which is at most $C_\alpha K g_\Sigma\sqrt p\,b^{-\alpha}$ by the
choice of $b$. Inserting the value of $b$ gives the two cases of the
corollary.
\qed

\section{A scalar lower bound at a fixed threshold}\label{sec:low}

We prove Proposition~\ref{prop:productlower}. The process is built
from dyadic windows of past innovations, and each window will
contribute with the same sign to a smooth comparison between the sum
and the Gaussian law. An independent sequence of uniform variables
then turns that smooth comparison into a probability at the fixed
threshold zero.

Fix $\alpha>0$. In this section $r$ runs over $2,4,8,\ldots$.
Let $(\xi_i)$ be independent symmetric signs, and independently let
$(\eta_i)$ be independent uniform variables on $[-\sqrt3,\sqrt3]$.
Define
\[
 I_{k,r}=\{k-r,\ldots,k-1\},\qquad
 U_{k,r}=r^{-1/2}\sum_{i\in I_{k,r}}\xi_i,\qquad
 f(u)=u+\sqrt{1+u^2}.
\]
For a constant $\lambda\ge1$ chosen below put
\[
 Y_k=\xi_k+\sum_r r^{-1/2-\alpha}
       \big\{f(U_{k,r})-\E f(U_{k,r})\big\},
 \qquad X_k=Y_k+\lambda\eta_k .
\]
This defines a single centered stationary causal process. Since
$0\le f'\le2$, each centered summand including its weight is at most
$4r^{-\alpha}$ in absolute value, and the series converges uniformly.
At a lag $\ell\ge1$ the replacement of one innovation costs at most
$4\sum_{r\ge\ell}r^{-1-\alpha}\le C_\alpha(1+\ell)^{-1-\alpha}$
in the supremum norm. The cost at lag zero is bounded, and either
target has standard deviation at least $\lambda$ by independence.
Thus the required tail estimate holds for every moment order. The
function $f$ is increasing and convex, and both properties will be
used.

\subsection{A covariance formula on signs}

First restrict the sum to $r\le M$ with $M\ge n$, and write $W$ for
the resulting normalized sum of the $Y_k$ over $1\le k\le n$.
All estimates will be uniform in $M$. On the finite set of input
signs define
\[
 d_i F=\tfrac12\big\{F(\xi^{i,+})-F(\xi^{i,-})\big\},\qquad
 T_i F=\int_0^1\mathsf T_u(d_i F)\,du ,
\]
where $\xi^{i,\pm}$ fixes the sign at $i$ to $\pm1$ and $\mathsf T_u$
is the independent retention operator of \eqref{eq:prodnoise}.
Then
\begin{equation}\label{eq:signcov}
 \operatorname{Cov}(F,H)=\sum_i\E (T_i F)d_iH .
\end{equation}
Indeed, on a nonconstant sign monomial indexed by a set $D$,
$d_i$ deletes $i\in D$ and gives zero otherwise. The factor
from the integral is $1/|D|$ for each deletion, and the orthogonality
of the monomials \cite{ODonnell} proves the identity; compare also
\cite{Chatterjee}. Both $T_i F$ and $d_i F$ are independent of the
value of the sign at $i$.

\subsection{First and second differences}

Write
\[
 \begin{aligned}
 a_i&=n^{-1/2}\left(\mathbf1_{\{1\le i\le n\}}
       +2\sum_{r\le M} r^{-1-\alpha}
                  \sum_{k=1}^n\mathbf1_{\{i\in I_{k,r}\}}\right),\\
 b_{ij}&=n^{-1/2}\sum_{r\le M}r^{-3/2-\alpha}
                  \sum_{k=1}^n\mathbf1_{\{i,j\in I_{k,r}\}} .
 \end{aligned}
\]
Since $0<f''(u)=(1+u^2)^{-3/2}\le1$,
\[
 n^{-1/2}\mathbf1_{\{1\le i\le n\}}\le d_iW\le a_i,
 \qquad 0\le d_i d_jW\le b_{ij}.
\]
For distinct $i,j$ use the double integral of $f''$ over the two
sign increments. For $i=j$ the second difference is zero.
Counting at most $r$ windows per site and exactly $r$ sites per
window gives
\[
 \max_i a_i\le C_\alpha n^{-1/2},\qquad
 \sum_i a_i\le C_\alpha\sqrt n .
\]
Define
\[
 \tau=\sum_j (T_j W)d_j W,\qquad v=\operatorname{Var} W=\E\tau .
\]
In particular $1\le v\le\sum_i a_i^2\le C_\alpha$.
For $i\ne j$,
$d_i T_j W=\int_0^1 u\,\mathsf T_u(d_i d_jW)\,du$ by
one-site conditioning. Thus both factors of each term in $\tau$
are nonnegative and increasing in every sign. Differencing the
product gives
\begin{equation}\label{eq:signtau}
 \frac1{\sqrt n}\sum_{j=1}^n d_i d_j W
      \le d_i\tau\le 2\sum_j a_j b_{ij}.
\end{equation}
The lower bound keeps only the change in $d_j W$, using
$T_j W\ge n^{-1/2}$ at the internal sites.

\subsection{Accumulation over the windows}

Put
\[
 H=\sum_i (T_i\tau)d_i W,\qquad
 A_n=n^{-1/2}\sum_{2\le r\le n}r^{1/2-\alpha}.
\]
For all sufficiently large $n$ we claim that
\begin{equation}\label{eq:signsize}
 0\le H\le C_\alpha A_n,\qquad \E H\ge c_\alpha A_n .
\end{equation}
For the upper bound use \eqref{eq:signtau} and
$\sum_{i\in I_{k,r}}a_i\le C_\alpha\min(r,n)/\sqrt n$. This yields
\[
 H\le 2\sum_{i,j}a_i a_j b_{ij}
 \le \frac{C_\alpha}{\sqrt n}
       \sum_{r\le M}r^{-3/2-\alpha}\min(r,n)^2
 \le C_\alpha A_n .
\]
Indeed $n^2\sum_{r>n}r^{-3/2-\alpha}\le C n^{1/2-\alpha}$,
which is bounded by a constant times the last dyadic term of
$\sqrt n A_n$ for $1/4\le\alpha\le1$, and similarly with a
constant depending on $\alpha$ in general.
For the lower bound, $\E T_i\tau=\E d_i\tau$, so
\[
 \E H\ge \frac1n\sum_{i,j=1}^n\E d_i d_jW .
\]
For two distinct sites in a window, write $U_0$ for the sum
of its other signs divided by $\sqrt r$. Their mixed difference
in $f(U_{k,r})$ is
\[
 \tfrac14\int_{-1/\sqrt r}^{1/\sqrt r}
           \int_{-1/\sqrt r}^{1/\sqrt r} f''(U_0+s+t)\,ds\,dt .
\]
Since $\E U_0^2\le1$, the event $|U_0|\le2$ has probability at
least $3/4$. Thus the expected mixed difference is at least $c/r$.
For $r\le n/2$ retain the $n-r$ windows with $k=r+1,\ldots,n$,
each with $r(r-1)$ ordered distinct pairs of internal sites.
All the other contributions are nonnegative. It follows that
\[
 \E H\ge c n^{-3/2}\sum_{r\le n/2}(n-r)r(r-1)r^{-3/2-\alpha}
 \ge c_\alpha A_n ,
\]
which proves \eqref{eq:signsize}.

\subsection{A comparison at zero}

Let $\Phi,\varphi$ denote the standard normal distribution
function and density. For $0\le t\le1$ put
\[
 s^2=\lambda^2+(1-t^2)v,\qquad
 g_t(x)=-s^{-1}\varphi(tx/s),\qquad
 F(t)=\E\Phi(-tW/s).
\]
Thus $F(t)$ is the probability that $tW$ plus an independent centered
Gaussian variable of variance $s^2$ is at most zero; the total
variance $\lambda^2+v$ does not depend on $t$, $F(0)=1/2$ and
$F(1)=\E\Phi(-W/\lambda)$. Differentiating gives
\[
 F'(t)=\E\{Wg_t(W)-v g_t'(W)\}.
\]
Let $\mathsf E_i$ average the two values of the sign at $i$.
The trapezoidal rule for the integral of $g'$ between the two
values of $W$ gives
\[
 |d_i g(W)-(d_iW)\mathsf E_i g'(W)|
       \le C\|g^{(3)}\|_\infty a_i^3 .
\]
Apply \eqref{eq:signcov} first to $W,g_t(W)$. The factor
$(T_iW)d_iW$ is independent of the sign at $i$, so
$\mathsf E_i$ drops out after expectation. Use
$\|g_t^{(3)}\|_\infty\le C t^3s^{-4}$ and
$\sum_i a_i^4\le C_\alpha/n$. A second application of
\eqref{eq:signcov}, to $\tau,g_t'(W)$, now gives
\begin{equation}\label{eq:signinterp}
 F'(t)=\sum_i\E (T_i\tau)d_i g_t'(W)
        +O_\alpha\big(t^3s^{-4}/n\big).
\end{equation}
To estimate its main term, set $z=tx/s$. Then
\[
 g_t''(x)=t^2s^{-3}(1-z^2)\varphi(z),\qquad
 (1-z^2)\varphi(z)\ge\varphi(0)(1-3z^2/2).
\]
On each segment $|x|\le |W|+2\max_i a_i$. As $d_iW,T_i\tau\ge0$,
integration along the segments bounds the sum in
\eqref{eq:signinterp} from below by
\[
 t^2 s^{-3}\varphi(0)
 \left\{\E H-\frac{C}{\lambda^2}
               \E\big[H(|W|+2\max_i a_i)^2\big]\right\}.
\]
By \eqref{eq:signsize} and $\E W^2\le C_\alpha$ the expression
in braces is at least $c_\alpha A_n$ for a fixed sufficiently
large $\lambda$. Since $A_n\ge 2^{1/2-\alpha}/\sqrt n$, the error term
can be absorbed for large $n$. Integrating in $t$ and using
$s^2\le\lambda^2+C_\alpha$ proves
\[
 \E\Phi(-W/\lambda)-\tfrac12\ge c_\alpha A_n .
\]
Pass to the full series by bounded convergence at fixed $n$.

\subsection{Replacing the Gaussian smoothing variable}

The normalized sum of the $\eta_k$ has Kolmogorov distance
$O(1/n)$ from a standard normal variable, because its law is symmetric
and smooth \cite{Petrov}. For completeness we give the argument. Write
$\psi(u)=\sin(u)/u$, extended by continuity. The distance is
bounded by
\[
 \frac1\pi\int_0^\infty
        |\psi(u)^n-e^{-nu^2/6}|\,\frac{du}{u} .
\]
Indeed, use the inversion formula \cite{GilPelaez} in the form
$\int_0^\infty e^{-\epsilon v}\sin(vz)\,dv/v
=\arctan(z/\epsilon)$ for the two continuous distributions,
take the difference, substitute $u=v\sqrt{3/n}$ and let
$\epsilon\downarrow0$. At small $u$,
$\log\psi(u)=-u^2/6+O(u^4)$, so the numerator is at most
$Cnu^4 e^{-cnu^2}$, and its contribution is $O(1/n)$. Away from
zero use $|\psi|<1$ on compact intervals and $|\psi(u)|\le 1/u$
for $u\ge2$, which give exponentially small contributions.

Conditioning on the stream $(\xi_i)$ therefore costs $O(1/n)=o(A_n)$
when $\Phi$ is replaced by the distribution function of the
normalized uniform sum. Hence
$\Pr\{S_n\le0\}\ge1/2+c_\alpha A_n$, while every nondegenerate
centered Gaussian variable has distribution function $1/2$ at zero.
For $1/4\le\alpha\le1$, the series $\sum_r r^{-\alpha}$
is uniformly bounded, and the sum over $r\le n/2$ in
\eqref{eq:signsize} is a fixed fraction of that over $r\le n$
for $n\ge4$. All the constants above, including the choice of
$\lambda$, can therefore be taken uniform on this interval.
This proves Proposition~\ref{prop:productlower}.

\section*{AI statement}
This paper was developed in genuine collaboration with the AI system GPT-Astra.

\end{document}